\documentclass[hidelinks,12pt,a4paper]{article}
\usepackage[utf8x]{inputenc}
\usepackage[top=30mm, bottom=30mm, inner=20mm, outer=20mm, headsep=10mm, footskip=12mm]{geometry}
\usepackage{amssymb}
\usepackage{amsmath,bm}
\usepackage{mathtools}
\usepackage{amsthm}
\usepackage[english]{babel}
\usepackage{lmodern}
\usepackage{microtype}
\usepackage[mathscr]{euscript}
\usepackage[colorlinks=true]{hyperref}
\usepackage[usenames,dvipsnames]{xcolor}
\usepackage{todonotes}
\usepackage{appendix}
\usepackage{bm}\usepackage{cancel}
\usepackage{upgreek}
\usepackage[normalem]{ulem}

\DeclareMathOperator{\im}{Im}
\numberwithin{equation}{section}

\theoremstyle{plain}
\newtheorem{definition}{Definition}[section]

\newtheorem{theorem}[definition]{Theorem}
\newtheorem{proposition}[definition]{Proposition}
\newtheorem{lemma}[definition]{Lemma}
\newtheorem{corollary}[definition]{Corollary}

\theoremstyle{definition}
\newtheorem{remark}[definition]{Remark}
\newtheorem{example}[definition]{Example}

\makeatletter
\let\save@mathaccent\mathaccent
\newcommand*\if@single[3]{%
  \setbox0\hbox{${\mathaccent"0362{#1}}^H$}%
  \setbox2\hbox{${\mathaccent"0362{\kern0pt#1}}^H$}%
  \ifdim\ht0=\ht2 #3\else #2\fi
  }
\newcommand*\rel@kern[1]{\kern#1\dimexpr\macc@kerna}
\newcommand*\widebar[1]{\@ifnextchar^{{\wide@bar{#1}{0}}}{\wide@bar{#1}{1}}}
\newcommand*\wide@bar[2]{\if@single{#1}{\wide@bar@{#1}{#2}{1}}{\wide@bar@{#1}{#2}{2}}}
\newcommand*\wide@bar@[3]{%
  \begingroup
  \def\mathaccent##1##2{%
    \let\mathaccent\save@mathaccent
    \if#32 \let\macc@nucleus\first@char \fi
    \setbox\z@\hbox{$\macc@style{\macc@nucleus}_{}$}%
    \setbox\tw@\hbox{$\macc@style{\macc@nucleus}{}_{}$}%
    \dimen@\wd\tw@
    \advance\dimen@-\wd\z@
    \divide\dimen@ 3
    \@tempdima\wd\tw@
    \advance\@tempdima-\scriptspace
    \divide\@tempdima 10
    \advance\dimen@-\@tempdima
    \ifdim\dimen@>\z@ \dimen@0pt\fi
    \rel@kern{0.6}\kern-\dimen@
    \if#31
      \overline{\rel@kern{-0.6}\kern\dimen@\macc@nucleus\rel@kern{0.4}\kern\dimen@}%
      \advance\dimen@0.4\dimexpr\macc@kerna
      \let\final@kern#2%
      \ifdim\dimen@<\z@ \let\final@kern1\fi
      \if\final@kern1 \kern-\dimen@\fi
    \else
      \overline{\rel@kern{-0.6}\kern\dimen@#1}%
    \fi
  }%
  \macc@depth\@ne
  \let\math@bgroup\@empty \let\math@egroup\macc@set@skewchar
  \mathsurround\z@ \frozen@everymath{\mathgroup\macc@group\relax}%
  \macc@set@skewchar\relax
  \let\mathaccentV\macc@nested@a
  \if#31
    \macc@nested@a\relax111{#1}%
  \else
    \def\gobble@till@marker##1\endmarker{}%
    \futurelet\first@char\gobble@till@marker#1\endmarker
    \ifcat\noexpand\first@char A\else
      \def\first@char{}%
    \fi
    \macc@nested@a\relax111{\first@char}%
  \fi
  \endgroup
}
\makeatother

\newcommand{\R}{\mathbb R}

\newcommand{\Q}{\mathbb Q}

\renewcommand{\d}{\,\mathrm{d}}

\newcommand{\eps}{\varepsilon}

\usepackage[xcolor]{changebar}
\cbcolor{blue}
\newcommand{\Ric}{\mathrm{Ric}}

\usepackage[inline]{enumitem}
\newcommand{\enumlabelformat}{\roman}

\newlength{\thelabelsep}
\newcounter{inlineenum}
\renewcommand{\theinlineenum}{\enumlabelformat{inlineenum}}

\let\epsilon\varepsilon
\let\phi\varphi

\newcommand{\Prob}{\mathscr{P}}

\DeclareMathOperator{\supp}{spt}

\newcommand{\eval}{\mathsf{e}}

\newcommand{\restr}{\mathrm{restr}}
\newcommand{\mres}{\mathbin{\vrule height 1.6ex depth 0pt width
0.13ex\vrule height 0.13ex depth 0pt width 1.3ex}}

\newcommand{\CGeo}{\mathrm{CGeo}}

\newcommand{\dom}{\mathrm{Dom}}

\newcommand{\e}{\eval}
\newcommand{\nchi}{{\raise.3ex\hbox{$\chi$}}}

\usepackage[runin]{abstract}

\newcommand{\tr}{\mathrm{tr}}
\newcommand{\proj}{\mathrm{proj}}
\newcommand{\TRic}{\mathrm{TRic}}

\newcommand{\bs}[1]{\boldsymbol{#1}}

\DeclareMathOperator{\TSec}{TSec}
\DeclareMathOperator{\Sec}{Sec}

\renewcommand{\d}{\,\mathrm{d}}

\makeatletter
\let\@fnsymbol\@arabic
\makeatother

\allowdisplaybreaks

\title{Characterization of timelike curvature bounds via optimal transport}
\author{Christian Ketterer\footnotemark[1], Alec Metsch\footnotemark[2], Argam Ohanyan\footnotemark[3] , Matteo Zanardini\footnotemark[4]}

\date{\today}

\begin{document}

\maketitle

\footnotetext[1]{Department of Mathematics \& Statistics, Maynooth University, W23 NX63 Collegetown, Maynooth, Kildare, Ireland, christian.ketterer@mu.ie}
\footnotetext[2]{Department of Mathematics, University of Cologne, 50931 Cologne, Germany, ametsch@uni-koeln.de}
\footnotetext[3]{Department of Mathematics, University of Toronto, M5S 2E5 Toronto, Ontario, Canada, argam.ohanyan@utoronto.ca}
\footnotetext[4]{SISSA, 34136, Trieste, Italy, mzanardi@sissa.it} 

\begin{abstract}
We establish equivalent characterizations of timelike $k$-Ricci curvature bounds on globally hyperbolic spacetimes via displacement convexity of entropy between measures concentrated on $k$-dimensional spacelike submanifolds, thus extending the work of Ketterer--Mondino from Riemannian signature to the Lorentzian setting. For $k = 1$, we obtain an optimal transport characterization of timelike sectional curvature lower and upper bounds, while the case $k = n-1$ provides a description of timelike Ricci curvature lower bounds different from McCann and Mondino--Suhr, whose work uses measures that are absolutely continuous with respect to the top-dimensional Lorentzian volume. As a corollary we obtain a spatial Brunn-Minkowski inequality.

We also prove a characterization of timelike lower $1$-Ricci curvature bounds in terms of the restspace geometry associated to an optimal transport. This viewpoint takes into account the Lorentz contraction of lengths in relation to the transport direction.
\end{abstract}

\vspace{1em}

\medskip


\tableofcontents 

\section{Introduction}

Curvature, such as sectional or Ricci, bounds in timelike and null directions are of fundamental importance in Lorentzian and spacetime geometry. They are, in various forms, satisfied in many physically reasonable spacetime models, as a consequence of properties of the energy-momentum tensor (i.e., the matter distribution) in conjunction with the Einstein equations. Most prominently, such bounds are at the core of powerful results in spacetime geometry such as the celebrated singularity theorems of Hawking and Penrose \cite{Penrose1965singularity, Hawking1967singularity, HawkingPenrose1970singularity}.

In recent years, methods of optimal transport have been considered in the spacetime context, see for example Eckstein--Miller \cite{EcksteinMiller}, Suhr \cite{Suhroptimal} and Kell--Suhr \cite{KellSuhr}. The seminal works of McCann \cite{McCann2020ricci} and Mondino--Suhr \cite{Mondino/Suhr} gave an equivalent characterization of timelike Ricci curvature bounds (in particular, the strong energy condition from relativity) in terms of the convexity of entropy along geodesics connecting suitably timelike related probability measures, thus bringing over to the spacetime setting the successful program from Riemannian signature, for the latter see \cite{McCann94, mccann_polar, otto_villani, Cordero/McCann/Schmuckenschlaeger, vonRenesseSturm, Lott/Villani, Sturm1, Sturm2}. Since then, these foundational results have been extended to nonsmooth metric tensors by Braun--Calisti \cite{BraunCalisti} and Braun--Sálamo Candal \cite{BraunSalamoCandal}, variable bounds by Braun--McCann \cite{BraunMcCann}, general classes of Lorentzian cost functions by Ohanyan--Sálamo Candal \cite{ohanyansalamocandal}, other entropy functionals by Braun \cite{BraunRenyi} and to the Finsler setting by Braun--Ohta \cite{BraunOhta}. More recently, also the null energy condition has been characterized in terms of optimal transport by McCann \cite{McCannNull}, Ketterer \cite{KettererNullEnergy} and Cavalletti--Manini--Mondino \cite{CavallettiManiniMondinoSmooth}.

These descriptions of curvature bounds in spacetimes via optimal transport have led to a fruitful study of nonsmooth spacetimes satisfying timelike Ricci curvature bounds below, see \cite{CavMon, BraunRenyi, BraunMcCann, Octet}. For a recent approach to the synthetic null energy condition, see \cite{CavallettiManiniMondinosynthetic}.

The purpose of this article is to extend the optimal transport description of timelike curvature bounds to general timelike $k$-Ricci curvature bounds for $k \in \{1,\dots,\dim M - 1\}$, in analogy with the seminal Riemannian results of Ketterer--Mondino \cite{Mondino/Ketterer} (see also the recent article \cite{AishwaryaRotemShenfeld} for a different optimal transport description of sectional curvature bounds in Riemannian manifolds based on matrix displacement convexity). For $k =1$, timelike $1$-Ricci curvature bounds correspond to timelike sectional curvature bounds, which are well-studied both in smooth spacetimes and in nonsmooth Lorentzian spaces (see \cite{BKOR25} and the references therein), mostly in connection with timelike triangle comparison in analogy with Alexandrov geometry from Riemannian signature. The case $k = n-1$ corresponds to timelike Ricci curvature bounds. Our results in this context provide a characterization which is alternative to McCann \cite{McCann2020ricci} and Mondino--Suhr \cite{Mondino/Suhr} since the transport we consider is between measures concentrated on spacelike hypersurfaces (cf.\ also \cite{Suhroptimal, KellSuhr}), in contrast with the study of absolutely continuous (with respect to the Lorentzian volume) measures considered in the aforementioned works. As a corollary we obtain a new and sharp Brunn-Minkowski inequality for the area of spacelike $n-1$-dimensional subsets. More general intermediate timelike $k$-Ricci curvature bounds appear in the context of the Galloway--Senovilla \cite{GallowaySenovilla} generalization of the Hawking--Penrose singularity theorem \cite{HawkingPenrose1970singularity} to include trapped submanifolds of arbitrary codimension. 
For $k=1$ we also develop our results from the viewpoint of the restspace geometry associated to a timelike displacement interpolation, taking into account the Lorentz contraction phenomenon.  
 Given the notions involved in formulating the main results, we defer their presentation to the next section. Concerning our proof strategy we just highlight the novel use of the classical {\it Whitney approximation theorem} that we employ to improve the regularity of Kantorovich potentials supported on $k$-dimensional $C^1$-submanifolds. Let us give a detailed description of the structure of the article. 

Our article is structured as follows: We fix the most common notation and conventions that will be used throughout in Subsection \ref{Subsection: Notation conventions}. In Section \ref{Section: Timelike curvature bounds main results} we introduce the main notions and objects of interest. We discuss timelike $k$-Ricci bounds in Subsection \ref{subsection: timelike k-Ricci}, recall the basics of Lorentzian optimal transport theory in Subsection \ref{subsection: Lorentzian optimal transport}, observe some finer properties of the Rényi entropy needed for our purposes in Subsection \ref{subsection: Renyi}, and conclude with a presentation of our main results in Subsection \ref{main results}. Section \ref{section: approx diff and q-gradients} is of technical character. In Subsection \ref{sec: approx differentiability}, we discuss approximate differentiability and related notions and in Subsection \ref{subsec: covar derivative of q-gradient} we calculate the approximate covariant derivative of the $q'$-gradient restricted to suitable $C^1$-submanifolds, which requires some care. Section \ref{section: optimal transport along q-geodesics} deals with the necessary Lorentzian optimal transport theory concerning geodesics between measures supported in suitable $C^1$-submanifolds. Subsection \ref{subsec: optimal transport from intermediate measures} establishes results on optimal maps from intermediate measures along geodesics, and in Subsection \ref{subsec: Jacobian of optimal map} we study invertibility of the derivative of the optimal map by way of its Jacobian. Section \ref{sec: convexity inequalities and proofs of main results} is dedicated to proving the necessary convexity-type inequalities and finishing the proofs of the main results. In Subsection \ref{subsec: trace ineq}, we establish the trace inequality for the Jacobi tensor associated with the optimal map, in Subsection \ref{subsec: second order diff ineq for Jacob} and Subsection \ref{subsec: convexity ineq for Jacobian} we prove the necessary convexity-type and differential inequalities to be in a position to present the final arguments for the proof of our main results in Subsection \ref{subsec: proofs of main results}. In Section \ref{s6} we develop a theory, parallel to the previous results,  in which we replace the reference measure on $k$-submanifolds with a reference measure that is obtained by projecting the Lorentzian tensor to orthogonal spacelike subspaces, the restspaces. In Subsection \ref{s61} we give 4 motivating examples for this approach, in Subsection \ref{s62} we introduce the restspace geometry, in Subsection \ref{s63} we review the previous results on the transport Jacobian, and in Subsection \ref{s64} we revisit the Jacobi field computations. Finally, in Subsection \ref{s65} we present a characterization of $1$-Ricci curvature via volume distortion in the restspace geometry.

To conclude this introduction, let us outline some related avenues of future research. An interesting direction would be to connect the optimal transport characterization for intermediate timelike $k$-Ricci bounds we have obtained here, in the case $k = 1$, with timelike sectional curvature bounds as formulated via triangle and similar geometric comparison on nonsmooth Lorentzian spaces (see e.g.\ \cite{KS18}). Such a connection seems to be missing even in positive signature. We expect that the characterization for the case $k = 1$ in our work and in \cite{Mondino/Ketterer} characterizes Busemann convexity/concavity (cf.\ \cite{BeranErosOhtaRott}) and thus should generalize to the (Lorentz-)Finsler setting.

\subsection{Notation and conventions}
\label{Subsection: Notation conventions}
A Lorentzian metric has signature $(+,-,... -)$ and the Riemann curvature tensor $R$ is defined via 
\begin{align}
R(X,Y)Z:=\nabla_X \nabla_Y Z - \nabla_Y \nabla_X Z - \nabla_{[X,Y]} Z
\end{align}
for $X,Y,Z \in \mathfrak{X}(M)$. Throughout the paper, $(M,g)$ will denote always a spacetime, i.e.\ a time oriented connected Lorentzian manifold. We set $n:=\dim(M)$, but may use $n$ as a general index if no confusion with $\dim M$ is possible. We denote by $\leq$ and $\ll$ the causal and chronological orders on $M$ induced by the spacetime structure. Sometimes, $\ll$ may also denote absolute continuity of measures. Moreover, we require that $(M,g)$ is globally hyperbolic, i.e., there are no closed causal curves and all causal diamonds $J(x,y) : = J^+(x) \cap J^-(y)$ are compact in the manifold topology. 

The time separation function is given by $\ell:M\times M\to \{-\infty\}\cup[0,\infty]$ and it is defined by 
\[
    \ell(x,y):=
    \begin{cases}
        \sup {\displaystyle\int_0^1} \sqrt{g(\dot \gamma_t,\dot \gamma_t)}\, \d t & \text{ if $y\geq x$},
        \\[5pt]
        -\infty,& \text{ otherwise,}
    \end{cases}
\]
where the supremum is computed with respect to all future directed piecewise $C^1$ causal curves $\gamma: [0,1] \rightarrow M$ such that $\gamma_0=x$ and $\gamma_1=y$. We emphasize that a vector $v$ is timelike if $g(v,v) > 0$, null if $g(v,v) = 0$, and causal if it is timelike or null.
Since $(M,g)$ is globally hyperbolic, it is well-known that $\max\{\ell,0\}$ is finite valued and continuous. Moreover, the set $\{\ell \geq 0\}$ is closed, see \cite{BeemBook}. For $0<q<1$ and $x\not \leq y$, we use the convention that $\ell^q(x,y)=-\infty$.

We write $\nabla^2 u$ for the Hessian of a function $u$ on $M$.

\section{Timelike curvature bounds, optimal transport and main results}
\label{Section: Timelike curvature bounds main results}

\subsection{Timelike \texorpdfstring{$k$}{k}-Ricci curvature bounds}
\label{subsection: timelike k-Ricci}

In this subsection we introduce the notion of timelike $k$-Ricci curvature bounds on spacetimes. This notion will be essential throughout and it is a Lorentzian generalization of the $k$-Ricci curvature bounds from Riemannian geometry, see for instance \cite{Mondino/Ketterer}.

\begin{definition}[Non-degenerate, timelike and spacelike $k$-planes]
\label{Definition: timelike spacelike k-plane}
    Given a point $x \in M$ and a $k$-dimensional linear subspace $\Pi \subseteq T_xM$ (i.e., a \emph{$k$-plane}), we say that $\Pi$ is a \emph{non-degenerate} $k$-plane provided $g_x |_{\Pi^2}$ is non-degenerate. We say that $\Pi$ is a \emph{timelike} $k$-plane provided $g_x |_{\Pi^2}$ has Lorentzian signature $(+, - , \dots -)$. Analogously, $\Pi$ is a \emph{spacelike} $k$-plane provided $g_x |_{\Pi^2}$ is negative definite.
\end{definition}
The sectional curvature of a non-degenerate $2$-plane $\Pi$ is defined by the usual formula 
\begin{equation}
\Sec(v,w) := \frac{g(R(w,v)v,w)}{g(v,v) g(w,w) - g(v,w)^2} \, ,
\end{equation}
where $\{v,w\}$ is a basis of $\Pi$. It is easily seen that this definition is independent of the choice of generators of $\Pi$, and we can just write, without any confusion, $\Sec(\Pi)$. 

We say that $(M,g)$ has \emph{timelike sectional curvature bounded below (resp. above)} by some $K \in \R$, in short $\TSec \geq K$ (resp. $\TSec \leq K$), provided $\Sec(\Pi) \geq K$ (resp. $\Sec(\Pi) \leq K)$ for any timelike $2$-plane $\Pi$. We suggest \cite{BKOR25} and \cite[Remark 2.3]{Ptolemy} for more information regarding timelike sectional curvature bounds.

Finally, given some $v \in T_xM$, the Ricci curvature $\Ric(v,v)$ is obtained by
\[
\Ric(v,v) : = \tr [ R( \cdot, v) \, v ] \, .
\]

\begin{definition}[$k$-Ricci curvature]\label{def: k-ricci curvature}
    Let $k \in \{1, \dots n \}$ and consider a non-degenerate $k$-plane $\Pi \subseteq T_xM$ and a timelike vector $v \in T_xM$. We define the \emph{$k$-Ricci curvature} of $\Pi$ in the direction of $v$ by
    \begin{align}
        \Ric_k(\Pi, v) : & = \tr \big [ \; \proj_{\Pi} \circ (R(\cdot, v) \, v )|_{\Pi} \; \big ] \notag \\
        & = \sum_{i=1}^k g(e_i, e_i) \Sec (e_i, v) \, \big ( g(e_i,e_i) g(v,v) - g(e_i,v)^2 \big )
    \end{align}
    where $\{e_1, \dots e_k\}$ is an orthonormal basis of $\Pi$ and $\proj_{\Pi} : T_x M \rightarrow \Pi$ denotes the canonical projection onto the subspace $\Pi$ (here, $\Sec (e_i, v) :=0$ if $v\in \operatorname{span}(e_i)$ for some $i$).
\end{definition}

Let $v \in T_xM$ be a timelike vector and $\Pi \subset T_xM$ be a non-degenerate $k$-plane as in the previous definition. Then, for any $\lambda \in \mathbb R$, we have
\[
\Ric_k ( \Pi , \lambda v) = \lambda^2 \, \Ric_k (\Pi , v) \, .
\]
If $v$ is a timelike vector with unit modulus $g(v,v) = 1$, and it is orthogonal to the spacelike $k$-plane $\Pi$, then we obtain
\begin{equation} \label{eq: k Ricci wrt Sec}
    \Ric_k ( \Pi , v) = \sum_{i=1}^k  \Sec (v, e_i)  \, ,
\end{equation}
where $\{e_1, \dots e_k\}$ is an orthonormal basis of $\Pi$.

\begin{definition}[Timelike $k$-Ricci curvature bounds]
\label{Definition: Timelike k-Ricci bounds}
     Let $k \in \{ 1, \dots n-1 \}$. We say that $(M,g)$ has \emph{timelike $k$-Ricci curvature bounded from below (resp. from above)} by $K \in \R$, in short $\TRic_k \geq K$ (resp. $\TRic_k \leq K$), provided for any $x \in M$ and any spacelike $k$-plane $\Pi \subset T_xM$ we have that
     \begin{equation} \label{eq: k Ricci ineq}
     \Ric_k ( \Pi , v) \geq Kg(v,v) \qquad \qquad \emph{ \text{ ( resp. }} \Ric_k ( \Pi , v) \leq Kg(v,v) \,  ) \, 
     \end{equation}
     holds for any timelike vector $v \in T_xM$ that is orthogonal to $\Pi$.
\end{definition}

\begin{remark}[The cases $k = 1$ and $k = n-1$]
\label{Remark: k = 1 and k = n-1}
    The timelike $1$-Ricci curvature bounds below (resp.\ above) by $K \in \R$ are equivalent to timelike sectional curvature bounds below (resp. above) by $K$. Indeed, any timelike $2$-plane $\tilde \Pi$ admits an orthogonal basis given by $\{v,w\}$ where $v$ is timelike with $g(v,v)=1$ and $w$ is spacelike with $g(w,w)=-1$, so that $\Pi= \text{span}(w)$ is a spacelike $1$-plane orthogonal to $v$. In particular, using \eqref{eq: k Ricci wrt Sec}, we get that 
    \[
        \Sec(\tilde \Pi) = \Sec (v,w) =\Ric_1 (\Pi, v) \geq K \qquad (\text { resp. } \leq K \, ).
    \]

    On the other hand, let $v$ be any timelike unit vector and $\Pi= \text{span} (w)$ be a spacelike $1$-plane orthogonal to $v$, where $g(w,w)=-1$. Then $\text{span}(v,w)$ is necessarily a timelike $2$-plane and 
    \[
    \Ric_1 (\Pi, v) = \Sec(v,w)  \geq K = Kg(v,v) \qquad (\text { resp. } \leq Kg(v,v) \, ).
    \]
    
    Moreover, an analogous argument yields that timelike $(n-1)$-Ricci curvature bounds below (resp.\ above) by $K$ are equivalent to timelike Ricci curvature bounds $\Ric(v,v) \geq Kg(v,v)$ (resp. $\leq Kg(v,v)$) whenever $v$ is a timelike vector.
    
    Finally, we remark that $\TRic_1 \geq K$ (resp.\ $\leq K$) implies that $\TRic_k \geq kK$ (resp.\ $\leq kK$) for any $k =1, \dots n-1$.
\end{remark}

\subsection{Lorentzian optimal transport}
\label{subsection: Lorentzian optimal transport}

Now we give a brief introduction to the Lorentzian optimal transport problem in the smooth setting; we suggest \cite{Octet, McCann2020ricci, CavMon,PDEaspects} for an introduction on the topic. 

Recall that $(M,g)$ is a globally hyperbolic spacetime.
We denote by $\Prob(M)$ the set of Borel probability measures on $M$ and by $\Prob_c(M) \subseteq \Prob(M)$ the ones that have compact support. Recall that $\Prob(M)$ is a Polish space when endowed with the narrow topology \cite[Rem.\ 7.1.7]{gradientflows}. Given $\mu, \nu \in \Prob (M)$, we denote the set of \emph{causal couplings} of $(\mu,\nu)$ by
\[
\Pi_{\leq} (\mu, \nu) : = \left \{ \pi \in \Prob (M \times M) : (\proj_1)_{\#} \pi = \mu, (\proj_2)_{\#} \pi = \nu \text{ and } \pi (\{ \ell \geq 0 \})=1 \right \} \, ,
\]
where $\proj_1, \proj_2 : M^2 \rightarrow M$ are the natural projection maps onto the first and the second factor. Moreover, we say that $\mu \preceq \nu$ provided the set of causal couplings is non-empty. 

The following notion of $q$-Lorentz-Wasserstein distance between two probability measures, for some parameter $q \in (0,1)$, is a central ingredient of Lorentzian optimal transport theory.

\begin{definition}[$q$-Lorentz-Wasserstein distance]
    Let $q \in (0,1)$. The $q$-\emph{Lorentz-Wasserstein distance} between $\mu, \nu \in \Prob (M)$ is defined by
    \begin{align} \label{eq: Lorentz Wasserstein distance}
        \ell_q(\mu,\nu) := \Big(\sup_{\pi \in \Pi_{\leq}(\mu,\nu)} \int \ell(x,y)^q\, \d \pi(x,y)\Big)^{\frac 1q}\in 
        \{ - \infty \} \cup [0,\infty].
    \end{align}
\end{definition}

By convention, $\ell_q(\mu,\nu):=-\infty$ if $\Pi_\leq(\mu,\nu) = \emptyset$. A causal coupling $\pi$ of $\mu$ and $\nu$ is called $\ell_q$-optimal if it attains the supremum in \eqref{eq: Lorentz Wasserstein distance}. 

Next we recall the notion of \emph{$q$-separated pairs of measures} due to McCann \cite{McCann2020ricci}, for which, in particular, the supremum in \eqref{eq: Lorentz Wasserstein distance} is attained.

\begin{definition}[$q$-separated measures] \label{def: separat}
    Let $0<q<1$. We say that the couple $(\mu,\nu)\in\Prob_c(M)^2$ is \emph{$q$-separated} provided there exist $\pi\in \Pi_{\leq}(\mu,\nu)$ and lower semicontinuous functions $u:\supp(\mu)\to \R\cup\{+\infty\}$ and $v:\supp(\nu)\to \R\cup\{+\infty\}$ such that
    \[
        u(x)+v(y) \geq \frac 1q \ell(x,y)^q \qquad \text{ for all } (x,y)\in \supp(\mu)\times \supp(\nu),
    \]
    $\supp(\pi)\subseteq S:=\{(x,y)\in \supp(\mu)\times \supp(\nu)\mid u(x)+v(y)=\frac 1q \ell(x,y)^q\}$ as well as $S\subseteq \{\ell>0\}$.  
\end{definition}

We recall that if the couple $(\mu, \nu)$ is $q$-separated by $\pi$ and $u,v$ as in Definition \ref{def: separat}, then $\pi$ is an $\ell_q$-optimal coupling and $(qu,qv)$ minimize the dual optimization problem, see \cite[Theorem 4.3]{McCann2020ricci}. Moreover, if $\pi'$ is another $\ell_q$-optimal causal coupling of $(\mu,\nu)$, then it must be concentrated on the set $S$ of Definition \ref{def: separat}. Since $u$ and $v$ are lower semicontinuous and $\ell$ is upper semicontinuous, the set $S$ is closed, and hence $\pi'$ is actually supported on $S$. Thus, $(\mu,\nu)$ is also $q$-separated by $\pi'$ and $(u,v)$.

According to \cite[Definition 1.1]{McCann2020ricci}, we call \emph{$q$-geodesic} a curve $[0,1] \ni t \mapsto \mu_t \in \Prob (M)$ satisfying
\[
    \ell_q(\mu_s,\mu_t)= (t-s)\ell_q(\mu_0,\mu_1)\in
    (0,\infty) \quad \text{for all } 0\leq s<t\leq 1.
\]

Let $\CGeo([0,1]; M)$ be the set of all maximizing causal geodesics between the endpoints parametrized on the unit interval $[0,1]$. This is a closed (hence Borel) subset of the complete and separable metric space $C([0,1];M)$ endowed with the uniform distance with respect to a background complete Riemannian metric $h$, see \cite[Lemma 9.25]{BeemBook}. Moreover, the \emph{evaluation map}
\[
\e_t:\CGeo([0,1]; M) \to M, 
\]
defined by $\e_t (\gamma) : = \gamma_t$, is continuous for any fixed $t \in [0,1]$.

\begin{definition}[Dynamical optimal coupling]
    Let $0<q<1$ and let $\mu_0,\mu_1\in\Prob(M)$ such that $-\infty\neq \ell_q(\mu_0,\mu_1)< \infty $. A \emph{dynamical optimal coupling} of $\mu_0$ and $\mu_1$ is a probability measure $\boldsymbol{\pi}\in\Prob(\CGeo([0,1]; M))$ such that $(\e_0,\e_1)_{\#}\boldsymbol{\pi}$ is an $\ell_q$-optimal coupling between $\mu_0$ and $\mu_1$.
\end{definition}

We recall that every $q$-geodesic with $q$-separated endpoints is induced by a dynamical optimal coupling, cf. \cite{Octet, Usersguide}. The proof is standard, but does not seem to exist in the literature in this setting. For the proof, we need two lemmas:

\begin{lemma} \label{lemma: gamma}
    Let $0<q<1$ and let $(\mu_0,\mu_1)\in\Prob_c(M)^2$ be probability measures that are $q$-separated by $(\pi, u,v)$. Let $\boldsymbol{\pi}$ be a dynamical optimal coupling of $\mu_0$ and $\mu_1$. Then for every $\gamma \in \supp(\boldsymbol{\pi})$ we have that 
        \[
        u(\gamma_0) + v(\gamma_1) = \tfrac{1}{q} \ell^q (\gamma_0, \gamma_1).
        \]
\end{lemma}
\begin{proof}
    Let $S$ be as in the definition of $q$-separation. Since $(x,y)\in S$ for $\pi$-a.e.\ $(x,y)$, we have $(\gamma_0,\gamma_1)\in S$ for $\bs{\pi}$-a.e.\ $\gamma$. However, since $S$ is closed, and since the map $(\e_0,\e_1):\CGeo([0,1]; M)\to M^2$ is continuous, it follows that the set $\{\gamma\in \CGeo([0,1]; M)\mid (\gamma_0,\gamma_1)\in S\}$ is closed, and hence contains $\supp(\bs{\pi})$. The claim follows easily.
\end{proof}

\begin{lemma}[Uniqueness of dynamical optimal couplings]
\label{Lemma: uniqueness of dyn opt couplings}
  Let $0<q<1$ and let $(\mu_0,\mu_1)\in\Prob_c(M)^2$ be $q$-separated probability measures. Suppose that $\bs{\pi}$ and $\bs{\pi}'$ are two dynamical optimal couplings of $\mu_0$ and $\mu_1$ satisfying $(\e_t)_\#\bs{\pi}'=(\e_t)_\#\bs{\pi}$ for some $t\in (0,1)$. Then $\bs{\pi}'=\bs{\pi}$.
 \end{lemma}

\begin{proof}
	For $0\leq s<t\leq 1$, denote by $\restr_s^t:C([0,1];M)\to C([s,t];M)$ the restriction. Since $(\e_t)_\#\bs{\pi}=(\e_t)_\#\bs{\pi}'$, we can glue together the probability measures $(\restr_0^t)_\#\bs{\pi}$ and $(\restr_t^1)_\#\bs{\pi}'$ to obtain a probability measure $\tilde {\bs{\pi}}\in \Prob(C([0,1];M))$ with $(\e_{0},\e_{1})_\# \tilde {\bs{\pi}}\in \Pi_{\leq}(\mu_0,\mu_1)$. It follows that
     \begin{align*}
        \int \ell^q(x,y)\, d(\e_0,\e_1)_\#\tilde {\bs{\pi}}(x,y) 
		&= \int \ell^q(\gamma_0,\gamma_1)\, d\tilde {\bs{\pi}}(\gamma) 
        \\[5pt]
        \text{by \cite[Lemma 5.4]{McCann2020ricci}}\quad & \geq  
        t^{1-q}\int \ell^q(\gamma_0,\gamma_t)\, d\tilde {\bs{\pi}}(\gamma) + (1-t)^{1-q}\int \ell^q(\gamma_t,\gamma_1)\, d\tilde {\bs{\pi}}(\gamma)
        \\[5pt]
        & = t \int \ell^q(\gamma_0,\gamma_1)\, d{\bs{\pi}}(\gamma) + (1-t) \int \ell^q(\gamma_0,\gamma_1)\, d{\bs{\pi}}'(\gamma) = \ell_q^q(\mu_0,\mu_1).
     \end{align*}
     Hence, $(\e_0,\e_1)_\#\tilde {\bs{\pi}}$ is optimal for $(\mu_0,\mu_1)$; in particular, the above computation must hold as an equality. Since $\tilde {\bs{\pi}}$-a.e.\ $\gamma$ is a timelike geodesic on $[t,1]$, by \cite[Lemma 5.4]{McCann2020ricci}, this implies that, for $\tilde {\bs{\pi}}$-a.e.\ $\gamma$, $\gamma_t$ must lie on a maximizing geodesic from $\gamma_0$ to $\gamma_1$ with $\ell(\gamma_0,\gamma_t)=t\ell(\gamma_0,\gamma_1)$. Since $\tilde {\bs{\pi}}$-a.e.\ $\gamma$ is a maximizing geodesic on the intervals $[0,t]$ and $[t,1]$, we conclude that $\tilde {\bs{\pi}}$-a.e.\ $\gamma$ is a maximizing timelike geodesic. Hence $\tilde {\bs{\pi}}\in \Prob(\CGeo([0,1];M))$. 
		
We have shown that $\bs{\pi},\tilde {\bs{\pi}}\in \Prob(\CGeo([0,1];M))$ with
     \[
        (\restr_0^t)_\#\tilde {\bs{\pi}}=(\restr_0^t)_\#{\bs{\pi}}.
     \]
     Since geodesics are determined by their initial point and initial velocity, this yields that $\tilde {\bs{\pi}}=\bs{\pi}$. In particular, we get
     \[
        (\restr_t^1)_\#{\bs{\pi}}=(\restr_t^1)_\#\tilde {\bs{\pi}} = (\restr_t^1)_\#\bs{\pi}',
     \]
     and we conclude as before that ${\bs{\pi}}=\bs{\pi}'$.
\end{proof}

\begin{proposition}[Relation between $q$-geodesics and dynamical optimal couplings] \label{prop: existence of geodesic lifting}
    Let $0<q<1$ and let $(\mu_0,\mu_1)\in\Prob_c(M)^2$ be $q$-separated probability measures. For a curve $(\mu_t)$ from $\mu_0$ to $\mu_1$, the following are equivalent:
    \begin{enumerate}[label=(\roman*)]
        \item $(\mu_t)$ is a $q$-geodesic.
        \item There exists a unique dynamical optimal coupling $\boldsymbol{\pi}$ such that $\mu_t=(\e_t)_{\#}\boldsymbol{\pi}$ for all $t\in [0,1]$.
    \end{enumerate}
    In this case, given $s\in (0,1)$ and $t\in [0,1]$, the coupling $(\e_s,\e_t)_\#\bs{\pi}$ is induced by a map, and it is the unique optimal coupling if $t\geq s$. 
\end{proposition}
\begin{proof}
    The fact that $(ii)$ implies $(i)$ and that $(\e_s,\e_t)_\#\bs{\pi}$ is optimal whenever $t\geq s$ easily follows from the reverse triangle inequality of $\ell_q$ (\cite[Proposition 2.9]{McCann2020ricci}). We shall prove $(i)\Rightarrow (ii)$. First observe that uniqueness of $\bs{\pi}$ is a consequence of Lemma \ref{Lemma: uniqueness of dyn opt couplings}. Next, note that our assumptions guarantee the compactness of $\supp(\mu_t)$ for all $t\in [0,1]$; indeed, since $M$ is globally hyperbolic, we have that
    \[
        \supp(\mu_t) \subseteq J^+(\supp(\mu_0))\cap J^-(\supp(\mu_1))
    \]
		is a compact set.
    
		We prove the existence of $\boldsymbol{\pi}$ by a standard gluing argument.  By the compactness of the supports, we can pick optimal couplings $\pi_{0,\frac 12}\in \Pi_{\leq}(\mu_0,\mu_{\frac 12})$ and $\pi_{\frac 12,1}\in \Pi_{\leq}(\mu_{\frac 12},\mu_1)$, and glue these couplings together to obtain $\pi_{0,\frac 12, 1}\in \Prob(M^3)$. Invoking the reverse triangle inequality of $\ell$ and the $q$-geodesy of $(\mu_t)$ shows that $\pi_{0,1}:=(\proj_0,\proj_2)_\#\pi_{0, \frac 1 2 , 1}$ is optimal for $\ell_q(\mu_0,\mu_1)$ (thus $\supp(\pi_{0,1})\subseteq S\subseteq \{\ell>0\}$) and that
    \begin{align}
        \ell(x,y)=\ell(y,z)= \frac 12 \ell(x,z)>0 \quad \text{for }\text{${\pi_{0,\frac 12, 1}}$-a.e. $(x,y,z)$}. \label{eq: maximizing}
    \end{align}
    It follows that $\pi_{0,\frac 12, 1}$-a.e.\ point $(x,y,z)$ lies on a maximizing timelike geodesic.
    Consider a Borel map 
    \[
        F:\{(x,y,z) \in M^3\mid x\leq y\leq z\}\to C([0,1]; M)
    \]
    which maps $(x,y,z)$ to a curve which is a maximizing causal geodesic on $[0,\tfrac 12]$ from $x$ to $y$ and a maximizing causal geodesic on $[\tfrac 12,1]$ from $y$ to $z$ (since the set of maximizing geodesics with fixed endpoints is non-empty and compact in $C([0,1],M)$ \cite[Lemma 9.25]{BeemBook}, such a map exists and can be chosen to be Borel measurable \cite{Dellacherie}). By our observation that $\pi_{0,\frac 12, 1}$-a.e.\ point $(x,y,z)$ lies on a maximizing timelike geodesic satisfying \eqref{eq: maximizing} and that $\pi_{0,1}$ is optimal, it follows that $\boldsymbol{\pi}:=F_\#\pi_{0,\frac 12, 1}\in \Prob(\CGeo([0,1];M))$ is a dynamical optimal coupling of $\mu_0$ and $\mu_1$. 
     To conclude the proof of $(i)\Rightarrow (ii)$, we need to show that $(\e_t)_\#\bs{\pi}=\mu_t$ holds for any $t\in [0,1]$.

Fix any $t\in (0,1)$; let us assume that $t\geq \frac 12$. Pick optimal couplings between $\mu_0$ and $\mu_{1/2}$, between $\mu_{1/2}$ and $\mu_t$, and between $\mu_t$ and $\mu_1$, and glue them together as above to obtain a dynamical optimal coupling $\bs{\pi}'$ from $\mu_0$ to $\mu_1$ with $(\e_{1/2})_\#\bs{\pi}'=\mu_{1/2}$ and $(\e_t)_\#\bs{\pi}'=\mu_t$.
Since $(\e_{1/2})_\#\bs{\pi}'=\mu_{1/2}=(\e_{1/2})_\#\bs{\pi}$, Lemma \ref{Lemma: uniqueness of dyn opt couplings} gives $\bs{\pi}'=\bs{\pi}$, and hence $\mu_t=(\e_t)_\#\bs{\pi}'=(\e_t)_\#\bs{\pi}$, proving $(ii)$.

It remains to prove that, whenever $s\in (0,1)$ and $t\in [0,1]$, the coupling $\pi_{s,t}:=(\e_s,\e_t)_\#\bs{\pi}$ is induced by a map, and it is the unique optimal coupling if $t\geq s$. Note that $\pi_{s,t}$ is supported on the compact set
     \[
        \{(\gamma_s,\gamma_t)\mid \gamma\in \supp(\bs{\pi})\}.
     \]
     Any $\gamma\in \supp(\bs{\pi})$ is a maximizing geodesic with endpoints $(\gamma_0,\gamma_1)$ belonging to the $\tfrac 1q \ell^q$-cyclically monotone set $S$ \cite[Theorem 4.3]{McCann2020ricci}. Hence, by \cite[Proposition 5.1]{McCann2020ricci}, for $\gamma \neq \tilde \gamma\in \supp(\bs{\pi})$, we have $\gamma_s\neq \tilde \gamma_s$ since $s\in (0,1)$. By \cite[Lemma 1.20]{Usersguide}, this implies that $\pi_{s,t}$ is induced by the map $T$ that is implicitly defined via $T(\gamma_s):=\gamma_t$. 
    Now suppose $t\geq s$. In the beginning of the proof, we already argued why $\pi_{s,t}$ is optimal. For uniqueness, fix any optimal coupling $\pi_{s,t}'$. Using again the gluing method from above before, we can construct a dynamical optimal coupling $\bs{\pi}'$ of $\mu_0$ and $\mu_1$ with $(\e_s,\e_t)_\#\bs{\pi}'=\pi_{s,t}'$, and again Lemma \ref{Lemma: uniqueness of dyn opt couplings} implies $\bs{\pi}'=\bs{\pi}$.
		Thus $\pi_{s,t}'=\pi_{s,t}$, proving the uniqueness.
\end{proof}

For the purposes of characterizing timelike $k$-Ricci curvature bounds via entropic convexity, we will be interested in $q$-geodesics $[0,1] \ni t \mapsto \mu_t \in \Prob_c(M)$ for which, at each fixed $t \in [0,1]$, the measure $\mu_t$ is contained in a suitably regular spacelike submanifold of the spacetime.

\begin{definition}[Locally uniformly spacelike submanifolds]
    A family of $C^1$-submanifolds $(\Sigma_i)_{i\in I}$ of $M$ is called \emph{locally uniformly spacelike} if, for all $x_0\in M$, there exists a neighbourhood $U\subseteq M$ of $x_0$ and $\eps>0$ such that
    \[
        \sup \{g_x(v,v) : i \in I, x \in U, v\in T_x\Sigma_i \text{ with } |v|_{h} = 1\} < -\varepsilon.
    \]
    Here, $h$ is some background Riemannian metric on $M$. The definition does not depend on the chosen metric. 
\end{definition}

Obviously, each $\Sigma_i$ as in the definition is spacelike. If $\tau:M\to \R$ is a temporal function (i.e.\ $\tau$ is smooth and satisfies $d_x\tau(v)>0$ for all $x\in M$ and $v\in T_xM$ future causal), then the family of submanifolds $\Sigma_t:=\tau^{-1}(t)$, $t\in \R$, is locally uniformly spacelike. This follows from a straightforward compactness argument. In particular, any collection of submanifolds contained in (different) level sets of $\tau$ is also locally uniformly spacelike.

The following definition is inspired by \cite[Definition 3.4]{Mondino/Ketterer} (compare also with Remark \ref{rem: rel. the reg.} for a possible relaxation to a more general setting).

\begin{definition}[(Locally uniformly) spacelike $k$-rectifiable $q$-geodesics]
    A $q$-geodesic $[0,1] \ni t \mapsto \mu_t \in \Prob_c(M)$ is called \emph{$k$-rectifiable} provided for every $t \in [0,1]$ there exists a $k$-dimensional $C^1$-submanifold $\Sigma_t \subseteq M$ such that $\mu_t(\Sigma_t)=1$. If the family $(\Sigma_t)_{t\in [0,1]}$ can be chosen to be (locally uniformly) spacelike, we say that $(\mu_t)$ is a \emph{(locally uniformly) spacelike $k$-rectifiable $q$-geodesic}.
\end{definition}

\subsection{The Rényi entropy}
\label{subsection: Renyi}

Given a $C^1$ spacelike $k$-dimensional submanifold $\Sigma \subseteq M$, we can consider the volume/Hausdorff measure related to it, which we denote by $\mathcal{H}^k_{\Sigma}$. We often identify $\mathcal H^k_\Sigma$ with its pushforward under the inclusion $\Sigma \hookrightarrow M$.

We say that a subset $A \subseteq M$ is \emph{$k$-negligible} provided it is negligible with respect to the $k$-dimensional Hausdorff measure of any local coordinate patch. Notice that if $\Sigma$ is a $k$-dimensional spacelike $C^1$-submanifold of $M$, then $A \subseteq \Sigma$ is $k$-negligible if and only if it is $\mathcal{H}^k_{\Sigma}$-negligible. 

We have the following consistency result: 
\begin{lemma}[$k$-Hausdorff measures agree on intersections]
    Whenever $\Sigma$ and $\Sigma'$ are two $C^1$ spacelike $k$-dimensional submanifolds, then
\begin{align} 
    \mathcal{H}^k_{\Sigma}(B)=\mathcal{H}^k_{\Sigma'}(B) \quad \forall B\subseteq \Sigma\cap \Sigma' \text{ Borel}.  \label{eqar}
\end{align}
\end{lemma}
\begin{proof}
    Trivially, \eqref{eqar} holds whenever $B$ is a $k$-negligible set. Now notice that it is sufficient to treat the case where $\Sigma$ and $\Sigma'$ can be covered by a single chart $\varphi:\Sigma\to \R^k$ and $\varphi':\Sigma'\to \R^k$, respectively.
Denote by $\tilde B$ the set of points in $B$ that are Lebesgue points with respect to $(\Sigma,\mathcal{H}^k_\Sigma)$ and $(\Sigma',\mathcal{H}^k_{\Sigma'})$.
By Lebesgue's differentiation theorem, the set $B\backslash \tilde B$ is a $k$-negligible set. Next notice that the map $h:=\varphi'\circ \varphi^{-1}|_{\varphi(\Sigma'\cap \Sigma)}$ is approximately differentiable (Definition \ref{def: approx. diff.}) at any point $y=\varphi(x)$, $x\in \tilde B$, with
\[
    \tilde Dh(y)= D\varphi'(x) \circ D\varphi^{-1}(y).
\]
It follows from the general version of the area formula for approximately differentiable functions \cite[Chapter 5.5]{gradientflows} that
\begin{align*}
    \mathcal{H}^k_{\Sigma'}(B) = \mathcal{H}^k_{\Sigma'}(\tilde B)
    &=
    \int_{\varphi'(\tilde B)} |\det D(\varphi')^{-1}(z)|\, \d z
    \\[5pt]
    &=
    \int_{\varphi(\tilde B)} |\det D(\varphi')^{-1}(h(y))|\, |\det \tilde Dh(y)|\, \d y
    \\[5pt]
    &=\int_{\varphi(\tilde B)} |\det D\varphi^{-1}(y)|\, \d y
    \\[5pt]
    &=
    \mathcal{H}^k_{\Sigma}(\tilde B) =\mathcal{H}^k_{\Sigma}(B) \, ,
\end{align*}
and so the identity in \eqref{eqar} holds.
\end{proof}

\begin{definition}[Rényi entropy]
    Let $k\in \{1,...,n-1\}$ and $k \leq k' < \infty$. Let $\mu\in\Prob(M)$ be a probability measure. If $\mu \ll\mathcal{H}^k _{\Sigma}$ for some spacelike $k$-dimensional $C^1$-submanifold $\Sigma \subset M$, we define the \emph{$(k'|k)$-Rényi entropy} of $\mu$ by
\begin{equation*}
    S_{k'|k} (\mu) := 
        - \int_{\{\rho > 0\}} \rho(x)^{1-\frac{1}{k'}} \, \d \mathcal{H}^k _{\Sigma}(x), \, \,
\mbox{ where $\mu = \rho \mathcal{H}^k_{\Sigma}$. }
\end{equation*}
\end{definition}

Notice that the Rényi entropy is well defined: Indeed, if $\mu=\rho' \mathcal{H}^k_{\Sigma'}$ for another spacelike $k$-dimensional $\Sigma'$, it is not difficult to deduce from \eqref{eqar} that 
\[
    -\int_{\{\rho > 0\}} \rho(x)^{1-\frac{1}{k'}} \, \d \mathcal{H}^k _{\Sigma}(x)
    =
    -\int_{\{\rho' > 0\}} \rho'(x)^{1-\frac{1}{k'}} \, \d \mathcal{H}^k _{\Sigma'}(x) \, .
\]

Finally, we define the \emph{generalized distortion coefficients} that were introduced in \cite{KettererComparison}. They will appear in the entropy convexity inequalities of our main results.

\begin{definition}[Generalized distortion coefficients]\label{def: distortion}
    Let $a>0$ and $\kappa:[0,a]\to \R$ be a continuous function. The classical theory of linear ordinary differential equations guarantees the existence of a unique solution $v:[0,a]\to \R$ of the equation
    \[
        v'' +\kappa v = 0,\ \quad v(0) = 0,\ v'(0)=1,
    \]
    denoted by $\sin_{\kappa}$. For $t\in[0,1]$ and $\theta\in (0,a]$, the \emph{generalized distortion coefficients} $\sigma_{\kappa}^{(t)}(\theta)$ are defined as
    \[
        \sigma_{\kappa}^{(t)}(\theta):=
        \begin{cases}
            \frac{\sin_{\kappa}(t\theta)}{\sin_{\kappa }(\theta)},&\ \text{if } \sin_{\kappa}(s\theta)>0 \text{ for all } s\in (0,1],
            \\[5pt]
            \infty,&\ \text{otherwise.}
        \end{cases}
    \]
\end{definition}

\subsection{Main results}\label{main results}

In this last subsection we discuss our main results. We refer to Remarks \ref{rem: ind. of kappa} and \ref{rem: rel. the reg.} for a comparison with the Riemannian analogues from \cite{Mondino/Ketterer}.

Recall that, whenever $(\mu_t)$ is a $q$-geodesic with $q$-separated endpoints, then $(\mu_s,\mu_t)$ is $q$-separated as well for any $0\leq s<t\leq 1$ \cite[Proposition 5.5]{McCann2020ricci}; this guarantees that $\bs{\pi}$ in the following theorem is unique (see Proposition \ref{prop: existence of geodesic lifting}).

The first result we present is the characterization of upper timelike $1$-Ricci curvature bounds.

\begin{theorem}[Upper timelike $1$-Ricci curvature bounds]\label{upper}
    Fix $0<q<1$. Let $K\in \R$. Then the following statements are equivalent:
    \begin{enumerate}[label= (\roman*)]
        \item  $\TRic_1 \leq K$.
        \item Let $(\hat \mu_t)$ be a locally uniformly spacelike $1$-rectifiable $q$-geodesic with $q$-separated endpoints. Let $t_0,t_1\in (0,1)$ with $t_0<t_1$ and consider the $q$-geodesic $\mu_t = \hat \mu_{\tau(t)}$, where  $\tau(t):=(1-t)t_0+tt_1$. Let $\{\Sigma_t\}_{t \in [0,1]}$ be a locally uniformly spacelike family of $1$-dimensional $C^1$-submanifolds such that $\mu_t \ll \mathcal{H}^1_{\Sigma_t}$. Suppose that the dynamical optimal coupling $\bs{\pi}$ associated to $(\mu_t)$ satisfies the following orthogonality condition: 
        \begin{align}
           \quad \dot \gamma_t \perp T_{\gamma_t}\Sigma_t \qquad \text{ for $\bs{\pi}$-a.e.\ $\gamma$ and $t=0,1$}. \tag{OC} \label{eqam3}
        \end{align}
        Then, denoting by $\rho_t$ the $\mathcal H^1_{\Sigma_t}$-density of $\mu_t$, we have for all $t\in [0,1]$ that
        \begin{align} \label{eq: upper Renyi}
            \mathcal{H}^1_{\Sigma_t}(\{\rho_t>0\})
            \leq 
            \int \sigma_{K}^{(1-t)}(\ell(\gamma_{0},\gamma_{1}))\, \rho_{0}(\gamma_{0})^{-1}+
            \sigma_{K}^{(t)}(\ell(\gamma_{0},\gamma_{1}))\, \rho_{1}(\gamma_{1})^{-1}\, \d\bs{\pi}(\gamma).
        \end{align}
    \end{enumerate}
    In the case of $K = 0$ the inequality in $(ii)$ becomes
    \[
    \mathcal{H}^1_{\Sigma_t}(\{\rho_t>0\}) \leq (1-t) \mathcal{H}^1_{\Sigma_0}(\{\rho_0>0\}) + t \mathcal{H}^1_{\Sigma_1}(\{\rho_1>0\})
    \]
\end{theorem}

Before we state our results concerning lower bounds, we introduce some notation that will be needed in the statements. The statements made below will be proved over the course of the article.

Let $0<q<1$ and $(\mu_0,\mu_1) \in \Prob_c (M)^2$ be $q$-separated probability measures. Let $(\mu_t)$ be a locally uniformly spacelike $k$-rectifiable $q$-geodesic connecting $\mu_0$ to $\mu_1$ with associated dynamical optimal coupling $\bs{\pi}$, and let $(\Sigma_t)_{t \in[0,1]}$ be a locally uniformly spacelike family of $k$-dimensional $C^1$-submanifolds with $\mu_t \ll \mathcal{H}^k_{\Sigma_t}$. 

Fix $s \in (0,1)$, then, for any $t\in [0,1]$, the coupling $(\e_s,\e_t)_\#\bs{\pi}$ is induced by a map
\begin{align}
F_s^t : \Sigma_s \longrightarrow M \label{eq: optimal map}
\end{align}
and, whenever $t\geq s$, it is the unique optimal coupling (Proposition \ref{prop: existence of geodesic lifting}). We denote the approximate limit resp.\ approximate differential of $F^t_s$ by $\tilde F_s^t(z)$ resp.\ $\tilde DF_s^t(z)$. See Subsection \ref{sec: approx differentiability} for the definitions. 

\begin{proposition} \label{pro: main res}
     There is a $\mu_s$-negligible set $N_s \subseteq \Sigma_s$ such that $F_s^t$ is  approximately differentiable at $z\in \Sigma_s\backslash N_s$ for all $t\in [0,1]$. In addition, for any $v\in T_z\Sigma_s$, the map
        \[
            [0,1]\ni t\mapsto A_s^t(z)[v]:= \tilde DF_s^t(z)[v]
        \]
        is a smooth vector field along the geodesic $[0,1] \ni t\mapsto \tilde F_s^t(z) \in M$. 
        Moreover, $A_s^t(z)$ maps $T_z\Sigma_s$ isomorphically to the spacelike subspace $\emph{Im} (A_s^t(z)) \subset T_{\tilde F_s^t(z)} M$ for all $t\in [0,1]$, and  the linear maps
        \begin{align*}
            B_s^{t,\perp}(z) := \proj_{\emph{Im}(A_s^t(z))^\perp}\circ A_s^t(z)'\circ A_s^t(z)^{-1} \, , \qquad 
             D_s^t(z):=B_s^{t,\perp}(z){^\ast} \circ B_s^{t,\perp}(z)
        \end{align*}
        are well-defined. Here, $A_s^t(z)'$ is the pointwise-defined linear map given by $A_s^t(z)'[v]:=(A_s^t(z)[v])'$, and $'=\frac{D}{\partial t}$ denotes the covariant derivative. Furthermore, $B_s^{t,\perp}(z){^\ast}$ denotes the adjoint of $B_s^{t,\perp}(z)$.
\end{proposition}

Finally, using the linear maps $D_s^t(z)$ constructed in Proposition \ref{pro: main res}, we define for $\bs{\pi}$-a.e.\ $\gamma$ the map $\kappa_\gamma:[0,\ell(\gamma_0,\gamma_1)]\to \R$ by the identity
\begin{align}
\label{eq: kappa gamma}
        \ \kappa_{\gamma}(t \ell(\gamma_0,\gamma_1)) := \frac{1}{\ell(\gamma_0,\gamma_1)^2} \, \tr{\left [ D_s^t(\gamma_s) \right ]} \, ,
\end{align}
where $t \in [0,1]$. 
We also define 
\[
    \kappa_{\gamma}^-:[0,\ell(\gamma_0,\gamma_1)]\to \R,\ \kappa_{\gamma}^-(\tau):=\kappa_\gamma(\ell(\gamma_0,\gamma_1)-\tau).
\]
One can show that the construction of $\kappa_{\gamma}$ is independent of the choice of $s \in (0,1)$ which we made at the beginning, cf.\ Remark \ref{rmc}. Moreover, the definition of $\tilde DF_s^t(z)$ is independent of the choice of the $C^1$-submanifold $\Sigma_s$.

We can now state our result concerning lower $k$-Ricci curvature bounds.
This result again requires an additional orthogonality condition on the $q$-geodesics, namely \eqref{eqam3}. See Remark \ref{rem: ind. of kappa} for a comparison with \cite{Mondino/Ketterer}.

\begin{remark} It is clear that the vector field $t\in [0,1]\mapsto A_s^t(z)[v]$ is a Jacobi field. Together with the orthogonality condition \eqref{eqam3} it follows that $A_s^t(z)[v]\perp \dot \gamma_t$ and $A_s^t(z)'[v]\perp \dot \gamma_t$ for all $t\in [0,1]$, and consequently, when we consider the case $k=n-1$, we have  
$$\im B_s^{t, \perp}(z)=\{0\},  \quad \im B_s^t(z)\subseteq \im A_s^t(z)=\{ \dot \gamma_t\}^\perp \quad \mbox{as well as} \quad \tr\left[ D_s^t(\gamma_s)\right]=0.$$
\end{remark}

\begin{theorem}[Lower timelike $k$-Ricci curvature bounds]\label{lower2}
    Fix $0<q<1$. Let $K\in \R$ and $k\in \{1,...,n-1\}$. Then the following statements are equivalent:
    \begin{enumerate}[label= (\roman*)]
        \item $\TRic_k \geq K$,
        \item Let $(\mu_t)$ be a locally uniformly spacelike $k$-rectifiable $q$-geodesic with $q$-separated endpoints. Let $\{\Sigma_t\}_{t \in [0,1]}$ be a locally uniformly spacelike family of $k$-dimensional $C^1$-submanifolds such that $\mu_t \ll \mathcal{H}^k_{\Sigma_t}$, and let $\mu_t = \rho_t \mathcal H^k_{\Sigma_t}$. Suppose that the associated dynamical optimal coupling $\bs{\pi}$ satisfies the orthogonality condition \eqref{eqam3}. Then, for all $k'\geq k$ and $t\in [0,1]$, it holds that
        \begin{align}
            S_{k'|k} (\mu_t) \leq 
            -\int \sigma_{\frac{K-\kappa_\gamma^-}{k'}}^{(1-t)}(\ell(\gamma_{0},\gamma_{1}))\, \rho_{0}(\gamma_0)^{-\frac{1}{k'}}+
            \sigma_{\frac{K-\kappa_\gamma}{k'}}^{(t)}(\ell(\gamma_{0},\gamma_{1}))\, \rho_{1}(\gamma_1)^{-\frac{1}{k'}}\, \d \bs{\pi}(\gamma). \label{eqau2}
        \end{align}
        
        \item The result in (ii) holds for $k'=k$.
    \end{enumerate}
\end{theorem}

For $k =1$, we also give an alternative characterization of timelike lower $1$-Ricci bounds in terms of restspace geometry, cf.\ Section \ref{s6} and Theorem \ref{theorem: restspace TLRic1 below}.

\begin{remark}
    
        If $k=n-1$, then $\kappa_\gamma= \kappa_\gamma^-=0$ for $\boldsymbol{\pi}$-a.e. $\gamma$ and  inequality \eqref{eqau2} actually is
         \begin{align}
            S_{k'|k} (\mu_t) \leq 
            -\int \left\{{\textstyle\sigma_{\frac{K}{k'}}^{(1-t)}(\ell(\gamma_{0},\gamma_{1}))\, \rho_{0}(\gamma_0)^{-\frac{1}{k'}}+
            \sigma_{\frac{K}{k'}}^{(t)}(\ell(\gamma_{0},\gamma_{1}))\, \rho_{1}(\gamma_1)^{-\frac{1}{k'}}}\right\} \d \bs{\pi}(\gamma). 
        \end{align}
\end{remark}

As  a  consequence of the previous remark we obtain a characterization of the Strong Energy Condition in term of convexity of the Renyi entropy along optimal transport supported on $(n-1)$-dimensional spacelike submanifolds. 
\begin{corollary}[The Strong Energy Condition]
    The following statements are equivalent:
    \begin{enumerate}[label= (\roman*)]
        \item $\TRic\geq 0$, i.e. the Strong Energy Condition holds,
        \item Let $(\mu_t)$ be a locally uniformly spacelike $(n-1)$-rectifiable $q$-geodesic with $q$-separated endpoints Let $\{\Sigma_t\}_{t \in [0,1]}$ be a locally uniformly spacelike family of $(n-1)$-dimensional $C^1$-submanifolds such that $\mu_t(\Sigma_t) = 1$, and $\mu_t = \rho_t \mathcal H^{n-1}_{\Sigma_t}$. Suppose that the associated dynamical optimal coupling $\bs{\pi}$ satisfies the orthogonality condition \eqref{eqam3}. Then, for all $N\geq n$, it holds that
        \begin{align}
            S_{N-1|n-1} (\mu_t) \leq 
            (1-t)   S_{N-1|n-1} (\mu_0) + t   S_{N-1|n-1} (\mu_1).
        \end{align}
        \item The result in (ii) holds for $N=n$.
    \end{enumerate}
\end{corollary}
An application of Jensen's inequality yields a Lorentzian, $(n-1)$-dimensional, spacelike Brunn-Minkowski inequality: 
\begin{corollary}[$(n-1)$-dimensional, spacelike Brunn-Minkowski inequality] Assume that timelike Ricci curvature is bounded from below $K\in \R$. 
Consider a spacelike  $(n-1)$-rectifiable $q$-geodesic $(\mu_t)$ as before connecting the $q$-separated measures $\overline{\mu}_0$ and $\overline{\mu}_1$ given
$$\mathcal H^{n-1}_{\Sigma_j}(A_j)^{-1}\mathcal H^{n-1}_{\Sigma_j}|_{A_j}=: \overline \mu_j, \ j=0,1$$
for two subsets $A_0$ and $A_1$ in $\Sigma_0$ and $\Sigma_1$, respectively. Suppose that the associated dynamical optimal coupling $\boldsymbol{\pi}$ satisfies the condition \eqref{eqam3}. Then
$$\mathcal H^{n-1}_{\Sigma_t}(\supp \mu_t)^{\frac 1 {N-1}}\geq  \sigma_{\frac{K}{N-1}}^{(1-t)}(\hat \Theta)\mathcal H^{n-1}_{\Sigma_0}(A_0)^{\frac{1}{N-1}}  +  \sigma_{\frac{K}{N-1}}^{(t)}(\hat \Theta)\mathcal H^{n-1}_{\Sigma_1}(A_1)^{\frac 1 {N-1}}$$ for $N-1\geq n-1$
where 
$$\hat \Theta:= \begin{cases} \min_{\gamma \in \supp \boldsymbol \pi}  \ell(\gamma_0, \gamma_1) & \mbox{ if } K\geq 0,\\
\max_{\gamma\in \supp \boldsymbol \pi} \ell(\gamma_0, \gamma_1) & \mbox{ if } K<0. \end{cases}$$
\end{corollary}

\begin{remark}[Orthogonality condition and the dependence on $\kappa_\gamma$]\label{rem: ind. of kappa}
    The orthogonality condition is needed in the characterization of both the upper and lower bounds, albeit partly for different reasons. For both theorems, this assumption is needed because we have defined timelike $k$-Ricci curvature bounds only for vectors $v$ and $k$-planes $\Pi$ that are orthogonal, in order to be consistent with sectional curvature in the case $k=1$. We could also have defined timelike $k$-Ricci curvature bounds for general timelike vectors and spacelike $k$-planes, as was done in the Riemannian framework in \cite{Mondino/Ketterer}. Had we done so, we would obtain a characterization of lower timelike $1$-Ricci curvature bounds without the orthogonality condition.

    However, for the upper $1$-Ricci and for the lower $k$-Ricci curvature bounds with $k\geq 2$, there are two additional, distinct reasons for imposing the orthogonality condition. Both of these reasons are automatically satisfied in the Riemannian setting due to the positive definiteness of the metric tensor and the linearity of the optimal transport problem, respectively (see below), which is why the condition is not needed in \cite{Mondino/Ketterer}.
    
    \textbf{Upper bounds:} The sign of $\tr \left [ D_s^t(z) \right ]$ determines whether the distortion coefficients can be chosen independently of $\kappa_\gamma$. In general, if $\tr \left [D_s^t(z)\right ]$ is non-positive (respectively, non-negative), then the distortion coefficients appearing in the characterization of the lower (respectively, upper) $k$-Ricci curvature bounds can be chosen independently of $\kappa_\gamma$. Assumption \eqref{eqam3} in Theorem \ref{upper} ensures that $\tr \left [D_s^t(z) \right ]$ is non-negative. In the Riemannian analogue of Theorem \ref{upper}, the linear map $D_s^t(z)$ always has non-negative trace because of the positive definiteness of the metric tensor. 

    \textbf{Lower bounds:} The orthogonality condition is not needed in the Riemannian setting for $W_2$-geodesics. It arises in the Lorentzian setting (for $k>1$) due to the non-linearity of the Lorentzian optimal transport problem, which is inherited from the choice of the parameter $0<q<1$ compared to $p=2$ in \cite{Mondino/Ketterer}.
\end{remark}

\begin{remark}[Relaxation to rectifiable sets]\label{rem: rel. the reg.}
    The characterization of upper $1$- and lower $k$-Ricci curvature bounds in the Riemannian setting established in \cite{Mondino/Ketterer} is formulated for Wasserstein geodesics $(\mu_t)$ in $(\Prob(M),W_2)$, where each $\mu_t\ll\mathcal{H}^k$ is concentrated on a countable union of $k$-dimensional Lipschitz submanifolds. In this paper, we instead assume that $\mu_t$ is concentrated on a $C^1$ submanifold. This assumption is used solely to simplify the exposition; all of our results extend, with only minor modifications, to countable unions of (locally uniformly spacelike) Lipschitz submanifolds. Indeed, by Whitney's extension theorem, every Lipschitz submanifold can be covered, up to an $\mathcal{H}^k$-negligible set, by a countable union of $C^1$ submanifolds, and one checks that our arguments remain valid in this setting. Nevertheless, in light of \eqref{eqam3} and related conditions which appear in our context, our choice of setting is appropriate.
\end{remark}

\begin{remark} (Global timelike sectional curvature bounds)
    The notion of timelike sectional curvature bounds from below (or above) is equivalent to a synthetic formulation using timelike geodesic triangles in a suitable comparison neighborhood, see \cite{BKOR25} for more details and the proof of the equivalence. If the comparison neighborhoods coincide with the whole manifold it is said that $(M,g)$ satisfies timelike sectional curvature bounds globally. For globally hyperbolic spacetimes, the notion of timelike sectional curvature bounds from below implies the global version, see \cite[Theorem 3.6]{BHNR25}. Hence, Theorem \ref{lower2} for $k = 1$ actually gives an equivalent characterization of global timelike sectional curvature bound from below, cf.\ Remark \ref{Remark: k = 1 and k = n-1}.  On the other hand, if $(M,g)$ is future $1$-connected, an upper sectional curvature bound by zero is equivalent to its global version, see \cite[Corollary 4.9]{EG25+}. In particular, if $(M,g)$ is future $1$-connected, then Theorem \ref{upper} for $K = 0$ gives an equivalent characterization of global timelike sectional curvature bounds from above by zero.
\end{remark}

\section{Approximate differentiability and \texorpdfstring{$q'$}{q}-gradients}
\label{section: approx diff and q-gradients}

\subsection{Definitions} \label{sec: approx differentiability}

In this subsection, we introduce several technical tools and concepts that will be used frequently throughout the paper. As always, $(M,g)$ is assumed to be a globally hyperbolic spacetime. 

We start by recalling the definition of $q'$-gradient following \cite{Mondino/Suhr}. Let $0<q<1$ and suppose that a function $u:M\to \R\cup\{\pm\infty\}$ is differentiable at $x\in u^{-1}(\R)$ with timelike gradient $\nabla u(x)$, then we define its \emph{$q'$-gradient} as 
    \begin{align}
    \nabla^{q'} u(x) := -|\nabla u(x)|_g^{q'-2}\, \nabla u(x) \, , \label{eq: q-gradient}
    \end{align}
where $q'$ is the conjugate exponent to $q$, i.e. $\frac 1q +\frac 1{q'} =1$.

\begin{remark}[Hamiltonian formalism]\label{rmb}
    Let us recall (cf.\ \cite{MinguzziCone, McCann2020ricci}) the $q$-Lagrangian and $q'$-Hamiltonian, where $q \in (0,1)$ and $q' < 0$ is its conjugate index. These are related via the classical Legendre transformation. Indeed, the $q'$-Hamiltonian $H(\cdot,\cdot;q'):T^*M\to \R\cup\{+\infty\}$ is defined by
    \[
        H(x,p;q'):=
        \begin{cases}
            - \frac{1}{q'} |p|_{g}^{q'} &\text{ if $p\in T^*_xM$ is past directed timelike},
            \\
            +\infty &\text{ otherwise.}
        \end{cases}
    \] 
    The corresponding dual $q$-Lagrangian $L(\cdot,\cdot;q):TM\to \R \cup\{+\infty\}$ is given by
    \[
        L(x,v;q):=
        \begin{cases}
            -\frac{1}{q} |v|_{g}^q, &\text{ if $v\in T_xM$ is future directed causal},
            \\
            +\infty, &\text{ otherwise.}
        \end{cases}
    \]
    Let $u: M \rightarrow \R \cup \{ \pm \infty\}$ be a function that is differentiable at $x \in u^{-1}(\R) \subseteq M$ with past directed timelike gradient. Then we have the identity $\nabla^{q'} u(x) = DH(x,du(x);q')$. 
\end{remark}

In the following lemma we explicitly compute the $q'$-gradient of the time separation function raised to the power $q$ along intermediate points of a maximizing timelike geodesic.

\begin{lemma}[$q'$-gradient of $q$-th power of time separation] \label{lb}
    Let $0<q<1$ and let $\gamma:[0,1]\to M$ be a future directed timelike maximizing geodesic. Let $s\in (0,1)$, $t\in [0,1]$, and define $x:=\gamma_s$ and $y:=\gamma_t$. If $s<t$, the map $\ell_y(\cdot):=\ell(\cdot,y)$ is smooth at $x$ while if $s>t$ the map $\bar \ell_y(\cdot):=\ell(y,\cdot)$ is smooth at $x$. In particular, we have
    \begin{align}
        \nabla^{q'} \, \tfrac{1}{q} \ell_y^q(x) =(t-s)\dot \gamma_s,  \quad \text{if $s<t$, and }  \quad 
        \nabla^{q'} \, \tfrac{1}{q} \bar \ell_y^q (x)=(t-s)\dot \gamma_s, \quad \text{if $s>t$}.
          \label{eqm}
    \end{align}
    Thus
    \begin{align}
    \exp_x \left (\nabla^{q'}\, \tfrac{1}{q} \ell_y^q(x) \right )=y,  \quad \text{if $s<t$, and }  \quad 
    \exp_x \left (\nabla^{q'}\, \tfrac{1}{q} \bar \ell_y^q(x) \right )=y,\quad \text{if $s>t$}
    \label{eqah}
    \end{align}
\end{lemma}
\begin{proof}
    We only consider the case $s<t$ since the other is analogous. The smoothness of $\ell_y$ at $x$ follows from the fact that $x$ lies in the relative interior of a timelike maximizing geodesic, and so it is not part of the past timelike cut locus of $y$. It is well-known, see for instance \cite[Theorem 3.6]{McCann2020ricci}, that the gradient of $\ell_y$ at $x$ is given by 
    \begin{align}
        \nabla \ell_y(x) =-\frac{\dot \gamma_s}{|\dot \gamma_s|_g}. \label{eq: grad of ell}
    \end{align}
    Thus, the formulas in \eqref{eqm} are a consequence of the chain rule. In particular, \eqref{eqah} follows by the definition of the exponential map.
\end{proof}

Let us now introduce the concepts of approximate limit, approximate continuity and approximate differentiability.

\begin{definition}[Approximate limit and continuity]\label{def: approx. limit}
    Let $\Sigma_1,\Sigma_2$ be $C^1$ manifolds, and $B\subseteq \Sigma_1$ be a Borel subset. A Borel function $F:B\to \Sigma_2$ is called \emph{approximately continuous} at $x\in B$ if there exists a Borel function $G:\Sigma_1\to \Sigma_2$, continuous at $x$, such that $\{F= G\}\cap B$ has density\footnote{I.e.\ in some (hence any) coordinate system, we have $\frac{|\{F= G\}\cap B\cap B_r(x)|}{|B_r(x)|}\to 1$ as $r\to 0$.} $1$ at $x$. In this case, the \emph{approximate limit} is defined as
    \[
        \tilde F(x):=G(x).
    \]
\end{definition}

We require $x\in B$ but not $F(x)=G(x)$; however, it follows from Lebesgue's differentiation theorem and Lusin's theorem that any Borel measurable function is approximately continuous at a.e.\ point with $F(x)=\tilde F(x)$.  

\begin{definition}[Approximate differentiability]\label{def: approx. diff.}
    Let $\Sigma_1,\Sigma_2$ be $C^1$ manifolds, and $B\subseteq \Sigma_1$ be a Borel subset. A Borel function $F:B\to \Sigma_2$ is called \emph{approximately differentiable} at $x\in B$ if there exists a Borel function $\tilde F:\Sigma_1\to \Sigma_2$, differentiable at $x$, such that $\{F= \tilde F\}\cap B$ has density $1$ at $x$. In this case, the \emph{approximate differential} is defined as
    \[
        \tilde DF(x):=D\tilde F(x):T_x\Sigma_1\to T_{\tilde F(x)}\Sigma_2.
    \]
\end{definition}

Notice that, in this case, $\tilde F(x)$ coincides with the approximate limit of $F$ at $x$; hence the notions are consistent.

\begin{remark}[Approximate covariant derivative]\label{rem: appr. cov. der}
    Let $(N,h)$ be a pseudo-Riemannian manifold, $\Sigma\subseteq N$ be a $C^1$ submanifold of $N$, and $B\subseteq \Sigma$ be a Borel subset. Suppose that the Borel vector field $X:B\to TN$ along $B\hookrightarrow N$ is approximately differentiable at $x\in B$ in the sense of Definition \ref{def: approx. diff.}. Then there exists a Borel vector field $\tilde X:\Sigma\to TN$ along $\Sigma\hookrightarrow N$, differentiable at $x$, such that $\{X= \tilde X\}\cap B$ has density $1$ at $x$. We define the \emph{approximate covariant derivative} of $X$ as
    \begin{equation*}
        \tilde \nabla_v X(x):= \nabla_v \tilde X(x)\in T_xN,\quad v\in T_x\Sigma.
    \end{equation*}
    In any local coordinate system $(x^1,...,x^n)$ of $N$, we can write
        \[
            X(x) = \sum_{i=1}^n X^i(x) \frac{\partial}{\partial x^i}\bigg|_x
        \]
        with functions $X^i:B\to \R$. It follows that $X$ is approximately differentiable at $x$ if and only if the functions $X^i$ are approximately differentiable at $x$. In this case,
        \[
            \tilde \nabla_v X(x) = 
            \sum_{i=1}^n \tilde DX^i(x)[v] \frac{\partial}{\partial x^i}\bigg|_x + \sum_{i,j,k=1}^n \tilde X^i(x) v^j \Gamma_{ij}^k(x) \frac{\partial}{\partial x^k}\bigg|_x,\quad v\in T_x\Sigma.
        \]
\end{remark}

\subsection{Covariant derivative of the $q'$-gradient}
\label{subsec: covar derivative of q-gradient}

In this subsection, the goal is to study the approximate covariant derivative of the $q'$-gradient $\nabla^{q'}u$ of a suitably regular function $u:M\to \R\cup\{\pm\infty\}$. For the applications in this paper, $\nabla^{q'} u$ will not be approximately differentiable on $M$, but only when restricted to a suitable $C^1$-submanifold $\Sigma\subseteq M$. Specifically the low regularity of $\Sigma$ provides many difficulties.

\begin{remark}[Positive definite maps for indefinite metrics]
     Let $(V,g)$ be a real pseudo-Riemannian vector space. We say that the self-adjoint endomorphism $L:V\to V$ is positive semidefinite (resp.\ definite) provided
    \[
        g(Lv,v)\geq 0 \quad \forall v\in V \quad (\text{resp.\ } g(Lv,v)> 0 \quad \forall v\in V\backslash \{0\}). 
    \]
    Equivalently, the bilinear form $(v,w)\mapsto g(Lv,w)$ is positive semidefinite (resp.\ definite). We emphasize that, if $g$ is not of Riemannian signature, then positive semidefiniteness (resp.\ definiteness) is not equivalent to non-negativity (resp.\ positivity) of the eigenvalues.
\end{remark}

In order to study the approximate covariant derivative of the $q'$-gradient along $\Sigma\hookrightarrow TM$, we first show how this problem can be reduced to computing the covariant derivative of the gradient vector field $\nabla u$ along $\Sigma\hookrightarrow TM$.
Recall that the set of differentiability points of a Borel map $u:M\to \R\cup\{\pm \infty\}$ forms a Borel set \cite[Remark 1.2.6]{gigli_pasqualetto}. We denote this set by $\dom(\nabla u)$. 

\begin{lemma}[Covariant derivative of the $q'$-gradient]\label{lc}
    Let $0<q<1$ and $u:M\to \R\cup\{\pm\infty\}$ be a Borel function. Let $\Sigma\subseteq M$ be a $C^1$ submanifold and $B\subseteq \dom(\nabla u)\cap \Sigma$ a Borel set. Suppose that the vector field $X$ along $B\hookrightarrow TM$, given by
    \[
    X:=(\nabla u)|_{B}:B\to TM,
    \]
    is everywhere timelike, continuous and approximately differentiable at $x$. Then $Y:=(\nabla^{q'} u)|_{B}$ is approximately differentiable at $x$, and there exists a positive definite linear map $A(x,\nabla u(x)):T_xM\to T_xM$ such that
    \begin{align}
        \tilde \nabla_v Y(x) = A(x,\nabla u(x))[\tilde \nabla_v X(x)] \quad \forall v\in T_x\Sigma. \label{eqt}
    \end{align}
\end{lemma}
\begin{proof}
    Since $X$ is everywhere timelike, $Y$ is well-defined on $B$. By the continuity and the approximate differentiability of $X$, we may differentiate \eqref{eq: q-gradient}; using the compatibility of the connection with the metric, we obtain
    \[
        \tilde \nabla_v Y(x)
        =
        (2-q')|\nabla u(x)|_g^{q'-4}g(\tilde \nabla_v X(x),\nabla u(x))\, \nabla u(x) - |\nabla u(x)|_g^{q'-2}\, \tilde \nabla_vX(x).
    \]
    Notice that continuity of $X$ at $x$ implies $\tilde X(x)=X(x)=\nabla u(x)$. Therefore, \eqref{eqt} holds if we define 
    \begin{align}
        A(x,\nabla u(x))[w]:=(2-q')|\nabla u(x)|_g^{q'-4}g(w,\nabla u(x))\, \nabla u(x) - |\nabla u(x)|_g^{q'-2}\, w. \label{eqy}
    \end{align}
    Decomposing $w$ into parallel and orthogonal components with respect to $\nabla u(x)$, it is not difficult to see that $A(x,\nabla u(x))$ is positive definite, see for instance \cite[Lemma 3.1]{McCann2020ricci} or \cite[Lemma 2.1]{Mondino/Suhr}.
\end{proof}

\begin{remark}
        Let $H$ be the Hamiltonian from Remark \ref{rmb}, and let $D^2H$ denote its fiber Hessian. Under suitable identifications, we may view $D^2H$ as a $(1,1)$-tensor field; then we have
        \[
            A = D^2H(x,du(x);q')
        \]
        whenever $du(x)$ is past directed timelike.
\end{remark}

Now we study the covariant derivative of $\nabla u$ along $\Sigma\hookrightarrow TM$. The remainder of this subsection is devoted to the technical proof of the following lemma. We emphasize the proof becomes much simpler when $\Sigma$ is assumed to be smooth.

\begin{lemma}[Self-adjointness]\label{lem: self-adjoint}
     Let $U\subseteq M$ be an open set and $u:U\to \R$ be a locally semiconcave  function. Let $\Sigma\subseteq M$ be a $C^1$ pseudo-Riemannian submanifold and let $B\subseteq \dom(\nabla u)\cap \Sigma$ be a Borel set such that $\nabla u$ is locally Lipschitz on $B$. Suppose that the vector field $X:=(\nabla u)|_{B}$ along $B\hookrightarrow TM$ is approximately differentiable at $x\in B$. Then the linear map
    \begin{align}
        T_x\Sigma \to T_x\Sigma,\ v\mapsto \proj_{T_x\Sigma}(\tilde \nabla_v X(x)), \label{eqbc}
    \end{align}
    is self-adjoint.
\end{lemma}

In order to prove this lemma, we need some results from non-smooth analysis.

\begin{definition}[Local semiconcavity]
    A function defined on an open subset of a smooth manifold is called \emph{locally semiconcave} if it is semiconcave in local coordinates.
\end{definition}

\begin{definition}[Hessian of semiconcave functions]\label{def: Hessian}
    Let $(N,h)$ be a smooth pseudo-Riemannian manifold, $U\subseteq N$ open, and let $u:U\to \R$ be locally semiconcave. A self-adjoint linear operator $A:T_xN\to T_xN$ is called an \emph{Alexandrov Hessian} for $u$ at $x \in \emph{Dom}(\nabla u)$ provided
    \begin{align}
       u(\exp_x(v)) = u(x) + h(\nabla u(x),v) +\frac 12 h(Av,v)+o(|v|^2) \qquad \text{ as } v \rightarrow 0, \label{eq: hessian}
    \end{align}
    where $|\cdot|$ denotes any Euclidean norm on $T_xN$.
\end{definition}

It is a well-known consequence of Alexandrov's Theorem \cite[Theorem 14.1]{Villani}, generalized to Riemannian manifolds by Bangert \cite{bangert}, that any locally semiconcave function $u: U \rightarrow \R$ as in the previous definition admits an Alexandrov Hessian at a.e.\ point and $\nabla u$ has locally bounded variation. The operator $A$ is unique and we denote it by $\nabla^2 u(x)$. The notation is consistent with the smooth case, where \eqref{eq: hessian} follows from differentiating $u(\exp_x(tv))$ twice w.r.t.\ $t$.

\begin{remark}[Extrinsic vs intrinsic derivative] \label{rem: extr. vs intr.}
    We introduce some notation exclusively for the proof of Lemma \ref{lem: self-adjoint}. Suppose that $\Sigma\subseteq M$ is a smooth pseudo-Riemannian submanifold. 
    \begin{enumerate}[label =(\alph*)]
        \item Suppose that $X:\Sigma\to T\Sigma$ is a vector field on $\Sigma$, which is approximately differentiable at $x$. Since $T\Sigma\subseteq TM$, we can consider $X$ as a vector field along $\Sigma\hookrightarrow TM$ and differentiate it in the sense of Remark \ref{rem: appr. cov. der}. However, since $\Sigma$ is pseudo-Riemannian, we can also consider the intrinsic approximative covariant derivative w.r.t.\ the metric structure on $\Sigma$. We shall denote it by $\tilde \nabla^{\Sigma}X(x)$. The following identity holds:
        \[
            \tilde \nabla_v^\Sigma X(x)= \proj_{T_x\Sigma}(\tilde \nabla_v X(x)).
        \]
    \item Whenever $u:\Sigma\to \R$ is differentiable at $x$, we denote the intrinsic gradient of $u$ by $\nabla^\Sigma u$. Notice that, whenever $\tilde u:M\to \R$ is an extension of $u$ that is differentiable at $x$, then
    \[
        \nabla^\Sigma u(x) = \proj_{T_x\Sigma}(\nabla \tilde u(x)).
    \]
    Moreover, if $u$ is locally semiconcave and admits an Alexandrov Hessian at $x$ in the sense of Definition \ref{def: Hessian}, then we denote its Hessian by $\nabla^{2,\Sigma}_v u(x),\ v\in T_x\Sigma$.
    \end{enumerate}
\end{remark}

\begin{proof}[Proof of Lemma \ref{lem: self-adjoint}]
    Since $u$ is locally semiconcave on $U$ and $\nabla u$ is locally Lipschitz on $B$, after possibly replacing $B$ by its intersection with a small coordinate ball around $V$, Whitney's extension theorem \cite[Theorem 2.13]{Klartagwhitneythm} ensures the existence of a $C^{1,1}_{loc}$-function $\tilde u:M\to \R$ with
    \[
        \tilde u = u \quad \text{ and } \quad \nabla \tilde u = \nabla u \quad \text{ on } V \cap B.
    \]
     The idea to show that the map in \eqref{eqbc} is self-adjoint is to reduce the problem to the case where $u$ is replaced by $\tilde u$ and $\Sigma$ is replaced by a smooth submanifold $\tilde \Sigma$, so that properties of the Alexandrov-Hessian can be used.
    
    Since $X$ is approximately differentiable at $x$ and $\nabla \tilde u$ agrees with $X$ on $B$, it follows that the restricted vector field $(\nabla \tilde u)|_{\Sigma}:\Sigma\to TM$ along $\Sigma\hookrightarrow TM$ is approximately differentiable at $x$ as well with the same derivative. Since $(\nabla \tilde u)|_{ \Sigma}$ is locally Lipschitz, it is in fact differentiable at $x$. Thus
    \[
        \nabla_v (\nabla  \tilde u)|_{\Sigma}(x) =\tilde \nabla_v X(x) \quad \forall v\in T_x\Sigma.
    \]
    Fix any background Riemannian metric $\tilde g$. Let $\eps>0$ be such that $\exp_{x}$ acts diffeomorphically on the ball $B^{\tilde g}_{\eps}(0)\subseteq T_{x}M$, and set $U:=\exp_x(B^{\tilde g}_\eps(0))$. Here $\exp$ is still the exponential map w.r.t. the pseudo-Riemannian metric $h$. Define the smooth pseudo-Riemannian manifold
    \[
        \tilde \Sigma := \{\exp_{x}(v)\mid v\in T_{x}\Sigma,\ |v|_{\tilde g} < \eps\}\subseteq U.
    \]
    Since $\nabla \tilde u$ is Lipschitz continuous and $T_{x}\Sigma=T_{x}\tilde \Sigma$, it follows that the vector field  $\tilde X:=(\nabla \tilde u)|_{\tilde \Sigma}:\tilde \Sigma\to TM$ along $\tilde \Sigma\hookrightarrow TM$ is also differentiable at $x$ with 
    \begin{align}
         \nabla_v \tilde X(x)=  \nabla_v (\nabla  \tilde u)|_{\Sigma}(x)=\tilde \nabla_v X(x) \quad \forall v\in T_x\Sigma.\label{eqba}
    \end{align}
    We have thus reduced the problem to showing that $\proj_{T_x\Sigma}\circ \nabla_\bullet \tilde X(x)$ is self-adjoint. 
    
    Since $\tilde u$ is $C^{1,1}_{loc}$ and $\tilde \Sigma$ is smooth, the restriction $\tilde u|_{\tilde \Sigma}$ is $C^{1,1}_{loc}$ as well, and its gradient vector field is given by
    \[
        \nabla^{\tilde \Sigma} (\tilde u|_{\tilde \Sigma}) = \proj_{T\tilde \Sigma}\circ \tilde X:\tilde \Sigma\to T\tilde \Sigma.
    \]
    As $\tilde X$ is differentiable at $x$, it follows that $\nabla^{\tilde \Sigma} (\tilde u|_{\tilde \Sigma})$ is differentiable at $x$ as well. Since $\tilde u|_{\tilde \Sigma}$ is locally semiconcave, the general version of Alexandrov's theorem \cite[Theorem 14.1]{Villani}, implies that $\tilde u|_{\tilde \Sigma}$ admits an Alexandrov Hessian at $x$ and that it coincides with the classical second covariant derivative:
    \[
        \nabla^{2,\tilde \Sigma} (\tilde u|_{\tilde \Sigma})(x)= \nabla^{\tilde \Sigma}\nabla^{\tilde \Sigma} (\tilde u|_{\tilde \Sigma}):T_x\tilde \Sigma\to T_x\tilde \Sigma.
    \]
    Since the second fundamental form of $\tilde \Sigma$ at $x$ vanishes, one then easily computes 
    \begin{align}
        \nabla^{2,\tilde \Sigma} (\tilde u|_{\tilde \Sigma})(x) = \proj_{T_x\tilde \Sigma}\circ \nabla \tilde X(x). \label{eqbb}
    \end{align}
    Finally, since the Alexandrov Hessian of $\tilde u|_{\tilde \Sigma}$ is self-adjoint, it follows from \eqref{eqba} and \eqref{eqbb} that the map in \eqref{eqbc} is self-adjoint as well.
\end{proof}

\section{Optimal transport along $q$-geodesics}
\label{section: optimal transport along q-geodesics}

The proof of our main results follows a classical strategy: Let $(\mu_t)$ be a locally uniformly spacelike $k$-rectifiable $q$-geodesic as in Section \ref{main results} with associated dynamical optimal coupling $\bs{\pi}$ and submanifolds $\Sigma_t$, let $\rho_t$ denote the density of $\mu_t$ w.r.t.\ $\mathcal{H}^k_{\Sigma_t}$, and fix $s\in (0,1)$. Assume for the moment that the transport map $F_s^t$ inducing $(\e_s,\e_t)_\#\bs{\pi}$ is sufficiently smooth and injective. The change of variables formula then yields
\[
    \rho_t(F_s^t(z)) |\det D F_s^t(z)|= \rho_s(z), \quad \forall t\in [0,1],\ \forall z.
\]
Say, for instance, that we want to prove the characterization of lower curvature bounds using the Rényi entropy. Then we have 
\begin{align*}
    S_{k'|k} (\mu_t) 
    &=-\int \rho_t^{-\frac{1}{k'}}\, \d\mu_t(x) 
    \\[5pt]
    &=-\int \rho_t^{-\frac{1}{k'}}(F_s^t(z))\, \d\mu_{s}(z) 
    \\[5pt]
     &= - \int \rho_{s}^{-\frac{1}{k'}}(z) |\det DF_s^t(z)|^{\frac{1}{k'}} \, \d\mu_{s}(z).
\end{align*}
This suggests that the desired convexity-type behavior of the Rényi entropy should follow from a corresponding convexity-type inequality for the Jacobian $|\det D F_s^t(z)|$. This line of argument is analogous to the one developed by Lott-Sturm–Villani \cite{Sturm1, Sturm2, Lott/Villani}, see also \cite{Cordero/McCann/Schmuckenschlaeger}.

The main objective of this section is to study the transport maps $F_s^t$ and prove that they possess sufficient regularity to justify the formal computations above. We also start investigating the Jacobian $|\det DF_s^t(z)|$. In the subsequent section, we prove the desired convexity-type inequality for the Jacobian.

\subsection{Optimal maps from intermediate measures}
\label{subsec: optimal transport from intermediate measures}

In this subsection, we study the transport map $F_s^t$ inducing $(\e_s,\e_t)_\#\bs{\pi}$, whose existence is guaranteed by Proposition \ref{prop: existence of geodesic lifting}. We also derive a formula for its approximate derivative.

\begin{theorem}[Monge problem for intermediate times]\label{thma}
    Let $0<q<1$. Let $(\mu_0,\mu_1)\in\Prob_c(M)^2$ be $q$-separated by $(\pi,u,v)$. Let $(\mu_t)$ be a $q$-geodesic from $\mu_0$ to $\mu_1$ with associated dynamical optimal coupling $\bs{\pi}$. Fix $s \in (0,1)$, and denote by $S$ the set from Definition \ref{def: separat}.
    \begin{itemize}
        \item[(i)] The measure $\mu_s$ is supported on the compact set 
        \[
            Z_s(S):=\left \{z\in M : \exists (x,y)\in S \text{ with } \ell(x,z)=s\ell(x,y) \text{ and } \ell(z,y)=(1-s)\ell(x,y) \right \}.
        \]
        \item[(ii)] The Lorentzian Hopf-Lax formula gives a map
        \begin{align}
            u_s(z):=\inf_{x\in \supp(\mu_0)} \bigg(u(x)-s^{1-q} \tfrac{1}{q}\ell^q(x,z)\bigg) \label{eqd}
        \end{align}
        with the following properties:
        \begin{enumerate}
            \item[(a)] $u_s$ is differentiable at every $z\in Z_s(S)$ with past directed, timelike gradient $\nabla u_s(z)$. Moreover, if $(x,y) \in S$ and $z = \gamma_s$ for some maximizing geodesic $\gamma:[0,1]\to M$ from $x$ to $y$, then
            \[
            \nabla u_s(\gamma_s) 
        =
        -|\dot \gamma_s|^{q-2} \dot \gamma_s
        \quad \text{ and } \quad 
        \nabla^{q'} u_s(\gamma_s)=\dot \gamma_s,
        \]
    
            \item[(b)] $u_s$ is locally semiconcave on an open neighbourhood of $Z_s(S)$,
            \item[(c)] the gradient mapping $Z_s(S)\ni z\mapsto \nabla u_s(z)$ is locally Lipschitz.
        \end{enumerate} 
        \item[(iii)] 
        For any $t\in [0,1]$, $(\e_s,\e_t)_\#\bs{\pi}$ is induced by the map $G_s^t:Z_s(S)\supseteq \supp(\mu_s)\to Z_t(S)$, given by    
        \begin{align}
            G_s^t(z):=\exp_z((t-s) \nabla^{q'} u_s(z)). \label{eql}
        \end{align}
        Additionally, for every $z\in Z_s(S)$, $[0,1]\ni t\mapsto G_s^t(z)$ is the unique maximizing geodesic passing through $z$ at time $s$ and having endpoints in $S$. In particular, it holds $G_s^t(\gamma_s)=\gamma_t$ for all $\gamma\in \supp(\bs{\pi})$.
    \end{itemize}
\end{theorem}
\begin{proof}
    Part $(i)$ follows from \cite[ Corollary 2.10]{McCann2020ricci} or from the fact that $(\mu_t)$ is induced by a dynamical optimal coupling. We turn to the proof of $(ii)$, where we follow the strategy of Fathi--Figalli \cite{FathiFigalli}. First we notice that, thanks to lower semicontinuity of $u$ and $-\ell$, and the compactness of $\supp(\mu_0)$, the infimum in \eqref{eqd} exists and is attained (possibly with value $+\infty$). Define 
    \begin{align}
        v_s(z):=\sup_{y\in \supp(\mu_1)} \bigg((1-s)^{1-q}\tfrac{1}{q}\ell^q(z,y)-v(y)\bigg). \label{eqe}
    \end{align}
    For every $(x,y)\in \supp(\mu_0\times \mu_1)$, we get
    \begin{align}
        \Big(u(x)-s^{1-q} \tfrac{1}{q}\ell^q(x,z)\Big)
        -\Big((1-s)^{1-q}\tfrac{1}{q}\ell^q(z,y)-v(y)\Big)
        \geq v(y)+u(x) -\frac{\ell^q(x,y)}{q}\geq 0, \label{eqb}
    \end{align}
    where the second inequality is an equality if and only if $(x,y)\in S$ (in particular, $u(x)$ and $v(y)$ are finite and $\ell(x,y)>0$), so that equality in both steps holds if and only if $(x,y)\in S$ and $z\in Z_s(\{(x,y)\})$ (\cite[Lemma 5.4]{McCann2020ricci}).
    
    It follows from \eqref{eqb} that $u_s\geq v_s$ and that $u_s(z)=v_s(z)$ for all $z\in Z_s(S)$. More precisely,
    \begin{align}
        u_s(z) = u(x)-s^{1-q} \tfrac{1}{q}\ell^q(x,z)
        =(1-s)^{1-q}\tfrac{1}{q}\ell^q(z,y)-v(y) =v_s(z)    \label{eqc} 
    \end{align}
    for $z\in Z_s(\{(x,y)\})$ and $(x,y)\in S$.  Moreover, the point $x$ (resp.\ $y$) is the unique minimizer (resp.\ maximizer) in \eqref{eqd} (resp.\ \eqref{eqe}). Indeed, if $x'$ is any other minimizer in \eqref{eqd}, then $(x',y)\in S$ and $z\in Z_s(\{(x',y)\})\cap Z_s(\{(x,y)\})$ by \eqref{eqb} and \eqref{eqc}, and thus obviously $x=x'$ since the set of maximizing geodesics is non-branching.
    An analogous argument works for $y$.
    
    Let $z \in Z_s(S)$, hence $z=\gamma_s$ for a maximizing timelike geodesic $\gamma:[0,1]\to M$ from $x$ to $y$ with $(x,y)\in S$. Thus, by (the proof of) Lemma \ref{lb}, we have that $s^{1-q}\tfrac{1}{q}\ell^q(x,\cdot)$ is differentiable at $z$ with 
    \begin{align}
        -s^{1-q}\, \nabla \tfrac{1}{q}\ell^q(x,\cdot)= -s^{1-q} \ell(x,z)^{q-1} \frac{\dot \gamma_s}{|\dot \gamma_s|_g}  = -|\dot \gamma_s|_g^{q-2} \dot \gamma_s, \label{equ} 
    \end{align}
    It is then a simple consequence of the optimality of $x$ in \eqref{eqd} that $u_s$ is super-differentiable at $z$ with a super-gradient given by \eqref{equ}. Analogously, one shows that $v_s$ is sub-differentiable at $z$ with sub-gradient \eqref{equ}. Since $u_s\geq v_s$ and $u_s(z)=v_s(z)$, it follows that $u_s$ is both super- and sub-differentiable at $z$, and thus differentiable with $\nabla u_s(\gamma_s) 
        =
        -|\dot \gamma_s|^{q-2} \dot \gamma_s$. Hence the chain rule yields
    \begin{align}
        \nabla^{q'} u_s(z) = -|\nabla u_s(\gamma_s)|_g^{q'-2}\,  \nabla u_s = \dot \gamma_s, \label{eqo}
    \end{align}
    concluding the proof of part $(a)$.
    
    Now we prove $(b)$, i.e. $u_s$ is locally semiconcave in a neighborhood of $Z_s(S)$. Let $z \in Z_s(S)$ and denote by $x$ be the unique minimizer of \eqref{eqd}. We claim the existence of two precompact neighborhoods $x \in U_1$ and $z \in U_2$ such that $\overline U_1 \times \overline U_2 \subseteq \{\ell>0\}$ and
    \[
         \forall z'\in U_2:\quad u_s(z')= \inf_{x'\in \supp(\mu_0) \cap U_1} \bigg(u(x')-s^{1-q}\tfrac{1}{q}\ell^q(x',z')\bigg).
    \] 
    In particular, by combining \cite[Corollary A.18]{FathiFigalli} with the local semiconvexity of $\ell$ on $\{ \ell >0\}$ \cite[Proposition 3.4]{McCann2020ricci}, we get that $u_s$ is locally semiconcave on an open neighborhood of $z$, and so Part $b)$ follows. We are left to prove the existence of such $U_1$ and $U_2$. 
    
    Let $z_k$ be any sequence in $M$ converging to $z$, and let $x_k$ be a minimizer in the infimum problem defining $u_s(z_k)$ (recall that a minimizer exists). 
    By compactness of $\supp(\mu_0)$, up to taking subsequences, we can assume that $x_k$ converges in $M$ to some $x'$. Moreover, the continuity of $u_s$ at $z$ (established in $(a)$) and the lower semicontinuity of both $u$ and $-\ell$ imply that 
    \[
        u_s(z)= \lim_{k\to \infty} u_s(z_k) = \lim_{k\to \infty} (u(x_k)-s^{1-q} \tfrac 1q \ell^q(x_k,z_k)) \geq u(x') -s^{1-q} \tfrac 1q \ell^q(x',z) \geq u_s(z).
    \]
    Thus, $x'$ is a minimizer for $u_s(z)$ in \eqref{eqd}, and uniqueness forces $x'=x$. Since this is true for any sequence $z_k$, the claim follows easily.
    
    Regarding the claim in $(c)$: Notice that an analogous argument gives that $v_s$ is locally semiconvex on an open neighbourhood of $Z_s(S)$. Since $u_s\geq v_s$, it follows by \cite[Proposition 4.11.3]{Fathi} that the derivative of $u_s$ is locally Lipschitz on the set $\{u_s=v_s\}\supseteq Z_s(S)$. 
    
    Finally, we show $(iii)$. 
    The coupling  $(\e_s,\e_t)_\#\bs{\pi}$ is supported on the compact set $\{(\gamma_s,\gamma_t) : \gamma\in \supp(\boldsymbol{\pi})\}$. Since every $\gamma\in \supp(\bs{\pi})$ satisfies $(\gamma_0,\gamma_1)\in S$ by Lemma \ref{lemma: gamma}, we obtain that
    \begin{align*}
        \gamma_t = \exp_{\gamma_s}((t-s)\dot \gamma_s)
        \overset{(ii)}{=}\exp_{\gamma_s}((t-s)\nabla^{q'} u_s(\gamma_s))=G_s^t(\gamma_s) \quad \text{ for $\bs{\pi}$-a.e.\ $\gamma$.}
    \end{align*}
    Hence, $(\e_s,\e_t)_{\#}\bs{\pi}$ is induced by the map $G_s^t$ \cite[Lemma 1.20]{Usersguide}. It remains to show that $t\mapsto G_s^t(z)$ is the unique maximizing geodesic passing through $z$ at time $s$ and having endpoints in $S$. This follows immediately from \eqref{eqo} (where $\gamma$ is any maximizing geodesic having endpoints in $S$).
\end{proof}

\begin{remark}[Approximate differentiability of the transport map]\label{rem: F or G}
            Consider the hypothesis of the above theorem, and suppose there exists a family of $k$-dimensional $C^1$-submanifolds $\Sigma_t\subseteq M$ with $\mu_t(\Sigma_t)=1$. 
            The map $G_s^t$ is the transport map inducing $(\e_s,\e_t)_\#\bs{\pi}$ by Proposition \ref{prop: existence of geodesic lifting}.
            Since $\mu_s(Z_s(S)\cap \Sigma_s)=1$, we may equivalently regard $G_s^t$ as being defined only on the Borel subset $Z_s(S)\cap \Sigma_s$ of the $C^1$-submanifold $\Sigma_s$.

            Consider $\nabla u_s$ as a vector field along the Borel subset 
            \[
             B:=Z_s(S)\cap \Sigma_s\subseteq \dom(\nabla u_s)\cap \Sigma_s,
             \]
             namely,
            \[
                X:=(\nabla u_s)|_{B}:B\to TM.
            \]
            By Lebesgue's differentiation theorem and Rademacher's theorem, the Lipschitz vector field $X$ is approximately differentiable on $B$ outside of a $k$-negligible set.
            It then follows from the chain rule and \eqref{eql} that, for \emph{all} $t\in [0,1]$, the map
            \begin{align}
                F_s^t:=(G_s^t)|_{B}:B \to M \label{eq: def of F_s^t}
            \end{align}
            is also approximately differentiable at these points with approximate differential
            \[
                \tilde DF_s^t(z):T_z\Sigma_s\to T_{F_s^t(z)}M.
            \]
            Note that $F_s^t(z)=\tilde F_s^t(z)$ by the continuity of $\nabla u_s$ on $Z_s(S)$, where $\tilde F^t_s$ is the approximate limit of $F^t_s$.
\end{remark}

\begin{theorem}[Approximate derivative of $F_s^t$]\label{c1}
    Fix $0<q<1$. Let $(\mu_0,\mu_1)\in\Prob_c(M)^2$ be $q$-separated by $(\pi,u,v)$. Let $(\mu_t)$ be a $k$-rectifiable $q$-geodesic from $\mu_0$ to $\mu_1$ with associated dynamical optimal coupling $\bs{\pi}$. For each $t\in [0,1]$, let $\Sigma_t$ be a $k$-dimensional $C^1$-submanifold with $\mu_t(\Sigma_t)=1$.  Fix $s\in (0,1)$, let $u_s$ be as in Theorem \ref{thma}, and set $B:=Z_s(S)\cap\Sigma_s$, where $S$ is the set from Definition \ref{def: separat}.  Moreover, let
    \begin{align}
        F_s^t:B \to M,\ F_s^t(z):=\exp_z((t-s) \nabla^{q'} u_s(z)), \label{eqll}
    \end{align}
    so that $(\operatorname{Id} \times F_s^t)_\#\mu_s=(\e_s,\e_t)_\#\bs{\pi}$ and $F_s^t(\gamma_s)=\gamma_t$, $t\in [0,1]$, for $\bs{\pi}$-a.e.\ $\gamma$ by Theorem \ref{thma}.
    \begin{enumerate}[label = (\roman*)]
        \item There exists a $k$-negligible set $N_s^{(1)}\subseteq \Sigma_s$ such that, for every $z\in B\backslash N_s^{(1)}$, the vector fields
        \[
            X:=(\nabla u_s)|_{B}:B\to TM \quad \text{ and } \quad Y:=(\nabla^{q'} u_s)|_{B}:B\to TM,
        \]
        are approximately differentiable at $z$. 
        
        \item For $z$ as in (i) and every $t\in [0,1]$, the map $F_s^t:B\to M$ is approximately differentiable at $z$, set $A_s^t(z) := \tilde DF_s^t(z):T_z\Sigma_s\to T_{F_s^t(z)}M$. Moreover, $[0,1]\ni t\mapsto A_s^t(z)[v]$ is a Jacobi field along the geodesic $t\mapsto F_s^t(z)$ for every $v\in T_z\Sigma_s$ with
        \[
            A_s^s(z)[v]=v\quad \text{ and } \quad \frac{D}{\partial t}\Big|_{t=s}A_s^t(z)[v] =\tilde \nabla_v Y(z).
        \]
    \end{enumerate}

\end{theorem}
\begin{proof}
    In (i), the approximate differentiability of $X$ follows from Remark \ref{rem: F or G}. The statement for $Y$ is then an easy consequence (see also Lemma \ref{lc}).
    
    We prove (ii): Let $z$ be as in (i). First observe that the approximate differentiability of $F_s^t$ at $z$ follows immediately from the approximate differentiability of the $q'$-gradient, noticing that in \eqref{eqll} the composition of a smooth function with an approximately differentiable function is again approximately differentiable. 
    
    Now fix $v\in T_z\Sigma_s$; we aim to show that $A_s^t(z)[v]=\tilde DF_s^t(z)[v]$ is a Jacobi field. Choose a smooth vector field $\hat Y:M\to TM$ with $\hat Y(z)=Y(z)=\nabla^{q'}u_s(z)$ and such that the derivative of $\hat Y$ at $z$, when restricted to $T_z\Sigma_s$, agrees with the approximate derivative of $Y$ at $z$ (viewed as a map between the manifolds $\Sigma_s$ and $TM$). Consider the smooth maps
    \[
        \hat F_s^t(z'):=\exp_{z'}((t-s)\hat Y(z')),
    \]
    which are well-defined in a neighbourhood of $z$. Using the definition of the approximate differential, the chain rule implies that
    \[
        D\hat F_s^t(z)[v]= \tilde DF_s^t(z)[v].
    \]
    Pick a smooth curve $\alpha:(-\eps,\eps)\to M$ with $\alpha(0)=z$ and $\alpha'(0)=v$.
    It follows that 
    \[
        A_s^t(z)[v]
        =D\hat F_s^t(z)[v]
        = \frac{d}{d\tau}\Big|_{\tau=0} \exp_{\alpha(\tau)}((t-s)\hat Y(\alpha(\tau)))
    \]
    is a Jacobi field along $t\mapsto \hat F_s^t(z)=F_s^t(z)$ as the latter expression is a (smooth) geodesic variation. Also,
    \[
        A_s^s(z)[v] = \frac{d}{d\tau}\Big|_{\tau=0} \exp_{\alpha(\tau)}(0)=v,
    \]
    and, by the smoothness of both $\alpha$ and $\hat Y$, we may compute
    \begin{align*}
        \frac{D}{\partial t}\Big|_{t=s}A_s^t(z)[v] = \frac{D}{dt}\Big|_{t=s}\frac{\partial }{\partial \tau}\Big|_{\tau=0} \exp_{\alpha(\tau)}((t-s)\hat Y(\alpha(\tau)))
        &=
        \frac{D}{d\tau}\Big|_{\tau=0}\frac{\partial }{\partial t}\Big|_{t=s} \exp_{\alpha(\tau)}((t-s)\hat Y(\alpha(\tau)))
        \\[5pt]
        &=
        \frac{D}{d\tau}\Big|_{\tau=0} \hat Y(\alpha(\tau))
        \\[5pt]
        &=\nabla_{v}\hat Y(z)
        \\[5pt]
        &= \tilde \nabla_v Y(z). \qedhere
    \end{align*}
\end{proof}

\subsection{Jacobian of the transport map}
\label{subsec: Jacobian of optimal map}

Suppose that the submanifolds $\Sigma_t$ in Theorem \ref{c1} are spacelike (so that $(\mu_t)$ is a spacelike $k$-rectifiable $q$-geodesic) and that $\mu_t \ll \mathcal{H}^k_{\Sigma_t}$. Armed with the regularity properties of $F_s^t$ established in the previous subsection, it is not difficult (cf.\ Theorem \ref{thmb}) to prove the following Monge-Ampère equation for all $t,s\in (0,1)$:
\begin{align}
    \rho_t(F_s^t(z)) |\det \tilde D F_s^t(z)|= \rho_s(z) \quad \text{ for $\mu_s$-a.e.\ $z$}, \label{eq: change of variables}
\end{align}
where $\mu_t=\rho_t \mathcal{H}^k_{\Sigma_t}$ and $\mu_s=\rho_s\mathcal{H}^k_{\Sigma_s}$, and spacelikeness is needed in order for $\mathcal{H}^k_{\Sigma_t}$ and $\mathcal{H}^k_{\Sigma_s}$ to be defined. In particular, the Jacobian $\tilde D F_s^t(z)$ is injective for $\mu_s$-a.e.\ $z$. By Fubini’s theorem, this only yields the existence of a set of full $\mu_s$-measure such that $\tilde D F_s^t(z)$ is injective for a.e.\ $t\in [0,1]$.
However, in order to derive the desired convexity-type inequality for the Jacobian of $F_s^t$, it is essential that this property holds for all $t\in [0,1]$. The goal of this section is to establish precisely this stronger statement.

We start showing how the regularity of $F_s^t$ implies \eqref{eq: change of variables}.

\begin{theorem}[Monge-Ampère equation]\label{thmb}
    In the setting of Theorem \ref{c1}, suppose that each $\Sigma_t$ is spacelike and that $\mu_t \ll \mathcal{H}^k_{\Sigma_t}$. For $t\in [0,1]$, and for $\mu_s$-a.e.\ $z$, the linear space $\tilde DF_s^t(z)[T_z\Sigma_s]$ is contained in $T_{F_s^t(z)}\Sigma_t$, and therefore spacelike. Moreover, $\det(\tilde DF_{s}^t(z))\neq 0$, and we have
    \begin{align}
        \rho_t(F_s^t(z))\, |\det(\tilde DF_s^t(z))|\geq \rho_s(z) \quad \text{for $\mu_s$-a.e.\ $z$.} \label{eqj}
    \end{align}
    If $t\in (0,1)$, then equality holds in \eqref{eqj}.
\end{theorem}
\begin{proof}
    Fix $t\in [0,1]$. Up to some $\mu_s$-negligible set, the map $F_s^t$ coincides with a Borel map $F$ between the $C^1$-submanifolds $\Sigma_s$ and $\Sigma_t$. In particular, $F$ is approximately differentiable $\mu_s$-a.e.\ with 
    \[
        F_s^t(z) = F(z)=\tilde F(z) \quad \text{ and } \quad \tilde DF_s^t(z)=\tilde DF(z):T_z\Sigma_s\to T_{F(z)}\Sigma_t=T_{F_s^t(z)}\Sigma_t.
    \]
    This proves the first part, and it shows that it suffices to prove the remaining statements for $F$ instead of $F_s^t$. 

    The proof is now a slight adaptation of \cite[Lemma 5.5.3]{gradientflows}. Let $A\subseteq \Sigma_s$ be a Borel set of full $\mu_s$-measure such that $F$ is approximately differentiable at every $z\in A$. Set $JF(z):=|\det \tilde DF(z)|$ on $A$. The area formula for approximately differentiable functions \cite[Chapter 5.5]{gradientflows} yields
    \[
        0=\int_{A} \chi_{\{JF=0\}}(z) JF(z)\, \d\mathcal{H}_{\Sigma_s}^k(z)
        = \int_{\Sigma_t} \sum_{z\in A\cap F^{-1}(y)} \chi_{\{JF=0\}}(z)\, \d\mathcal{H}_{\Sigma_t}^k(y)
        \geq \mathcal{H}_{\Sigma_t}^k(F(A\cap \{JF=0\})),
    \]
    and hence, using that $\mu_t$ is absolutely continuous with respect to $\mathcal{H}_{\Sigma_t}^k$,
    \[
        0=\mu_t(F(A\cap \{JF=0\}))=\mu_s(F^{-1}(F(A\cap \{JF=0\})))
        \geq \mu_s(A\cap \{JF=0\}).
    \]
    Since $\mu_s(A)=1$, it follows that $JF(z)>0$ for $\mu_s$-a.e.\ $z$, proving the second part of the theorem.

    We prove \eqref{eqj}. For any Borel map $h:\Sigma_s\to [0,\infty]$, we have 
    \begin{align*}
        \int h(z) \rho_t(F(z))\, \d\mu_s
        &=\int_{A}\chi_{\{JF>0\}} \rho_s(z) h(z) \frac{\rho_t(F(z))}{JF(z)} JF(z)\, \d\mathcal{H}_{\Sigma_s}^k
        \\[5pt]
        &=\int_{\Sigma_t} \sum_{z\in A\cap F^{-1}(y)}
        \chi_{\{JF(z)>0\}} \rho_s(z) h(z) \frac{\rho_t(y)}{JF(z)} \, \d\mathcal{H}_{\Sigma_t}^k(y)
        \\[5pt]
        &=\int_{\Sigma_t} \sum_{z\in A\cap F^{-1}(y)}
        \chi_{\{JF(z)>0\}} \rho_s(z) h(z) \frac{1}{JF(z)} \, \d\mu_t(y)
        \\[5pt]
        &=\int_{\Sigma_s} \sum_{z\in A\cap F^{-1}(F(z'))}
        \chi_{\{JF(z)>0\}} \rho_s(z) h(z) \frac{1}{JF(z)} \, \d\mu_s(z')
        \\[5pt]
        &\geq \int_{\Sigma_s}  \chi_{A\cap \{JF(z')>0\}} \rho_s(z') h(z') \frac{1}{JF(z')}\, \d\mu_s(z')
        \\[5pt]
        &= \int  h(z') \frac{\rho_s(z')}{JF(z')}\, \d\mu_s(z').
    \end{align*}
    Inequality \eqref{eqj} follows from this computation. If $t\in (0,1)$, then $F_s^t$ (and hence $F$) is injective on a set of full $\mu_s$-measure by Theorem \ref{thma} with inverse $G_t^s$. We can then choose $A$ in such a way that $F$ is injective on $A$, and the above computation holds with an equality in every step; therefore, equality holds in \eqref{eqj}.
\end{proof}

\begin{remark}[Criterion for equality at the endpoints] \label{remc}
    If $(\mu_t)$ is a reparametrized $q$-geodesic as in Theorem \ref{upper}, then \eqref{eqj} holds as an equality for \emph{all} $t\in [0,1]$ because $F_s^t=\hat F_{\tau(s)}^{\tau(t)}$ is $\mu_s$-a.e.\ injective for $t=0$ and $t=1$.
\end{remark}

As explained before, the next goal is to establish that, outside of a $\mu_s$-negligible set, the approximate derivative $\tilde DF_s^t(z)$ is injective for \emph{all} $t\in [0,1]$. Recall that $B:=Z_s(S)\cap \Sigma_s$ and that we have set $A_s^t(z):=\tilde DF_s^t(z)$, which is defined for $z\in B\backslash N_s^{(1)}$. The following two results are useful.

\begin{lemma}\label{lem: appr. dif. and approximation}
    Suppose that $D\subseteq \R^n$ is a Borel set such that $0$ is a Lebesgue point of $D$. Fix $v\in \R^n$. Then, for any $\delta>0$, there exists $v_\delta\in D$ with $|v_\delta-\delta v|= o(\delta)$ as $\delta\to 0$.
\end{lemma}
\begin{proof}
    For simplicity, we assume $|v|=1$. Fix $\eps>0$; we have to show that there exists $\delta_0>0$ such that, for all $\delta<\delta_0$, we find $v_\delta\in D$ with 
    \[
        |v_\delta-\delta v|\leq \eps \delta.
    \]
    By definition, it holds that
    \[
        \frac{|B_r(0)\cap D^c|}{|B_r(0)|}\to 0 \quad \text{ as } r\to 0,
    \]
    where $B_r(0)$ denotes the ball of radius $r$ around $0$.
    Hence, we may choose $r_0>0$ such that
    \[
         \frac{|B_r(0)\cap D^c|}{|B_r(0)|} < \left(\frac{\eps}{1+\eps}\right)^n \quad \forall r<r_0.
    \]
    Now pick $\delta_0:=r_0(1+\eps)^{-1}$, and fix $\delta<\delta_0$. Suppose, by contradiction, that $B_{\eps \delta}(\delta v)\subseteq \R^n\backslash D$. Set $r:=\eps \delta+\delta<r_0$, so that $B_{\eps \delta}(\delta v)\subseteq B_r(0)$. It follows that
    \[
        \frac{|B_r(0)\cap D^c|}{|B_r(0)|}\geq \frac{|B_r(0)\cap B_{\eps \delta}(\delta v)|}{|B_r(0)|}\geq \frac{|B_{\eps \delta}(\delta v)|}{|B_r(0)|} = (\eps \delta/r)^n = (\eps/(1+\eps))^n,
    \]
    a contradiction.
\end{proof}

\begin{corollary}
    Let $D\subseteq \R^k$ be a Borel set and $F:D\to \R^n$ be a Borel map that is approximately differentiable at $0\in D$. Suppose that $\tilde DF(0)$ is not injective. Then $F$ is not locally bi-Lipschitz.
\end{corollary}
\begin{proof}
    Suppose $F$ is locally bi-Lipschitz. Then there exists constant $C>0$ such that
    \[
        |F(x)-F(y)| \geq C|x-y| 
    \]
    for all $x,y\in D$ sufficiently close to $0$.
    However, by assumption, there exists a Borel map $\tilde F:\R^k\to \R^n$, differentiable at $0$, such that $0$ is a point of density $1$ for $\{F=\tilde F\}\cap D$. By definition, we have that
    \[
        D\tilde F(0) = \tilde DF(0)
    \]
    is singular, hence we find $0 \neq v\in \R^k$ with $D\tilde F(0)[v]=0$. By the preceding lemma, we can find, for each $\delta>0$, some $v_\delta\in \{F=\tilde F\}\cap D$ with $|v_\delta - \delta v| = o(\delta)$. It follows that
    \[
        |F(v_\delta)-F(v_{2\delta})| = |D\tilde F(0)[v_\delta -v_{2\delta}]| +o(\delta)= o(\delta) < C|v_{2\delta}-v_\delta|
    \]
    for small $\delta>0$, a contradiction.
\end{proof}

\begin{lemma}[Injectivity of $A_s^t(z)$]\label{c3}
    In the setting of Theorem \ref{c1}, let $s \in (0,1)$ be fixed. Fix $z\in B\backslash N_s^{(1)}$.
    Then $A_s^t(z)$ is injective for any $t\in (0,1)$.
\end{lemma}
\begin{proof}
   Fix $t\in (0,1)$. Recall that $F_s^t$ is approximately differentiable at $z$ as well as locally bi-Lipschitz by Theorems \ref{thma} and \ref{c1}. Therefore, by the preceding corollary (up to going into charts), we obtain that $\tilde DF_s^t(z)$ is injective.
\end{proof}

\begin{corollary}[Injectivity of $A_s^t(z)$ again]\label{c32}
    In the setting of Theorem \ref{c1}, suppose that each $\Sigma_t$ is spacelike and that $\mu_t \ll \mathcal{H}^k_{\Sigma_t}$. There exists a $\mu_s$-negligible set $N_s^{(2)}\supseteq N_s^{(1)}$ such that, for any $z\in B\backslash N_s^{(2)}$ and any $t\in [0,1]$, the linear map $A_s^t(z)$ is injective.
\end{corollary}
\begin{proof}
    Since $\Sigma_0$ and $\Sigma_1$ are spacelike, Theorem \ref{thmb} guarantees the existence of a $\mu_s$-negligible set $N_s^{(2)}\supseteq N_s^{(1)}$ such that, for all $z\in B\backslash N_s^{(2)}$, $A_s^t(z)$ is injective for $t=0$ and $t=1$. By Lemma \ref{c3}, we obtain that $A_s^t(z)$ is injective for all $t\in [0,1]$. 
\end{proof}

\begin{lemma}[Non-degeneracy of $\operatorname{Im}(\tilde DF_s^t(z))$] \label{le}
    In the setting of Theorem \ref{c1}, suppose that the family $(\Sigma_t)_t$ is locally uniformly spacelike and that $\mu_t \ll \mathcal{H}^k_{\Sigma_t}$. Then there exists a $\mu_s$-negligible set $N_s^{(3)}\supseteq N_s^{(2)}$ such that, for all $z\in B\backslash N_s^{(3)}$ and all $t\in [0,1]$, the subspaces $\operatorname{Im}(A_s^t(z))$ are spacelike.
\end{lemma}
\begin{proof}
    Theorem \ref{thmb} implies that, for each $t\in [0,1]$, there exists a $\mu_s$-negligible set $N_{s,t}^{(3)}\supseteq N_s^{(2)}$ such that
    \[
        \operatorname{Im}(A_s^t(z))=\tilde DF_s^t(z)[T_z\Sigma_s]\subseteq T_{F_s^t(z)}\Sigma_t \quad \forall z\in \Sigma_s\backslash N_{s,t}^{(3)}.
    \]
    Consider the $\mu_s$-negligible set
    \[
        N_s^{(3)}:=\bigcup_{t\in \Q\cap [0,1]} N_{s,t}^{(3)}\supseteq N_s^{(2)},
    \]
    and fix $z\in B\backslash N_s^{(3)}$.
    For each $t\in \Q\cap [0,1]$, the linear space $\operatorname{Im}(A_s^t(z))$ is contained in the $T_{F_s^t(z)}\Sigma_t$. Notice that the distribution $\operatorname{Im}(A_s^t(z))$ (along the geodesic $\gamma_t=F_s^t(z)$) depends smoothly on $t$, and that, by assumption, the family $(\Sigma_t)_t$ is locally uniformly spacelike. It follows that $\operatorname{Im}(A_s^t(z))$ must be spacelike for all $t\in [0,1]$. Indeed, fix $t\in [0,1]$, and let $0\neq w\in \operatorname{Im}(A_s^t(z))$. Let $v\in T_z\Sigma_s$ such that $J(t):=A_s^t(z)[v]=w$, and consider a sequence $(t_k)\subseteq \Q\cap [0,1]$ converging to $t$. Then $J(t_k)$ belongs to $T_{F_s^{t_k}(z)}\Sigma_{t_k}$ and converges to $w$. By the definition of local uniform spacelikeness, there exists $\eps>0$ such that 
    \[
        g(w,w)=\lim_{k\to \infty} g(J(t_k),J(t_k)) \leq \lim_{k\to \infty} -\eps |J(t_k)|_h^2 = -\eps |w|_h^2<0,
    \]
    implying that $w$ must be spacelike.
\end{proof}
\begin{remark}\label{rem:example}
In general, it is not true that $\operatorname{Im}(A_s^t(z))\subseteq T_{F_s^t(z)}\Sigma_t$ for all $t\in [0,1]$. In fact, one cannot even guarantee that $F_s^t(z)\in \Sigma_t$ for all $t$. Consider, for instance, the example in $\R^{1,1}$ where $\mu_t$ is the uniform distribution on $\Sigma_t:=((0,1)\backslash \{t\}) \times \{ t\}$. Then, given any $z=(r,s)\in \Sigma_s$, we have that $F_s^t(z)=z+(t-s)(0,1)=(r,t)$ does not belong to $\Sigma_t$ for $t=r$.
\end{remark}

\section{Convexity-type inequalities and proofs of the main results}
\label{sec: convexity inequalities and proofs of main results}

\subsection{Trace inequality}
\label{subsec: trace ineq}

\begin{remark}\label{remb}
    Recall the hypothesis of Theorem \ref{c1}: Let $(\mu_0,\mu_1)\in\Prob_c(M)^2$ be $q$-separated by $(\pi,u,v)$. Let $(\mu_t)$ be a $k$-rectifiable $q$-geodesic from $\mu_0$ to $\mu_1$ with associated dynamical optimal coupling $\bs{\pi}$. For each $t\in [0,1]$, let $\Sigma_t$ be a $k$-dimensional $C^1$-submanifold with $\mu_t \ll \mathcal{H}^k_{\Sigma_t}$.  Fix $s\in (0,1)$, let $u_s$ be as in Theorem \ref{thma}, and set $B:=Z_s(S)\cap\Sigma_s$, where $S$ is the set from Definition \ref{def: separat}. Moreover, let
    \[
        F_s^t:B \to M,\ F_s^t(z):=\exp_z((t-s) \nabla^{q'} u_s(z)).
    \]
    Suppose, as in Lemma \ref{le}, that the family $(\Sigma_t)_t$ is locally uniformly spacelike. 
    
    Fix $z\in B\backslash N_s^{(3)}$ (cf.\ Lemma \ref{le}). We have proved that any $v\in T_z\Sigma_s$ gives rise to a Jacobi field along $\gamma_t:=F_s^t(z)$ via
    \[
        t\mapsto A_s^t(z)[v]:= \tilde D F_s^t(z)[v],
    \]
    satisfying the initial conditions
    \begin{align}
        A_s^s(z)[v]=v\quad \text{ and } \quad  \frac{D}{\partial t}\Big|_{t=s}A_s^t(z)[v] =\tilde \nabla_v Y(z), \label{eqaa}
    \end{align}
    where 
        \[
            Y:=(\nabla^{q'} u_s)|_{B}:B\to TM \quad \text{ for }\quad  B=Z_s(S)\cap \Sigma_s.
        \]
    Since $z\notin N_s^{(3)}$, $A_s^t(z):T_z\Sigma_s\to \operatorname{Im}(A_s^t(z))\subseteq T_{\gamma_t}M$ is an isomorphism for all $t\in [0,1]$ and we can consider the linear map
    \[
        B_s^t(z):=A_s^t(z)'\circ (A_s^t(z))^{-1}:\operatorname{Im}(A_s^t(z))\to T_{\gamma_t}M,
    \]
    where $A_s^t(z)'$ is the linear map defined pointwise by $$A_s^t(z)'[v]:=\frac D {dt} (A_s^t(z)[v]).$$ Since $\operatorname{Im}(A_s^t(z))$ is spacelike for all $t\in [0,1]$ (Lemma \ref{le}), the tangent space $T_{\gamma_t}M$ decomposes into an orthogonal sum
    \[
        T_{\gamma_t}M = \operatorname{Im}(A_s^t(z))\oplus (\operatorname{Im}(A_s^t(z)))^\perp.
    \]
    We can then consider – in analogy with \cite{Mondino/Ketterer} – the linear maps
    \[
        B_s^{t,\parallel}(z):= \proj_{\operatorname{Im}(A_s^t(z))}\circ B_s^t(z) \quad \text{ and } \quad B_s^{t,\perp}(z) := \proj_{(\operatorname{Im}(A_s^t(z)))^\perp}\circ B_s^t(z).
    \]
\end{remark}

\begin{remark}
Let $v \in T_z \Sigma_s$. Combining the fact that $A_s^t(z)[v]$ is a Jacobi field with the orthogonality condition \eqref{eqam3}, it is easy to check that $A_s^t(z)[v]\perp \dot \gamma_t$ and $A_s^t(z)'[v]\perp \dot \gamma_t$ for all $t\in [0,1]$. Consequently, when we consider the case $k=n-1$, we have that 
$$\im ( B_s^{t, \perp}(z) )=\{0\} \quad \mbox{ and } \quad B_s^{t, \parallel}(z)= B_s^t(z).$$
\end{remark}

\begin{theorem}[Self-adjointness of $B_s^{s,\parallel}$]\label{thm: self-adjoint I}
    In the setting of Remark \ref{remb}, suppose that $\bs{\pi}$ satisfies the orthogonality condition \eqref{eqam3}.
    Then there exists a $\mu_s$-negligible set $\tilde N_s^{(4)}\supseteq N_s^{(3)}$ such that, for any $z\in B\backslash \tilde N_s^{(4)}$, the linear map $B_s^{s,\parallel}(z)$ is self-adjoint. In particular, it holds
    \[
        \tr(B_s^{s,\parallel}(z)^2) \geq \frac{\tr(B_s^{s,\parallel}(z))^2}{k}.
    \]
\end{theorem}
\begin{proof}
    Since $(\e_s)_\#\bs{\pi}=\mu_s$, there exists a $\mu_s$-negligible set $\tilde N_s^{(4)}\supseteq N_s^{(3)}$ such that, for any $z\in B\backslash \tilde N_s^{(4)}$, it holds $z=\gamma_s$ for some $\gamma\in \supp(\bs{\pi})$ satisfying \eqref{eqam3}. Notice that $\gamma_t=F_s^t(z)$. 
    By Theorem \ref{thmb}, after possible enlarging $\tilde N_s^{(4)}$ if necessary, we may as well assume that 
    \[
        \operatorname{Im}(A_s^t(z))=\tilde DF_s^t(z)[T_z\Sigma_s]\subseteq T_{\gamma_t}\Sigma_t \quad \text{ for } t=0 \text{ and } t=1.
    \]
    Thus, for any $v\in T_z\Sigma_s$, the Jacobi field $J(t):=A_s^t(z)[v]$ satisfies 
    \[
        g(J(0),\dot \gamma_0) = g(J(1),\dot \gamma_1) = 0.
    \]
    Recall that the inner product between a Jacobi field and the tangent vector field of the underlying geodesic is an affine function, and thus we have
    \[
        g(A_s^t(z)[v],\dot \gamma_t)=0 \quad \forall t\in [0,1].
    \]
    It follows that
    \[
        \dot \gamma_t \perp \operatorname{Im}(A_s^t(z)) \quad \forall t\in [0,1].
    \]
    
    Using first Theorem \ref{c1} and then Lemma \ref{lc}, we may compute
    \begin{align*}
        B_s^{s,\parallel}(z)[v] 
        &= \proj_{T_z\Sigma_s}\Big(\tilde \nabla_vY(z)\Big)
        \\[5pt]
        &=
        \proj_{T_z\Sigma_s}\Big(((2-q') |\nabla u_s(z)|_g^{q'-4} g(\tilde \nabla_v X(z),\nabla u_s(z))\nabla u_s(z) - |\nabla u_s(z)|_g^{q'-2}\tilde \nabla_vX(z)\Big).
    \end{align*}
    By Theorem \ref{thma}, it holds that $\nabla u_s(z) \parallel \dot \gamma_s \perp \operatorname{Im}(A_s^s(z))=T_{z}\Sigma_s$, and hence the above expression reduces to
    \[
        B_s^{s,\parallel}(z)[v] = -|\nabla u_s(z)|_g^{q'-2} \proj_{T_z\Sigma_s} \circ \tilde \nabla_vX(z).
    \]
    By Lemma \ref{lem: self-adjoint}, we conclude that $B_s^{s,\parallel}(z)$ is self-adjoint. The claimed trace inequality then follows from an easy application of the Cauchy-Schwarz inequality to the real eigenvalues of $B_s^{s,\parallel}(z)$.
\end{proof}

The following corollary shows how the trace inequality propagates from $s$ to any other point $t\in [0,1]$. The argument is based on the proof of Proposition 6.1 in \cite{McCann2020ricci}.

\begin{corollary}[Propagation of the trace inequality]
     In the setting of Remark \ref{remb}, suppose that $\bs{\pi}$ satisfies the orthogonality condition \eqref{eqam3}. Then there exists a $\mu_s$-negligible set $N_s^{(4)}\supseteq N_s^{(3)}$ such that, for $z\in B\backslash N_s^{(4)}$ and every $t\in [0,1]$, the linear map $B_s^{t,\parallel}(z)$ is self-adjoint and satisfies 
     \begin{equation*}
        \tr(B_s^{t,\parallel}(z)^2) \geq \frac{\tr(B_s^{t,\parallel}(z))^2}{k}.
    \end{equation*}
    
\end{corollary}
\begin{proof}
    For $z\in B\backslash N_s^{(3)}$, the map $B_s^t(z)$ depends smoothly on $t$, so it suffices to check the claimed inequality for all $t\in \Q\cap (0,1)$. Let $N_{s}^{(4)}\supseteq N_s^{(3)}$ be a $\mu_s$-negligible set such that
    \[
        B\backslash N_{s}^{(4)} \subseteq \{z\in B\mid  \text{$\forall t\in \Q\cap (0,1)$: $z$ is a Lebesgue point of } (F_s^t)^{-1}((\Sigma_t\cap Z_t(S))\backslash \tilde N_t^{(4)})\},
    \]
    where we have used the notation $\tilde N_t^{(4)}$ in analogy with $\tilde N_s^{(4)}$.

    Fix $z \in B\backslash N_{s}^{(4)}$, $t\in \Q\cap (0,1)$, and let $\tau\in [0,1]$. Since $F_s^t$ is approximately differentiable at $z$, $F_t^\tau$ is approximately differentiable at $F_s^t(z)$, $F_s^t$ is locally bi-Lipschitz, and $z$ is a Lebesgue point of $(F_s^t)^{-1}(\Sigma_t\backslash \tilde N_t^{(4)})$, it follows from the definition that the map $F_s^\tau$ (which, on $(F_s^t)^{-1}((\Sigma_t\cap Z_t(S))\backslash \tilde N_t^{(4)})$, coincides with the composition $F_s^\tau=F_t^\tau\circ F_s^t$) is approximately differentiable at $z$ and that the chain rule holds:
    \[
        A_s^\tau(z)=\tilde DF_s^\tau(z) = \tilde DF_t^\tau({F_s^t(z)})\circ \tilde DF_s^t(z) = A_t^\tau(F_s^t(z))\circ  A_s^t(z).
    \]
    Thus, by definition, we have
    \begin{align*}
        B_s^{t,\parallel}(z) &= \proj_{\operatorname{Im}(A_s^t(z))}\circ \frac{D}{\partial \tau}\Big|_{\tau=t} A_s^\tau(z)\circ (A_s^t(z))^{-1}
        \\[5pt]
        &=
        \proj_{\operatorname{Im}(A_s^t(z))}\circ \frac{D}{\partial \tau}\Big|_{\tau=t} A_t^\tau(F_s^t(z))\circ A_s^t(z)\circ (A_s^t(z))^{-1} 
        \\[5pt]
        &= B_t^{t,\parallel}(F_s^t(z)).
    \end{align*}
    In the last step, we have used that $\operatorname{Im}(A_s^t(z))=T_{F_s^t(z)}\Sigma_t$. Since $F_s^t(z)\notin \tilde N_t^{(4)}$, $B_s^{t,\parallel}(z)$ satisfies the trace inequality due to Theorem \ref{thm: self-adjoint I} applied to $t$ instead of $s$. 
\end{proof}

\begin{remark}\label{rmc}
    Let $s,t\in (0,1)$. The exact same proof as before – evaluating $\frac{D}{\partial \tau}$ not necessarily at $\tau=t$ – shows that $B_s^{\tau}(z)= B_t^{\tau}(F_s^t(z))$ for any $\tau\in [0,1]$. If $(\mu_t)$ is induced by the plan $\bs{\pi}$, this combines with $F_s^t(\gamma_s)=\gamma_t$ for $\bs{\pi}$-a.e.\ $\gamma$ to show that the maps defined by
    \[
        \gamma \mapsto B_s^\tau(\gamma_s), \quad \tau\in [0,1],
    \]
    do not depend on the choice of $s$ in the $\bs{\pi}$-a.e.\ sense.
\end{remark}

\subsection{Second order differential inequality for the Jacobian}
\label{subsec: second order diff ineq for Jacob}

The goal of this subsection is to establish a second-order differential inequality for $|\det(\tilde DF_s^t(z))|$. By classical comparison results, this inequality will yield the desired convexity-type inequality.

To perform the necessary computations, we represent the linear map $A_s^t(z)$ in matrix form with respect to an orthonormal frame of the distribution $\operatorname{Im}(A_s^t(z))$ along the curve $t\mapsto \gamma_t=F_s^t(z)$. This idea is taken from \cite{Mondino/Ketterer}.

\begin{lemma}[Orthonormal frame]\label{lm:frame}
    In the setting of Remark \ref{remb}, fix $z\in B\backslash N_s^{(3)}$ and let $\gamma_t:=F_s^t(z)$. Let $e_1,...,e_k$ be an orthonormal basis of $T_z\Sigma_s$. Then the following holds:
    
    For each $i=1,...,k$, there exists a unique smooth vector field $E_i:[0,1]\to TM$ along $\gamma$ such that $E_i(t)\in \operatorname{Im}(A_s^t(z))$ and
    \begin{align}
        \proj_{\operatorname{Im}(A_s^t(z))}(E_i'(t)) = 0 \text{ with } E_i(s)=e_i. \label{eqab}
    \end{align}
    In particular, $\{E_i(t)\}_{i=1,...,k}$ is an orthonormal basis of the spacelike subspace $\operatorname{Im}(A_s^t(z))$.

    Additionally, we have the formula
    \begin{align}
        E_i'(t) = B_s^{t,\perp}(z) E_i(t). \label{eqac}
    \end{align}
\end{lemma}
\begin{proof}
    Abbreviate $\Pi_t:=\operatorname{Im}(A_s^t(z))$. Writing $E_i(t)=\sum_{j=1}^k a_{ij}(t) A_s^t(z)[e_j]$ for the desired solution, solving \eqref{eqab} corresponds to solving the system of equations
    \begin{align*}
        \sum_{j=1}^k a_{ij}'(t) A_s^t(z)[e_j]+ a_{ij}(t) \proj_{\Pi_t}(A_s^t(z)'[e_j]) = 0  \quad \text{ with } \quad a_{ij}(s)=\delta_{ij},
    \end{align*}
    which is uniquely solvable since $A_s^t(z)$ is invertible by Lemma \ref{le}.
    
    We turn to the proof of \eqref{eqac}. 
    Covariantly differentiating $E_i(t)=\sum_{j=1}^k a_{ij}(t) A_s^t(z)[e_j]$ and using that $E_i'(t)=\proj_{\Pi_t^\perp}(E_i'(t))$, we get
    \begin{align*}
        E_i'(t) &= \proj_{\Pi_t^\perp}\Big(\sum_{j=1}^k a_{ij}'(t) A_s^t(z)[e_j]+a_{ij}(t) A_s^t(z)'[e_j]\Big)
        \\[5pt]
        &=
        \proj_{\Pi_t^\perp}\Big(\sum_{j=1}^k a_{ij}(t) A_s^t(z)'[e_j]\Big)
        \\[5pt]
        &= 
        \proj_{\Pi_t^\perp} \circ A_s^t(z)'\Bigl(\sum_{j=1}^k a_{ij}(t)e_j\Bigr)
        \\[5pt]
        &=B_s^{t,\perp}(z)\Bigl[A_s^t(z)\Bigl(\sum_{j=1}^k a_{ij}(t)e_j\Bigr)\Bigr]
        \\[5pt]
        &= B_s^{t,\perp}(z)[E_i(t)]. \qedhere
    \end{align*}
\end{proof}

\begin{theorem}\label{thmd}
    In the setting of Remark \ref{remb}, fix $z\in B\backslash N_s^{(3)}$.
    Setting $y(t):=\log( |\det(A_s^t(z))|)$, it holds that
    \begin{align}
        y'(t)=\tr(B_s^{t,\parallel}(z)) \quad \text{and} \quad y''(t)+\tr(B_s^{t,\parallel}(z)^2)+\Ric_k(\operatorname{Im}(A_s^t(z)),\dot \gamma_t)-\tr(D_s^t(z)) = 0. \label{eqad2}
    \end{align}
   Here, $\gamma_t=F_s^t(z)$ and
    \[
        D_s^t(z):=(B_s^{t,\perp}(z))^\ast \circ B_s^{t,\perp}(z):\operatorname{Im}(A_s^t(z))\to \operatorname{Im}(A_s^t(z)),
    \]
    where $^\ast$ denotes the adjoint. 
\end{theorem}
\begin{proof}
    Set $\Pi_t:=\operatorname{Im}(A_s^t(z))$. The matrix representation of $A_s^t(z)$ in the bases $\{e_1,...,e_k\}$ and $\{E_1(t),...,E_k(t)\}$ is given by
    \[
        A_{ij}(t)=-g(A_s^t(z)[e_j],E_i(t)).
    \]
    Since $\proj_{\Pi_t}(E_i'(t))=0$, we have 
    \[
        A_{ij}'(t) = -g(A_s^t(z)'[e_j],E_i(t)),
    \]
    which is just the matrix representation of $\proj_{\Pi_t}\circ A_s^t(z)'$. Since $A_s^t(z)[e_j]$ is a Jacobi field along $\gamma$, we compute for the second derivatives
    \[
        A_{ij}''(t) = g(R(A_s^t(z)[e_j],\dot \gamma_t)\dot \gamma_t,E_i(t)) -g(A_s^t(z)'[e_j],E_i'(t)).
    \]
    Notice that $E_i'(t)=B_s^{t,\perp}(z)E_i(t)\in \Pi_t^\perp$ gives
    \begin{align*}
        g(A_s^t(z)'[e_j],E_i'(t))
        &= g(\proj_{\Pi_t^\perp} \circ A_s^t(z)'\circ (A_s^t(z))^{-1}(A_s^t(z)[e_j]),B_s^{t,\perp}(z) E_i(t))
        \\[5pt]
        &=
        g(B_s^{t,\perp}(z)(A_s^t(z)[e_j]),B_s^{t,\perp}(z) E_i(t))
        \\[5pt]
        &=
        g(D_s^t(A_s^t(z)[e_j]),E_i(t)),
    \end{align*}
    which is the matrix representation of $-D_s^t\circ A_s^t$. Putting everything together, we have proved that
    \[
        A_{ij}''(t) = -(\proj_{\Pi_t}\circ (R(\cdot,\dot \gamma_t)\dot \gamma_t) \circ A_s^t(z))_{ij}+(D_s^t\circ A_s^t)_{ij}.
    \]
    We conclude
    \begin{align*}
        y'(t) = \frac{d}{dt} \log(|\det(A_{ij}(t))|)
        =
        \tr((A_{ij}'(t))(A_{ij}(t))^{-1})= \tr(B_s^{t,\parallel}(z))
    \end{align*}
    and also
    \begin{align*}
        y''(t) &= \tr((A_{ij}''(t))(A_{ij}(t))^{-1}-((A_{ij}'(t))(A_{ij}(t))^{-1})^2) 
        \\[5pt]
        &=-\tr(\proj_{\Pi_t}\circ (R(\cdot,\dot \gamma_t)\dot \gamma_t)|_{\Pi_t}) +\tr(D_s^t(z)) -\tr(B_s^{t,\parallel}(z)^2).
    \end{align*}
    This proves \eqref{eqad2}. 
\end{proof}

\begin{lemma}[Positivity of $\tr(D_s^t)$]
    In the setting of Remark \ref{remb}, suppose that $\bs{\pi}$ satisfies the orthogonality condition \eqref{eqam3}.
    Then there exists a $\mu_s$-negligible set $N_s^{(5)}\supseteq N_s^{(3)}$ such that, for any $z\in B\backslash N_s^{(5)}$ and every $t\in [0,1]$, it holds $g(A_s^t(z)[v],\dot \gamma_t)=0$ for all $v\in T_z\Sigma_s$, where $\gamma_t:=F_s^t(z)$, and thus
    \[
        \tr(D_s^t(z))\geq 0.
    \]
\end{lemma}
\begin{proof}
    We can argue exactly as in the proof of Theorem \ref{thm: self-adjoint I} to show that there exists a $\mu_s$-negligible set $N_s^{(5)}\supseteq N_s^{(3)}$ such that, for any $z\in B\backslash N_s^{(5)}$, it holds
    \[
        g(A_s^t(z)[v],\dot \gamma_t)=0 \quad \forall t\in [0,1],\ \forall v\in T_z\Sigma_s,
    \]
    where $\gamma_t=F_s^t(z)$.
    Differentiating the above identity also yields
    \[
        g(A_s^t(z)'[v],\dot \gamma_t)=0 \quad \forall t\in [0,1],
    \]
    and both identities combine to guarantee
    \[
        0= g(A_s^t(z)'[v],\dot \gamma_t) =g(B_s^{t,\perp}(w),\dot \gamma_t) \quad \forall t\in [0,1],\ \forall w=A_s^t(z)[v]\in \operatorname{Im}(A_s^t(z)).
     \]
    Thus, the linear map $B_s^{t,\perp}$ maps to the spacelike orthogonal complement of $\dot \gamma_t$. It follows that
    \[
        \tr(D_s^t(z)) = -\sum_{i=1}^k g(B_s^{t,\perp}(z)(E_i(t)), B_s^{t,\perp}(z)(E_i(t))) \geq 0,
    \]
    where $(E_i(t))_i$ is any orthonormal basis of the spacelike subspace $\operatorname{Im}(A_s^t(z))$. 
\end{proof}

\begin{remark}
    For the case $k=n-1$ and under the assumption \eqref{eqam3} we saw before that $\im B_s^{t, \perp}(z)=\{0\}$. Hence, $D_s^t(z)= (B_s^{t, \perp}(z))^* \circ B_s^{t, \perp}(z): \im A^t_s \rightarrow \im A^t_s$. It follows that 
     \begin{align}
        y'(t)=\tr(B_s^{t,\parallel}(z))= \tr(B_s^{t}(z)) \quad \text{and} \quad y''(t)+\tr(B_s^{t}(z)^2)+\Ric(\dot \gamma_t,\dot \gamma_t) = 0.
    \end{align}
    For this we also recall that $\Ric_{n-1}(\operatorname{Im}(A_s^t(z)),\dot \gamma_t)= \Ric(\dot\gamma_t, \dot \gamma_t).$
\end{remark}
\subsection{Convexity-type inequality for the Jacobian}
\label{subsec: convexity ineq for Jacobian}

In this subsection, we combine all results obtained so far to prove the desired convexity-type inequality for the Jacobian $|\det \tilde D F_s^t(z)|$, which we have previously identified as the crucial step in the proof of our main results.

We begin with the following theorem, which summarizes the results established so far.

\begin{theorem}[Jacobian along $q$-geodesics]\label{summary}
    Fix $0<q<1$. Let $(\mu_0,\mu_1)\in\Prob_c(M)^2$ be $q$-separated by $(\pi,u,v)$. Let $(\mu_t)$ be a locally uniformly spacelike $k$-rectifiable $q$-geodesic from $\mu_0$ to $\mu_1$ with associated dynamical optimal coupling $\bs{\pi}$. Let $(\Sigma_t)_{t \in [0,1]}$ be a locally uniformly spacelike family of $C^1$-submanifolds with $\mu_t \ll \mathcal{H}^k_{\Sigma_t}$.  Fix $s\in (0,1)$, let $u_s$ be as in Theorem \ref{thma}, and set $B:=Z_s(S)\cap\Sigma_s$, where $S$ is the set from Definition \ref{def: separat}. Moreover, let
    \[
        F_s^t:B \to M,\ F_s^t(z):=\exp_z((t-s) \nabla^{q'} u_s(z)).
    \]

    Then $(\operatorname{Id}\times F_s^t)_\#\mu_s=(\e_s,\e_t)_\#\bs{\pi}$ and $F_s^t(\gamma_s)=\gamma_t$, $t\in [0,1]$, for $\bs{\pi}$-a.e.\ $\gamma$,  and there exists a $\mu_s$-negligible set $N_s\subseteq \Sigma_s$ such that the following properties hold:
    \begin{enumerate}[label=(\roman*)]
        \item For each $z\in B\backslash N_s$, $F_s^t$ is approximately differentiable at $z$ for every $t\in [0,1]$. Moreover,
        for every $v\in T_z\Sigma_s$, the curve
        \[
            [0,1]\ni t\mapsto A_s^t(z)[v]:=\tilde DF_s^t(z)[v]
        \]
        is a Jacobi field along $t\mapsto \gamma_t:=F_s^t(z)$.
        \item For $z\in B\backslash N_s$ and all $t\in [0,1]$, the linear map $A_s^t(z):T_z\Sigma_s\to \operatorname{Im}(A_s^t(z))$ is an isomorphism onto the spacelike subspace $\operatorname{Im}(A_s^t(z))$. Moreover, for every $t\in [0,1]$, it holds that
        \begin{align}
            \rho_t(F_s^t(z)) |\det(A_s^t(z))| \geq \rho_s(z)\quad  \text{for $\mu_s$-a.e. $z$}. \label{eq: Monge-Ampere}
        \end{align}
        If $t\in (0,1)$, then equality holds above.
        \item For $z\in B\backslash N_s$ and $t\in [0,1]$, the maps
        \begin{align}
            &B_s^t(z):=(A_s^t(z))'\circ (A_s^t(z))^{-1}:\operatorname{Im}(A_s^t(z))\to T_{\gamma_t}M,
            \\[5pt]
            &B_s^{t,\parallel}(z):= \proj_{\operatorname{Im}(A_s^t(z))}\circ B_s^t(z) \quad \text{ and } \quad B_s^{t,\perp}(z) := \proj_{(\operatorname{Im}(A_s^t(z)))^\perp}\circ B_s^t(z)
        \end{align}
        are well-defined.
         Additionally, setting $y(t):=\log( |\det(A_s^t(z))|)$, it holds that
        \begin{align}
            y'(t)& =\tr(B_s^{t,\parallel}(z)) \, , \notag \\
            y''(t) & +\tr(B_s^{t,\parallel}(z)^2)+\Ric_k(\operatorname{Im}(A_s^t(z)),\dot \gamma_t)-\tr(D_s^t(z)) = 0 \, , \label{eqaf}
        \end{align}
        where $D_s^t(z):=(B_s^{t,\perp}(z))^\ast \circ B_s^{t,\perp}(z)$. 
        If $k=1$ or if the orthogonality condition \eqref{eqam3} holds, then
        \begin{align}
            y''(t)+\frac 1k y'(t)^2+\Ric_k(\operatorname{Im}(A_s^t(z)),\dot \gamma_t)-\tr(D_s^t(z)) \leq 0. \label{eqad}
        \end{align}
        In the case $k=1$, this holds as an equality.
            \item If the orthogonality assumption \eqref{eqam3} holds, then $\operatorname{Im}(A_s^t(z))$ is orthogonal to $\dot \gamma_t$ and moreover $\tr(D_s^t(z))\geq 0$ for all $z\in B\backslash N_s$ and $t\in [0,1]$.

    \end{enumerate}
\end{theorem}
    \begin{remark}
        If $k=n-1$ and if the orthogonality condition \eqref{eqam3} holds, then $\tr(D_s^t(z))=0$ for $z\in B\backslash N_s$ and $t\in [0,1]$, and
        \begin{align}
        \label{eq: OC raychaudhuri}
            y''(t)+\frac 1 {n-1} y'(t)^2+\Ric(\dot \gamma_t,\dot \gamma_t)\leq 0.
        \end{align}
        \end{remark}
\begin{proof}
    It suffices to set
    \[
        N_s:=\bigcup_{i=1}^m N_s^{(i)},
    \]
    where $m=3$ or $m=5$, depending on whether the orthogonality condition \eqref{eqam3} holds. 
\end{proof}

We are almost in a position to prove how the desired convexity-type inequality for $|\det \tilde DF_s^t(z)|$ follows from \eqref{eqad}. The argument relies on a classical comparison result. 

Recall that, for a continuous function $\kappa:[0,\theta]\to \R$ and $t\in [0,1]$, the \emph{generalized distortion coefficients} \cite{KettererComparison} are defined as
    \[
        \sigma_{\kappa}^{(t)}(\theta):=
        \begin{cases}
            \frac{\sin_{\kappa}(t\theta)}{\sin_{\kappa }(\theta)},&\ \text{if } \sin_{\kappa}(s\theta)>0 \text{ for all } s\in (0,1],
            \\[5pt]
            \infty,&\ \text{otherwise,}
        \end{cases}
    \]
where $\sin_\kappa$ is the unique solution of
\[
    \sin_{\kappa}''+ \kappa \sin_{\kappa} = 0 \quad \text{with} \quad \sin_{\kappa}(0)=0,\ \sin_{\kappa}'(0)=1.
\]
We also define $\kappa^-:[0,\theta]\to \R,\ \kappa^-(t):=\kappa(\theta-t)$. One can show that $\sigma_{\kappa}^{(t)}(\theta)<\infty$ if and only if $\sigma_{\kappa^-}^{(t)}(\theta)<\infty$ \cite[Remark 3.7]{KettererComparison}. Moreover, in this case, given any $u_0,u_1\in \R$, one computes that the function 
\[
    v(t):=\sigma_{\kappa^-}^{(1-t)}(\theta)u_0+\sigma_{\kappa}^{(t)}(\theta)u_1
\]
satisfies
\[
    v''+\kappa(t\theta)\theta^2 v= 0 \quad \text{with} \quad v(0)=u_0,\ v(1)=u_1.
\]

This justifies why the following theorem is indeed a comparison theorem.

\begin{theorem}[Comparison results]\label{thmc}
Fix $\kappa$ and $\theta$ as above. If $u:[0,1]\to (0,\infty)$ with $u\in C([0,1])\cap C^2((0,1))$ satisfies
\begin{align}
    u''(t) +\kappa(t\theta) \theta^2 u(t) \leq 0\ (\text{resp.\ } \geq 0)\quad \forall t\in (0,1), \label{eqaj}
\end{align}
then $u\geq v$ (resp.\ $u\leq v$) with
\begin{align}
    v(t) := \sigma_{\kappa^-}^{(1-t)}(\theta)u(0) + \sigma_{\kappa}^{(t)}(\theta)u(1),\ \quad t\in [0,1]. \label{eqak}
\end{align}
In addition, if the inequality in \eqref{eqaj} is strict, then the inequality in \eqref{eqak} is strict as well for every $t\in (0,1)$.
\end{theorem}
\begin{proof}
    The result is classical if $\kappa$ is constant. In the general case, the inequality "$u\geq v$" is proved in \cite[Proposition 3.8]{KettererComparison}; the converse follows from the same methods.
\end{proof}

\begin{corollary}[Convexity-type inequality for the Jacobian]
    In the setting of Theorem \ref{summary}, suppose that \eqref{eqam3} holds, and fix $z\in B\backslash N_s$.
    \begin{enumerate}[label =(\roman*)]
        \item Suppose $\TRic_k \geq K\in \R$, and let $k'\geq k$. Then
     \begin{align}
        |\det A_s^t(z)|^\frac{1}{k'}
        \geq 
        \sigma_{\frac{K-\kappa_\gamma^-}{k'}}^{(1-t)}(\ell(\gamma_0,\gamma_1))\, |\det A_s^0(z)|^\frac{1}{k'}+ \sigma_{\frac{K-\kappa_\gamma}{k'}}^{(t)}(\ell(\gamma_0,\gamma_1))\, |\det A_s^1(z)|^\frac{1}{k'} \label{eqag2}
    \end{align}
    holds for all $t\in [0,1]$, where $\gamma_t:=F_s^t(z)$ and
    \[
        \kappa_\gamma:[0,\ell(\gamma_0,\gamma_1)]\to \R,\ \kappa_\gamma(\ell(\gamma_0,\gamma_1)t)\, \ell(\gamma_0,\gamma_1)^2:= \tr{(D_s^t(z))},\quad t\in [0,1].
    \]
    Notice that $(\gamma_0,\gamma_1)\in S\subseteq I^+$, and thus $\ell(\gamma_0,\gamma_1)>0$.
        \item Suppose that $k=1$ and $\TRic_1 \leq K\in \R$.  
        Then
    \begin{align}
        |\det A_s^t(z)| \leq \sigma_{K}^{(1-t)}(\ell(\gamma_{0},\gamma_{1}))\, |\det A_s^0(z)|+ \sigma_{K}^{(t)}(\ell(\gamma_0,\gamma_{1}))\, |\det A_s^1(z)| \label{eqag}
    \end{align}
    holds for all $t\in [0,1]$, where $\gamma_t:=F_s^t(z)$.
    \end{enumerate}
\end{corollary}
\begin{proof}
    \begin{enumerate} [label =(\roman*)]
        \item Recall that $y(t)=\log( |\det(A_s^t(z))|)$. Differentiating $|\det A_s^t(z)|^\frac{1}{k'}=\exp(y(t)/k')$, it is a simple consequence of \eqref{eqad} that
        \[
                (|\det A_s^t(z)|^\frac{1}{k'})''+\frac{(\Ric_k(\operatorname{Im}(A_s^t(z)),\dot \gamma_t)-\tr(D_s^t(z)))}{k'}|\det A_s^t(z)|^\frac{1}{k'} \leq 0.
        \]
        Thus, since $\operatorname{Im}(A_s^t(z))$ is orthogonal to $\dot \gamma_t$, our hypothesis implies 
        \[
                (|\det A_s^t(z)|^\frac{1}{k'})''+\frac{K-\kappa_\gamma(|\dot \gamma_t|_gt)}{k'}|\dot \gamma_t|_g^2|\det A_s^t(z)|^\frac{1}{k'} \leq 0.
        \]
        Using that $|\dot \gamma_t|=\ell(\gamma_0,\gamma_1)$ since $\gamma$ is a maximizing geodesic by Theorem \ref{thma}, we conclude in light of the comparison result Theorem \ref{thmc}.
        \item 
        In this case, equality in \eqref{eqad}, positivity of $\tr(D_s^t(z))$ and our hypothesis ${\TRic}_1 \leq K$ imply that $|\det A_s^t(z)|=\exp(y(t))$ satisfies
        \[
            |\det A_s^t(z)|''+ K |\dot \gamma_t|_g^2 |\det A_s^t(z)| \geq 0, 
        \]
        and we conclude as before.  \qedhere
    \end{enumerate}
\end{proof}

\begin{remark}
    In the context of the result above, recall that for $k=n-1$ we have $\kappa_\gamma\equiv 0$. 
\end{remark}

\subsection{Proofs of the main results}
\label{subsec: proofs of main results}

We have armed ourselves with all the necessary tools to show $(i)\Rightarrow(ii)$ in Theorem \ref{upper} and in Theorem \ref{lower2}. For the converse directions, we need the following proposition. We denote by $\operatorname{sing}(\ell)$ the set where the time separation fails to be smooth.

\begin{proposition}[Constructing $q$-geodesics]\label{prop: constr. q-geodesic}
    Let $(x_0,y_0)\in (M\times M)\setminus\operatorname{sing}(\ell)$ be such that $\nabla^2\ell_{y_0}^q(x_0)$ is negative definite. Suppose that $v\in T_{x_0}M$ is a future-directed unit timelike vector such that $[0,1]\ni t \mapsto \exp_{x_0}(t\eta v)$ is the unique maximizing geodesic from $x_0$ to $y_0$, where $\eta:=\ell(x_0,y_0)>0$. 
    Fix $\eps>0$. Then, given any smooth $k$-dimensional spacelike submanifold $x_0\in \Sigma_0'\subseteq M$ with $T_{x_0}\Sigma_0'=\Pi$, and any function $u:M\to \R$ that is smooth near $x_0$ and that satisfies
\begin{align}
    \nabla u(x_0) = \nabla \frac{\ell^q_{y_0}}{q}(x_0)=-\eta^{q-1}v \quad \text{ and } \quad \nabla^2 u(x_0) = 0> \nabla^2 \ell_{y_0}^q(x_0), \label{eq: jet of u}
\end{align}
there exist a compact neighbourhood $X$ of $x_0$ and $\delta>0$ such that the following properties hold:
\begin{enumerate}[label=(\roman*)]
    \item $u$ is smooth on $X$, we have $\nabla^{q'} u(x_0)=\eta v$ and the map 
    \[
        [0,1]\times \mathring{X} \ni (t,x)\mapsto F^t(x):=\exp_x(t\nabla^{q'} u(x)),
    \]
    is well-defined and smooth. Moreover, for any $x\in \mathring{X}$, $[0,1]\ni t\mapsto F^t(x)$ is the unique maximizing geodesic connecting its endpoints.
    \item If $\mu_0\in \Prob(M)$ is a probability measure that is absolutely continuous w.r.t.\  $\mathcal{H}^k_{\Sigma_0'\cap \mathring{X}}$, then $F^1$ is an optimal transport map from $\mu_0$ to $\mu_1:=(F^1)_\#\mu_0$, and the measures are $q$-separated; in particular, the curve $\mu_t:=(F^t)_\#\mu_0$ is a $q$-geodesic, and the associated dynamical optimal coupling is given by
    \[
        (x\mapsto [t\mapsto F^t(x)])_\#\mu_0.
    \]
    \item For any $t\in [0,\delta]$, the map $F^t$ acts diffeomorphically on $\mathring{X}$. Moreover, the family of smooth submanifolds $(\Sigma_t:=F^t(\Sigma_0'\cap \mathring{X}))_{t\in [0,\delta]}$ is locally uniformly spacelike.   
    \item For $s,t\in [0,\delta]$, set $F_s^t:=F^t\circ (F^s)^{-1}:\Sigma_s\to M$. Then the $(1,1)$-tensor fields
    \[
        B_s^t(z):=\Big(\frac{D}{\partial t} DF_s^t(z)\Big) \circ (DF_s^t(z))^{-1}:T_{F_s^t(z)}\Sigma_t\to T_{F_s^t(z)}M
    \]
    depend smoothly on $t,s$ and $z\in \Sigma_s$. Moreover,  $B_s^0(F^s(x_0))=0$.
    \end{enumerate}
    If, moreover, $u$ and $|\nabla u|_g$ are constant on $\Sigma_0'$, then we have additionally:
    \begin{enumerate}
       \item[(v)] We have $(F^t)'(x)\perp T_{F^t(x)}\Sigma_t$ for all $x\in \Sigma_0=\mathring{X}\cap \Sigma_0'$ and $t\in [0,\delta]$. 
       \item[(vi)] For any $t\in [0,\delta]$ and any $x\in \Sigma_0$, we have 
    \[
        |\operatorname{Ric}_k(T_{F^t(x)}\Sigma_t,(F^t)'(x)) -|(F^t)'(x)|_g^2 \operatorname{Ric}_k(\Pi,v) | \leq \eps |(F^t)'(x)|_g^2. 
    \]
   \end{enumerate}
 \end{proposition}
 \begin{proof}
      For $(i)$, note that $\nabla^{q'} u(x_0)=\eta v$ follows from $\nabla u(x_0)=-\eta^{q-1}v$. It is clear that $X$ can be chosen small enough such that $u$ is smooth on $X$ and such that the map $F^t(x)$ is well-defined. The fact that $t\mapsto F^t(x)$ is the unique maximizing geodesic for small $X$ follows from the fact that $(x_0,y_0)$ does not belong to the future cut locus. 
     
     We prove (ii). Since $u$ is smooth in a neighbourhood of $x_0$ and satisfies \eqref{eq: jet of u}, the proof of Lemma 8.3 in \cite{McCann2020ricci} asserts that there exist two (arbitrarily small) compact neighbourhoods $X$ of $x_0$ and $Y$ of $y_0$ with $X\times Y\subseteq (M\times M)\backslash \operatorname{sing}(\ell)$ such that $u$ is smooth on $X$ as well as $\tfrac{1}{q}\ell^q$-convex on $X$ relative to $X\times Y$. Since $\ell$ is Lipschitz on $X\times Y$,  the $\tfrac{1}{q}\ell^q$-conjugate of $u$, denoted by $v:Y\to \R$, is continuous. 

     \noindent \textbf{Claim:} We claim that $\operatorname{graph}(F^1)=\{(x,F^1(x))\mid x\in \mathring{X}\}$ is contained in
    \begin{align}
        \{(x,y)\in X\times Y\mid u(x)+v(y)=\tfrac{1}{q}\ell^q(x,y)\}\subseteq X\times Y. \label{eq: u,v subdif}
    \end{align}
    Indeed, for each $x\in \mathring{X}$, continuity of $v$ ensures the existence of some $y\in Y$ such that
    \[
        u(x)= \sup_{y'\in Y}\Bigl(\tfrac{1}{q}\ell^q(x,y')-v(y')\Bigr)=
        \tfrac{1}{q}\ell^q(x,y)-v(y).
    \]
    Since $u$ and $v$ are conjugate to one another, this implies
    \[
        \tfrac{1}{q}\ell^q(x,y)-u(x) = v(y) = \sup_{x'\in X} \Big(\tfrac{1}{q}\ell^q(x',y)-u(x')\Bigr)
    \]
    (in particular, $(x,y)$ belongs to the set in \eqref{eq: u,v subdif}).
    This means that the mapping $x'\mapsto \tfrac{1}{q}\ell^q(x',y)-u(x')$ attains its maximum at $x\in \mathring{X}$. Because $\ell$ is smooth on $X\times Y$, we may differentiate w.r.t.\ $x'$ and obtain
    \[
        \nabla u(x) = \nabla \frac{\ell_y^q}{q}(x).
    \]
    Thus
    \[
        y \overset{\eqref{eqah}}{=} \exp_x\Bigl(\nabla^{q'} \frac{\ell_y^q}{q}(x)\Bigr) = \exp_x(\nabla^{q'} u(x))= F^1(x),
    \]
    hence $\operatorname{graph}(F^1|_{\mathring{X}})$ is indeed contained in \eqref{eq: u,v subdif}, proving the claim.
    
    Now let $\mu_0$ be as in $(ii)$. From the claim, we know that $F^1$ maps to $Y$, and hence $\supp(\mu_0\times \mu_1)$ is compact and $\supp(\mu_0 \times \mu_1) \subseteq X\times Y\subseteq \{\ell>0\}$.
    Since $\ell^q$ is continuous and finite-valued on $\{\ell>0\}$, and $\operatorname{graph}(F^1)$ is contained in the $\frac 1q \ell^q$-subdifferential \eqref{eq: u,v subdif} of $u$ (in particular, it is $\frac 1q \ell^q$-cyclically monotone), classical optimal transport results ensure optimality of $F^1$. In particular, by definition,
    \begin{align*}
        (x\mapsto [t\mapsto F^t(x)])_\#\mu_0
    \end{align*}
    is a dynamical optimal coupling from $\mu_0$ to $\mu_1$ with associated $q$-geodesic $\mu_t=(F^t)_\#\mu_0$.
    Moreover, since $\supp(\mu_0\times \mu_1)$ is compact and contained in $\{\ell>0\}$, the measures $\mu_0$ and $\mu_1$ are $q$-separated \cite[Lemma 4.4]{McCann2020ricci}; in fact, they are $q$-separated by $(\pi,u_{|\supp(\mu_0)},v_{|\supp(\mu_1)})$), where $\pi:=(\operatorname{Id}\times F^1)_\#\mu_0$. This concludes the proof of (ii).

    We prove $(iii)$. The first statement follows from the inverse function theorem, noticing that the mapping
    \[
        [0,1]\times \mathring{X}\to \R\times M,\ (t,x)\mapsto (t,\exp_x(t\nabla^{q'} u(x))),
    \]
    has non-vanishing Jacobian at $(0,x_0)$. The second statement follows from the same observations; indeed, since $T_{x_0}\Sigma_0'=\Pi$ is spacelike, we may choose $\delta$ and $\mathring{X}$ sufficiently small such that the family  $(\Sigma_t)_{t\in [0,\delta]}$ remains locally uniformly spacelike.

    We prove $(iv)$. Smoothness follows from the inverse function theorem as in $(iii)$ for sufficiently small $\delta$. Notice that
    \[
        B_s^0(F^s(x_0)) = \frac{D}{\partial t}\Big|_{t=0} DF^t(x_0)=\nabla_\bullet \nabla^{q'} u(x_0)=0
    \]
    since $\nabla^2u(x_0)=0$.
    
    We turn to the proof of $(v)$. Since $T_{F^t(x)}\Sigma_t=DF^t(x)[T_x\Sigma_0']$, we need to show that $DF^t(x)[v]\perp \dot \gamma_t$ for all $v\in T_x\Sigma_0'$, where $\gamma_t=F^t(x)$. Fix such a $v$, then $DF^t(x)[v]$ is a Jacobi field along $\gamma_t$ with initial conditions
     \[
        J(0)=v \quad \text{ and } \quad J'(0) = \nabla_v \nabla^{q'} u(x).
     \]
     By the Jacobi equation, $g(J(t),\dot \gamma_t)$ is linear in $t$. Now, since $u$ is constant on $\Sigma_0'$, it follows that $v\in T_x\Sigma_0'\perp \nabla u(x)\parallel \nabla^{q'}  u(x)=\dot \gamma_0$, implying that $g(J(0),\dot \gamma_0)=0$. Since also $|\nabla u|_g$ is constant on $\Sigma_0'$, we have
     \[
        2g(J'(0),\dot \gamma_0)=2g(\nabla_v \nabla^{q'} u(x),\nabla^{q'}  u(x)) = \nabla_v g(\nabla^{q'} u(x),\nabla^{q'} u(x)) =0.
     \]
     Hence, it holds that $g(J(t),\dot \gamma_t)=0$ for all $t\in [0,1]$. This concludes $(v)$.

     We are left to show $(vi)$. Notice that the expression on the left-hand side depends continuously on $t$ and $x$. Thus, upon choosing $\delta$ smaller and restricting $\mathring{X}$ if necessary, the statement follows from
     \[
        |(F^0)'(x_0)|_g=\eta>0 \text{ and } \operatorname{Ric}_k(T_{F^0(x_0)}\Sigma_0,(F^0)'(x_0))= \operatorname{Ric}_k(\Pi,\eta v)=\eta^2 \operatorname{Ric}_k(\Pi,v). \qedhere
     \]
 \end{proof}

\begin{proof}[Proof of Theorem \ref{lower2}]
We prove $(i)\Rightarrow (ii)$. First consider $t\in (0,1)$. Fix any $s\in (0,1)$, then 
\begin{align}
    S_{k'|k} (\mu_t) 
    &=-\int \rho_t^{-\frac{1}{k'}}\, d\mu_t(x) =-\int \rho_t^{-\frac{1}{k'}}(F_s^t(z))\, d\mu_{s}(z)  \nonumber
    \\
    \text{by \eqref{eqj}} \quad &= - \int \rho_{s}^{-\frac{1}{k'}}(z) |\det \tilde DF_s^t(z)|^{\frac{1}{k'}} \, d\mu_{s}(z)  \nonumber
    \\
    \text{by \eqref{eqag2}} \quad &\leq -  \int
    \rho_{s}^{-\frac{1}{k'}}(\gamma_s) \Bigl(\sigma_{\frac{K-\kappa_\gamma^-}{k'}}^{(1-t)}(\ell(\gamma_0,\gamma_1))\, |\det \tilde DF_s^0(\gamma_s)|^{\frac{1}{k'}} \nonumber \\
    &\quad + \sigma_{\frac{K-\kappa_\gamma}{k'}}^{(t)}(\ell(\gamma_0,\gamma_1))\, |\det \tilde DF_s^1(\gamma_s)|^{\frac{1}{k'}}\Bigr) \, d\bs{\pi}(\gamma)  \nonumber
    \\
    \text{by \eqref{eqj}} \quad &\leq
    -\int
    \sigma_{\frac{K-\kappa_\gamma^-}{k'}}^{(1-t)}(\ell(\gamma_0,\gamma_1))\, \rho_0^{-\frac{1}{k'}}(\gamma_0)+ \sigma_{\frac{K-\kappa_\gamma}{k'}}^{(t)}(\ell(\gamma_0,\gamma_1))\, \rho_{1}^{-\frac{1}{k'}}(\gamma_1)\, d\bs{\pi}(\gamma). \label{eqal}
\end{align}
 Notice that we have used $F_s^t(\gamma_s)=\gamma_t$ for $\bs{\pi}$-a.e.\ $\gamma$ in the step of the first inequality.
 
 If $t=0$ or $t=1$, then the inequality we have to show is trivial if we can establish that 
 \[
    \sigma_{\frac{K-\kappa_\gamma}{k'}}^{(\tau)}(\ell(\gamma_0,\gamma_1))=\sigma_{\frac{K-\kappa_\gamma^-}{k'}}^{(\tau)}(\ell(\gamma_0,\gamma_1))=\tau \quad \text{ for $\tau=0$ and $\tau=1$.}
 \]
 This is obvious from the definition of the distortion coefficients as soon as they are finite. Finiteness follows from \eqref{eqag2}, noticing that all the Jacobians involved are positive real numbers. This proves $(i)\Rightarrow (ii)$. $(ii)\Rightarrow (iii)$ is trivial. 
 
  We show $(iii)\Rightarrow (i)$: Suppose, for contradiction, that there exist $x_0\in M$, a spacelike $k$-plane $\Pi\subseteq T_{x_0}M$, and a timelike unit vector $v\in T_{x_0}M$ (which we may assume to be future-directed) such that $v$ is orthogonal to $\Pi$ and
    \begin{align}
        \Ric_k(\Pi,v)\leq K-2\eps<K. \label{eqav}
    \end{align}
    
     For $\eta>0$ sufficiently small, let $y_0:=\exp_{x_0}(\eta v)$. We may assume that $\ell$ is smooth in a neighbourhood of $(x_0,y_0)$ and that $t\mapsto \exp_{x_0}(t\eta v)$ is the unique maximizing geodesic from $x_0$ to $y_0$. Hence
    \[
        \nabla \frac{\ell^q_{y_0}}{q}(x_0) =- \ell(x_0,y_0)^{q-2} \eta v = -\eta^{q-1} v
    \]
    (recall that $\ell_{y_0}(x)=\ell(x,y_0)$).
   After possibly shrinking $\eta$, we may assume that the Hessian of $\ell_{y_0}^{q}$ at $x_0$ is negative definite  (see \cite[Corollary~8.2]{McCann2020ricci}).
   
   Now let us construct a smooth $k$-dimensional submanifold $\Sigma_0'$ as well as a function $u:M\to \R$ that satisfy the hypothesis of the preceding proposition and such that $u$ and $|\nabla u|_g$ are constant on $\Sigma_0'$.

   Since $v$ is orthogonal to $\Pi$, we can fix a system of normal coordinates $(x^1,...,x^n)$ around $x_0$ with $\frac{\partial}{\partial x^1}(x_0)=v$ and such that $\Pi= T_{x_0}\Sigma_0'$, where $\Sigma_0'$ is the $k$-dimensional spacelike submanifold
   \[
    \Sigma_0' = \{x^1=x^2=...=x^{n-k}=0\}.
   \]
    Set
     \begin{align}
        \quad u(x^1,..,x^n) := f(x^1) \bar f(x^2,...,x^n) \label{eqap}
     \end{align}
     for some smooth function $\bar f$ with $\bar f(x_0)=1$ and $f(x^1):=-\eta^{q-1}x^1$. Clearly, $u$ is constant on $\Sigma_0$ for any choice of $\bar f$.
    Since, for $x\in \Sigma_0'$, we have
    \[
        g(\nabla u(x),\nabla u(x))=\sum_{j,k} g^{1j}(x)g^{1k}(x)g_{jk}(x)f'(x^1)^2\bar f(x^2,...,x^n)^2,
    \]
    we can set
     \begin{align}
        \bar f(x^2,...,x^n):=\Big(\sum_{j,k} g^{1j}(x)g^{1k}(x)g_{jk}(x)\Big)^{-\frac 12},\ x=(0,x^2,...,x^n) \label{eqaq}
     \end{align}
     to achieve that also $|\nabla u|_g$ is constant on $\Sigma_0'$ (upon restricting the system of coordinates, we may assume that $u$ is well-defined on an open set containing $\Sigma_0'$ since the right-hand side of \eqref{eqaq} equals $1$ at $x=x_0$ (because $(x^1,...,x^n)$ are normal coordinates)). 
     
     With this choice of $\Sigma_0'$ and $u$, let us show all required properties of the above proposition. By construction, $u$ and $|\nabla u|_g$ are constant on $\Sigma_0'$, and $\Sigma_0'$ is a smooth spacelike $k$-dimensional submanifold with $T_{x_0}\Sigma_0'=\Pi$. Finally, notice the first derivatives of the metric tensor vanish at $x_0$, and thus the first derivatives of $\bar f$. Since also $f(x_0)=0$ and $f''(x^1)=0$, we conclude that
     \[
        \nabla u(x_0)=-\eta^{q-1}\frac{\partial}{\partial x^1}(x_0)=-\eta^{q-1}v \quad \text{and} \quad \nabla^2 u(x_0) = 0.
     \]
    
    We have proved that all the properties of the above proposition are satisfied. Let $X$ and $\delta$ be given as in the proposition.
    
    For any $r>0$ with $B_r^h(x_0)\subseteq \mathring{X}$, let $\mu_0^r$ denote the uniform $\mathcal{H}^k_{\Sigma_0'}$-distribution on $\Sigma_0'\cap B_r^h(x_0)$. Let $(\mu_t^r:=(F^t)_\#\mu_0^r)$ denote the associated $q$-geodesic guaranteed by Proposition \ref{prop: constr. q-geodesic}, and notice that, for $t\in [0,\delta]$, $\mu_t^r$ is concentrated on the smooth submanifold $\Sigma_t^r:=F^t(\Sigma_0'\cap B_r^h(x_0))$. From Part (vi) and \eqref{eqav}, we have
    \begin{align}
        \Ric_k(T_{F^t(x)}\Sigma_t^r,(F^t)'(x)) \leq  (K-\eps)|(F^t)'(x)|_g^2 \label{eqai}
    \end{align}
    for all $x\in \Sigma_0^r$ and $t\in [0,\delta]$, where $F^t$ denotes the map from the proposition.

    For $s,t\in [0,\delta]$, set $F_s^t:=F^t\circ (F^s)^{-1}:\Sigma_s^r\to M$, and notice that it induces $(\e_s,\e_t)_\#\bs{\pi}^r$, where $\bs{\pi}^r$ is the dynamical optimal coupling associated to $(\mu_t^r)$.   
   By Part (iv) of Proposition \ref{prop: constr. q-geodesic}, we can choose $r$ and $\delta_0\leq \delta$ sufficiently small such that
    \[
        |\tr(B_s^{t,\parallel}(z)^2)| +\frac 1k|\tr( B_s^{t,\parallel}(z))^2| < \eps \ell(\gamma_0,\gamma_1)^2 \quad \forall s,t\in [0,\delta_0], \forall z\in \Sigma_s^r.
    \]
    Here, $\gamma_t =F_s^t(z)$ and $B_s^{t,\parallel}(z)$ is, of course, defined as the orthogonal projection of $B_s^t(z)$ onto the spacelike subspace $T_{F_s^t(z)}\Sigma_t^r$.
    
    Now consider the $q$-geodesic $(\hat \mu_t^r:=\mu_{t\delta_0}^r)_{t\in [0,1]}$, and notice that, by Proposition \ref{prop: constr. q-geodesic}, this is a locally uniformly spacelike $q$-geodesic. Since $(\mu_t)$ has $q$-separated endpoints, the same holds for $(\hat \mu_t^r)$ \cite[Proposition 5.5]{McCann2020ricci}; the associated (unique) dynamical optimal coupling is $\hat {\bs{\pi}}^r=(x\mapsto [t\mapsto F^{t\delta_0}(x)])_\#\mu_0^r$. In particular, $(\hat \mu_t^r)$ satisfies the orthogonality condition \eqref{eqam3} thanks to Part $(v)$ of Proposition \ref{prop: constr. q-geodesic}, and is a $q$-geodesic as in Theorem \ref{lower2}.
    
    Fix any $s\in (0,1)$; the coupling $(\e_s,\e_t)_\#\hat {\bs{\pi}}^r$  is induced by the map $\hat F_s^t=F_{s\delta_0}^{t\delta_0 }$. It is then not difficult to check that, for $z\in \hat \Sigma_s^r:=\Sigma_{s\delta_0}^r$, it holds
    \[
        \hat B_s^t(z) = \delta_0 B_{s\delta_0}^{t\delta_0}(z),
    \]
    and thus
    \[
        |\tr(\hat B_s^{t,\parallel}(z)^2)| +\frac 1k|\tr(\hat B_s^{t,\parallel}(z))^2|< \delta_0^2 \eps \ell(\gamma_0,\gamma_1)^2= \eps \ell(\hat \gamma_0,\hat \gamma_1)^2,
    \]
    where $\hat \gamma_t = \gamma(t\delta_0)= F_{s\delta_0}^{t\delta_0}(z)=\hat F_s^t(z)$.
    Hence, we deduce from \eqref{eqaf} that, for any $z\in \hat \Sigma_{s}^r$,
    \[
        \hat y''(t) +\frac{1}{k} \hat y'(t)^2+\Ric_k(\operatorname{Im}(\hat A_s^t(z)),\dot {\hat \gamma}_t) -\tr(\hat D_s^t(z)) > -\eps \ell(\hat \gamma_0,\hat \gamma_1)^2.
    \]
       Here, $\hat A_s^t(z):=D\hat F_s^t(z)$ and $\hat y(t):=\log(|\det \hat A_s^t(z)|)$.
    Similarly, by the $2$-homogeneity of the $k$-Ricci curvature, \eqref{eqai} turns into 
    \[
        \Ric_k(\operatorname{Im}(\hat A_s^t(z)),\dot {\hat \gamma}_t) \leq  (K-\eps)\ell(\hat \gamma_0,\hat \gamma_1)^2.
    \]
    Putting everything together, we obtain
    \[
        \hat y''(t) +\frac{1}{k} \hat y'(t)^2+ K\ell(\hat \gamma_0,\hat \gamma_1)^2 -\tr(\hat D_s^t(z)) > 0,
    \]
    and thus
    \[
        (|\det \hat A_s^t(z)|^\frac 1k)'' +\frac{K-\kappa_{\hat \gamma}(\ell(\hat \gamma_0,\hat \gamma_1)t)}{k} \ell(\hat \gamma_0,\hat \gamma_1)^2|\det \hat A_s^t(z)|^\frac 1k>0.
    \]
    Repeating the proof of $(i)\Rightarrow (ii)$ and noticing that the first inequality in \eqref{eqal} holds strictly with "$>$" instead of "$\leq$ by Theorem \ref{thmc}, and that the last step holds as an equality because $\hat F_s^t$ is injective on $\hat \Sigma_s^r$ (indeed, $\hat F_s^t$ is a diffeomorphism, so this is simply the classical change of variables formula), we conclude the proof.
    \end{proof}

\begin{proof}[Proof of Theorem \ref{upper}]
    We first prove $(i)\Rightarrow (ii)$. Let $t\in [0,1]$. Fix any $s\in (0,1)$. We have
    \begin{align*}
        \mathcal{H}^1_{\Sigma_t}(\{\rho_t>0\})
        &=
        \int \rho_t(x)^{-1}\, \d\mu_t(x)
        \\[5pt]
        &=
        \int \rho_t(F_s^{t}(z))^{-1}\, \d\mu_s(z)
        \\[5pt]
        \text{by \eqref{eqj}} \qquad &= \int \rho_{s}(z)^{-1}\, |\det \tilde DF_s^{t}(z)|\, \d\mu_s(z)
        \\[5pt]
        \text{by \eqref{eqag}} \qquad 
        &\leq 
        \int
        \rho_s(\gamma_s)^{-1}\, \left\{\sigma_{K}^{(1-t)}(\ell(\gamma_{0},\gamma_{1}))\, |\det \tilde DF_s^{0}(\gamma_s)|+ \sigma_{K}^{(t)}(\ell(\gamma_{0},\gamma_{1}))\, |\det \tilde DF_s^{1}(\gamma_s)|\right\}\, \d\bs{\pi}(\gamma)
        \\[5pt]
        \text{Rem.\ \ref{remc}} \qquad 
        &= \int
        \left\{\sigma_{K}^{(1-t)}(\ell(\gamma_{0},\gamma_{1}))\, \rho_{0}(\gamma_{0})^{-1}+ \sigma_{K}^{(t)}(\ell(\gamma_{0},\gamma_{1}))\, \rho_{1}(\gamma_1)^{-1}\right\}\, \d\bs{\pi}(\gamma).
    \end{align*}
    Notice that we have used $F_s^t(\gamma_s)=\gamma_t$ for $\bs{\pi}$-a.e.\ $\gamma$ in the step of the inequality.
    
    Now we prove $(ii)\Rightarrow (i)$. Suppose, by contradiction, that there exists $x_0\in M$, a spacelike $1$-plane $\Pi\subseteq T_{x_0}M$, and a future timelike unit vector $v\in T_{x_0}M$ such that $v$ is orthogonal to $\Pi$ with 
    \begin{align}
        \Ric_1(\Pi,v)\geq K+2\eps > K\quad \text{ for some } \eps>0. \label{dhuadadeqedqada}
    \end{align}
    Let us construct $\Sigma_0'$ and $u$ exactly as in the preceding proof (with $k=1$). Again, for $r>0$ with $B_r^h(x_0)\subseteq \mathring{X}$, let $\mu_0^r$ denote the uniform $\mathcal{H}^1_{\Sigma_0'}$-distribution on $\Sigma_0'\cap B_r^h(x_0)$, and $(\mu_t^r:=(F^t)_\#\mu_0^r)$ the associated $q$-geodesic.

    As in the previous proof, Part (vi) of Proposition \ref{prop: constr. q-geodesic} and \eqref{dhuadadeqedqada} imply 
    \begin{align}
        \Ric_1(T_{F^t(x)}\Sigma_t^r,(F^t)'(x)) \geq  (K+\eps)|(F^t)'(x)|_g^2. \label{eqai2}
    \end{align}

    Once again, as in the previous proof, by Part (iv) of Proposition \ref{prop: constr. q-geodesic}, we may choose $r$ and $\delta_0\leq \delta$ such that
    \[
        |\tr(D_s^t(z))| < \eps \ell(\gamma_0,\gamma_1)^2 \quad \forall s,t\in [0,\delta_0],\ \forall z\in \Sigma_s^r.
    \]
    Here, $\gamma_t =F_s^t(z)$, and $D_s^t(z):=(B_s^{t,\perp}(z))^\ast\circ B_s^{t,\perp}(z)$. 

    Consider the reparametrized $q$-geodesic $(\hat {\hat \mu}_t^r)=(\mu_{t\delta_0}^r)$. As in the proof before, one shows that $(\hat {\hat \mu}_t^r)$ is a locally uniformly spacelike $q$-geodesic with $q$-separated endpoints. Now fix any $0<t_0<t_1<1$, and set $\hat \mu_t^r:=\hat {\hat \mu}^r_{\tau(t)}$. with $\tau(t):=(1-t)t_0+tt_1$. Notice that $\hat \mu_t$ satisfies the orthogonality condition \eqref{eqam3}. In particular, $(\hat \mu_t^r)$ is a $q$-geodesic as in Theorem \ref{upper}, and its associated dynamical optimal coupling is given by $\hat {\bs{\pi}}^r=(x\mapsto [t\mapsto F^{\delta_0\tau(t)}(x)])_\#\mu_0^r$
    
    Fix any $s\in (0,1)$; the coupling $(\e_s,\e_t)_\#\hat {\bs{\pi}}^r$  is induced by the map $\hat F_s^t=F_{\delta_0\tau(s)}^{\delta_0\tau(t)}$. Thus, for any $z\in \hat \Sigma_s^r=\Sigma_{\delta_0\tau(s)}^r$, we have
    \[
        | \tr \hat D_s^t(z)| = (t_1-t_0)^2 \delta_0^2|\tr D_{\delta_0\tau(s)}^{\delta_0\tau(t)}(z)| < \eps \ell(\hat \gamma_0,\hat \gamma_1)^2,
    \]
    where $\hat \gamma_t=\gamma(\delta_0\tau(t))=F_{\delta_0\tau(s)}^{\delta_0\tau(t)}(z)=\hat F_s^t(z)$.
    Hence, we deduce from \eqref{eqad} that, for any $z\in \hat \Sigma_{s}^r$,
    \[
        \hat y''(t) +\hat y'(t)^2+\Ric_1(\operatorname{Im}(\hat A_s^t(z)),\dot {\hat \gamma}_t) < \eps \ell(\hat \gamma_0,\hat \gamma_1)^2.
    \]
    Here, $\hat A_s^t(z):=D\hat F_s^t(z)$ and $\hat y(t):=\log(|\det \hat A_s^t(z)|)$.
    As in the proof before, this, together with \eqref{eqai2}, yields
    \[
        |\det \hat A_s^t(z)|'' +K\ell(\hat \gamma_0,\hat \gamma_1)^2|\det \hat A_s^t(z)| < 0,
    \]
    and we obtain a contradiction as explained in the proof of Theorem \ref{lower2}.
\end{proof}

\section{Entropy convexity inequalities and restspace geometry}\label{s6}
 
\subsection{4 Examples}\label{s61}
We begin by giving two examples for optimal transports on spacelike $1$-rectifiable $q$-geodesics in $2$-dimensional Minkowski space: 

\begin{example}\label{ex:1}
We consider the $2$-dimensional Minkowski space $\R^{1,1}$. We set $v=(d, T)$ such that $0 < |d| < T$. Let $A_0=[0,L]\times \{0\}$ and $A_1=[d,L+d]\times \{T\}$ be two spacelike segments in $\R^{1,1}$, and consider two measures that are defined via 
$$ \mu_i : = \mathcal H^1(A_i)^{-1} \mathcal H^1|_{A_i} \, , \quad  i=0,1. $$
The two measures $\mu_0$ and $\mu_1$ are $q$-separated. Indeed, the unique optimal map is $T(x)= x+ v$, and the $q$-geodesic between $\mu_0$ and $\mu_1$ is 
$$\mu_t= \mathcal H^1(A_t)^{-1}\mathcal H^1|_{A_t} \quad \mbox{ where } \, A_t=[t d, L+t d]\times \{tT\}.$$
The spacelike length of $A_t$ w.r.t. the standard Minkowski metric is $L$.  

However, by {\it Lorentz contraction}, the length of an object as measured in a coordinate frame in which it is moving is shorter than its length  in the coordinate frame in which it is at rest. 
So, an observer along the geodesic $t\mapsto t v$, a coordinate frame in which the segments appear to be at rest, would measure the length of the segments to be {\it longer}. Indeed, the observer would measure the length to be $\gamma L$ where $ \gamma= \frac 1 {\sqrt{1-(d/T)^2}}>1$ is the {\it Lorentz factor}. 

To see how the Lorentz factor in front of $L$ appears we project $L\cdot e_1=w$ to the orthogonal complement of $v$. We have that $v^\perp$ is spanned by the vector $z=(T,d)$. Hence, $\proj_{v^\perp}(w)= \frac{\langle w, z\rangle}{\langle z, z\rangle } z= \frac{LT}{T^2-d^2}(T, d).$ So $|\proj_{v^\perp}(w)|= L \frac{T}{\sqrt{T^2- d^2}}=L \frac 1 {\sqrt{ 1- (d/T)^2}}$. 
\end{example}
Example \ref{ex:1} may suggest that also for a general optimal transport between measures supported on lower dimensional subsets we should take into account the Lorentz contraction phenomenon. The next example somehow supports this viewpoint.

\begin{example}  Consider the two line segments $\{(t, -\frac 1 4 t): t\in [1,2]\}=A_0$ and $\{(t,\frac 1 4 t): t\in [1,2]\}=A_1$ in $\R^{1,1}$.  The length in $\R^{1,1}$ of each segment is $L=L_0=L_1= \sqrt{1- \frac 1 {16}}$. We consider two probability measures defined as follows
$$\mu_{i}: = \frac 1 L \mathcal H^1|_{A_i} \, , \quad   i=0,1.$$
A similar example was studied in \cite[Remark 6.2 and Remark 6.4]{Mondino/Ketterer} for measures in $\R^2$. 
The pair $(\mu_0, \mu_1)$ is $q$-separated. Indeed, an optimal map is $T(t, -\frac 1 4t)= (t, -\frac 1 4 t) + \frac 1 2 t(0, 1)$, and the $q$-geodesic between $\mu_0$ and $\mu_1$ is 
$$\mu_s= \mathcal H^1(A_s)^{-1} \mathcal H^1|_{A_s}= \frac 1 {\sqrt{1-\frac 1 {16} (1-2s)^2}}\mathcal H^1|_{A_s}, \ s\in [0,1],$$ 
where $A_s=\{(t, -\frac 1 4 (1-2 s)t): t\in [1,2]\}$.
The spacelike support of each measure $\mu_s$ has $\mathcal H^1$-length $$L_s=\sqrt{1-\frac 1 {16} (1-2s)^2}= \sqrt{-\frac 1 4 s^2 +\frac 1 4 s +  \frac {15} {16}}=:f(s).$$
The function $f(s)$ satisfies $f''(s)- \kappa(s) f(s)=0$ with $\kappa(s)= -\frac{1}{4 f(s)^4}$. Hence 
$$ \mathcal H^1(\supp \mu_s)= \sigma_{-\kappa^-}^{(1-s)}(1) \mathcal H^1(\supp \mu_0) + \sigma_{-\kappa}^{(s)}(1) \mathcal H^1(\supp \mu_1).$$
This identity shows that our main theorem in the case of $1$-rectifiable geodesics is sharp. Indeed, $\R^{1,1}$ is nonnegatively curved and one can compute that the correction term in the main theorem is precisely $\kappa$. We refer to Remark 6.4 in \cite{Mondino/Ketterer} for details. 

Observers that are freely falling along  geodesics $s\in \R\mapsto s\cdot t \cdot (0,1)$, for each  $t\in [0,1]$, would measure the length of $A_s$ differently since, infinitesimally, the segment for these observers appears to be at rest. We project $A_s$ for each $s$ to the restspace of $(0,1)=e$, i.e. the orthogonal complement $e^\perp$. Then, the $\mathcal H^1$-measure of $\proj_{e^\perp}(A_s)= \tilde A_s$ is exactly $1$.  In other words,  we introduce a new reference measure on $A_s$, that is
$(\proj_{e}^{-1})_\sharp \mathcal H^1|_{\tilde A_s}=: \mathcal H^{1,e}$. 
Therefore, with $\mathcal H^{1, e}$ as the  reference measure, it follows that 
$$\mathcal H^{1, e}(A_s)= (1-s) \mathcal H^{1, e}(A_0) + s \mathcal H^{1, e}(A_1).$$
\end{example}
Let us consider an example in the $3$-dimensional Minkowski space. 
\begin{example}
Let $A_0$ be the quarter arc of the unit circle in $\R^2 \times\{0\}\subset \R^{2,1}$ starting in $(1,0,0)$ and ending in $(0,1,0)$. Another quarter arc is the arc $A_1$ in $\R^2\times \{2\}\subset \R^{2,1}$ between $(0,1,2)$ and $(-1,0, 2)$. Let us find the optimal transport between $\mu_0$ and $\mu_1$ given by 
$$\mathcal H^1(A_i)^{-1} \mathcal H^1|_{A_i}=: \mu_i, \ i=0,1.$$
Consider the geodesic $\gamma(t)= (1-t)(1,0,0) + t (0,1,2)$ that connects $(1,0,0)$ and $(0,1,2)$.  The speed of $\gamma$ is $(-1, 1, 2)= \gamma'$ and $|\gamma'|= \sqrt{ -1- 1 + 4} = \sqrt 2.$ 

We can parametrize the arc $A_0$ also as follows: 
$\{ (\cos \theta, \sin \theta): \theta \in [0, \frac \pi 2]\}$.
By rotating the geodesic $\gamma$ around the $z$-axis from $0$ to $\pi/2$ via the rotation operator 
$$D_\theta=\begin{bmatrix} \cos \theta & -\sin\theta&0\\
\sin\theta & \cos \theta& 0 \\
0& 0& 1\end{bmatrix}$$ we find the optimal transport between $\mu_0$ and $\mu_1$: The optimal map is $T(x)= x+ D_\theta (-1,1,2)^T$ where $x=(\cos \theta, \sin \theta, 0)$, and the $q$-geodesic between $\mu_0$ and $\mu_1$ is 
$$\mu_s= (T_s)_\sharp \mu_0 \mbox{ where } T_s(x)= x+ s D_\theta (-1,1,2)^T.$$
The measure $\mu_{s}$ is supported on the quarter arc from $(1,0,0)+ s (-1,1, 2)$ to $(0,1,0)+ s (-1,-1,2)$ in the circle of radius $\sqrt{(1-s)^2 +s^2}$ in $\R^2 \times\{2s\}\subset \R^{2,1}$. 
All measures $\mu_s$ are supported on the intersection of $\R^2\times \{2s\}$ with a $2$-dimensional, ruled surface that is a one-sheeted hyperboloid.
The $\mathcal H^1$-measure of $A_s$ is therefore $\frac{\pi}{2}\sqrt{(1-s)^2 + s^2} $. 

We  consider a "swarm of observers" that follow geodesics $t\mapsto x + t v(x)$
where $v(x):= D_\theta (-1,1,2)^T$ for $x\in A_0$ and $x=(\cos \theta, \sin \theta)$. These observers measure the infinitesimal length of $A_s$ w.r.t. the metric  after projecting  to the restspace $v(x)^{\perp}$. We notice that by rotational symmetry the length in the restspace changes by a constant factor that is independent of $x$. Hence, we only have to consider $x=(1,0,0)$ to determine this factor.
At \(\theta=0\), the tangent to \(A_s\) is \(J_s=(-s,1-s,0)\).
Since \(g(J_s,V)=-1\) and \(g(V,V)=2\) for \(V=(-1,1,2)\), we obtain
\[
\bigl|\operatorname{proj}_{V^\perp}J_s\bigr|^2
= -g(J_s,J_s)+\frac{g(J_s,V)^2}{g(V,V)}
= (1-s)^2+s^2+\tfrac12.
\]
By rotational symmetry, the restspace length of \(A_s\) is therefore
\(\frac{\pi}{2}\sqrt{(1-s)^2+s^2+\tfrac12}\).
At \(s=1\), the projection of \(-J_1=(1,0,0)\) to \(V^\perp\) is
the spacelike vector \((\tfrac32,-\tfrac12,-1)\), whose length is
\[
    \sqrt{\tfrac94+\tfrac14-1}=\frac{\sqrt{6}}{2}.
\]
Hence, at either endpoint, measuring the length of the quarter arc
in the restspace geometry multiplies its length by \(\sqrt{6}/2\).

This example illustrates that the correction term in our main theorem
does not disappear in general, even when the length is measured in
terms of the restspace geometry. Projecting to the restspace adds
\(1/2\) to the squared length of the angular tangent \(J_s\) at every
time \(s\), so the factor by which projection changes the length of
the arc depends on \(s\). Indeed, writing the restspace length of
\(A_s\) as \((\pi/2)h(s)\), we have
\[
    h(s)=\sqrt{(1-s)^2+s^2+\tfrac12},
    \qquad
    \frac{h''(s)}{h(s)}=\frac{2}{h(s)^4}>0.
\]
Geometrically, this comes from the twist of the family of transport
geodesics. As each observer moves along a geodesic, the projected
tangent to the quarter arc changes direction in that observer's
restspace.
\end{example}
\begin{example}
We construct another transport that rotates the quarter arc into a quarter arc. We start with the quarter arc $A_0$ from before, parametrized by an angle $\theta\in [0,\pi/2]$. Then, we consider the geodesic $\gamma(t)=(1,0,0)+ t(0,1,2)$. By rotating the $\gamma(t)$ along $A_0$ we construct a transport from $\mu_0$ to $\mu_1$ where $\mu_1$ is supported on the quarter arc in $\R^2 \times \{2\}$ centered at the $z$-axis with radius $\sqrt{1^2 + 1^2} = \sqrt 2$. 

Observers associated to the geodesics $t\mapsto D_\theta (1,0,0) +t D_\theta v$ with $v=(0,1,2)$ would measure the length of the quarter arc at $0$ to be $\frac \pi {2} ( {{1 - (1/2)^2}})^{-1/2} = \pi/\sqrt{3}$. Since the same observers would measure the distance to the $z$-axis, the radius of the quarter arc, to be $1$ at time $t=0$, this appears to contradict the definition of $\pi$. This observation is also known as the {\it Ehrenfest paradox} \cite{Ehrenfest1909}. 
\end{example}
\subsection{Optimal transport and infinitesimal restspaces}\label{s62}
In the following 4 subsections we will revisit the  findings from the previous sections and examine them from the viewpoint of the restspace geometry relative to an optimal transport.

Let $0<q<1$ and let $(\mu_0, \mu_1)\in \Prob_c(M)^2$ be $q$-separated by $(\pi, u,v)$, and let $(\mu_t)$ be a $q$-geodesic between $\mu_0$ and $\mu_1$. We still consider $$S=\left\{ (x,y)\in \supp\mu_0\times \supp \mu_1: u(x)+ v(y) = \frac 1 q \ell(x,y)^q\right\}$$
and we choose $s\in (0,1)$. Let $Z_s(S)$ be the set of $s$-midpoints $\gamma_s$ for a geodesic $\gamma$ with $(\gamma_0, \gamma_1)\in S$.
Let $u_s$ be the Lorentzian Hopf-Lax transform given by \eqref{eqd}.
From Theorem \ref{thma} we have that
\begin{itemize}
\item $\mu_s$ is supported on the compact set $Z_s(S)$,
\item $u_s$ is differentiable at every $z\in Z_s(S)$ with past directed, timelike gradient $\nabla u_s(z)$, and $\nabla^{q'} u_s(z)=\dot \gamma_s$ for a maximizing timelike geodesic $\gamma:[0,1] \rightarrow M$ with $(\gamma_0, \gamma_1)\in S$. 
\item $u_s$ is locally semiconcave on an open neighbourhood of $Z_s(S)$, 
\item $Z_s(S)\ni z \mapsto \nabla u_s(z)$ is locally Lipschitz. 
\item  $G^t_s: Z_s(S) \supset \supp\mu_s \mapsto Z_t(S)$, given by $G^t_s(z):= \exp_z\left((t-s)\nabla^{q'}u_s(z)\right)$, satisfies $(G^t_s)_\sharp \mu_s= \mu_t$
for any $t\in [0,1]$.
\end{itemize}

Fix a background Riemannian metric $\tilde g$. Let $\tilde{\mathcal H}^k$ be the corresponding $k$-dimensional Hausdorff measure. If $\Sigma$ is a spacelike, $k$-dimensional $C^1$ submanifold and $\mathcal H^k_{\Sigma}$ the $k$-dimensional Hausdorff measure w.r.t. $g$ restricted to $\Sigma$, then $\mathcal H^k_{\Sigma}$ and $\tilde{\mathcal H}^k \mres \Sigma$ are mutually absolutely continuous. 

We assume that $(\mu_t)_{t\in [0,1]}$ is $k$-rectifiable and $(\mu_0, \mu_1)\in \Prob_c(M)^2$ is $q$-separated by $(\pi, u, v)$. According to Proposition \ref{prop: existence of geodesic lifting} we find a unique dynamical optimal plan $\boldsymbol \pi$ s.t. $(\e_t)_\sharp{ \boldsymbol\pi }= \mu_t$.   

The following statements about $(\mu_t)_{t\in [0,1]}$ appeared before. A difference is that  we will not assume  $\Sigma_t$ to be spacelike for $t\in [0,1]$. For the measure and Jacobian statements below, fix a closed interval
\(I=[a,b]\) with \(0<a<b<1\). We assume that
\[
    \mu_r \ll \tilde {\mathcal H}^k \mres \Sigma_r
    \qquad \text{for every } r\in I.
\]
Fix \(s\in I\) and set \(B:=Z_s(S)\cap\Sigma_s\). Since $\mu_s(Z_s(S)\cap \Sigma_s)=1$ for all $s\in (0,1)$,  we may consider $\nabla u_s$ as a vector field along $Z_s(S)\cap \Sigma_s$, namely
$$X_s:= (\nabla u_s)|_{Z_s(S) \cap \Sigma_s} \ \mbox{ 
as well as } \ Y_s:= (\nabla^{q'} u_s)|_{Z_s(S)\cap \Sigma_s}.$$

We have that for $\tilde{\mathcal H}^k$-a.e. $z\in Z_s(S)\cap \Sigma_s$ the vector field $Y_s$ is approximately differentiable. For the same $z$ and for every $t\in [0,1]$ the map \begin{center}$F_s^t: B\rightarrow M$, $F_s^t= (G_s^t)|_B$, 
\end{center} is also approximately differentiable at $z$. Finally, let $A_s^t(z)= \tilde D F^t_s(z): T_z\Sigma_s \rightarrow T_{F^t_s(z)} M$ be the approximate derivative at $z\in B$. For every $v\in T_z\Sigma_s$, $A_s^t(z) v$ is a Jacobi field along the geodesic $t\mapsto \gamma_t=F_s^t(z)$. 

\begin{definition}[Timelike transversality]
We call a $k$-rectifiable $q$-geodesic $(\mu_t)$ \emph{timelike transversal} if $\dot \gamma_t \notin \im (A^t_s(\gamma_s))$ for all $t\in (0,1)$ and for $\boldsymbol \pi$-a.e. $\gamma\in \supp \boldsymbol \pi.$ 
\end{definition}
Let us recall that, in general, it may happen that there is no $\gamma\in \supp\bs \pi$ with $\gamma_t\in \Sigma_t$ for all $t\in [0,1]$ (compare with  the example in Remark \ref{rem:example}).

\begin{definition}[Infinitesimal restspace]
Let $z\in M$ and let $v\in T_zM$ be a timelike vector.  The \emph{infinitesimal restspace} $\mathcal R_{v}M$ in direction of $v$ is the $g$-orthogonal complement of $v$ in $T_zM$, i.e. $\mathcal R_vM\oplus \langle v\rangle= T_zM$.
\end{definition}
\begin{remark} The infinitesimal restspace $\mathcal R_vM$ in direction of a timelike vector $v$ is always spacelike. Hence, the negative of the Lorentzian metric $-g$ restricted to $\mathcal R_vM$ is an inner product. 
If $P\subset T_zM$ is a linear subspace with $v\notin P$, then $\proj_{\mathcal R_vM}|_P: P\rightarrow \mathcal R_vM$ is injective. Consequently, we can define the restspace metric $g_v$ w.r.t. $v$ on $P$ as
$$g_{v}(w_1,w_2)= -g_z(\proj_{\mathcal R_{v}M} (w_1), \proj_{\mathcal R_{v}M}(w_2)), \ \ w_1, w_2\in P.$$
If $v\perp P$, then $g_v(w_1, w_2)= -g_z(w_1, w_2)$. 
\end{remark}
We continue to consider a $k$-rectifiable, timelike transversal $q$-geodesic $(\mu_t)$ between $q$-separated measures $\mu_0$ and $\mu_1$. 
\begin{itemize}
\item If $(x,y)\in S$, for  a maximal timelike geodesic $\gamma$ between $x$ and $y$, we can consider the infinitesimal restspace $\mathcal R_{\dot\gamma_t}M$ at $\gamma_t$ w.r.t. $\dot \gamma_t$ for all $t\in [0,1]$. 
\item
By timelike transversality, for \(\mu_s\)-a.e. \(z\in B\), the restriction
\[
    \left.\operatorname{proj}_{\mathcal R_{\dot{\gamma}_t}M}
    \right|_{\operatorname{Im}( A_s^t(z))}
\]
is injective for every \(t\in I\), where \(\gamma_t=F_s^t(z)\).
\item
Let $s\in (0,1)$. By Theorem \ref{thma} the function $u_s$ is  differentiable for every $z\in Z_s(S)$ and  $\nabla^{q'} u_s(z)= \dot \gamma_s$ for a maximal timelike geodesic $\gamma$ with $(\gamma_0, \gamma_1)\in S$ and $\gamma_s=z$. 
\item
Since $\mu_s(Z_s(S)\cap \Sigma_s)=1$, for $\mu_s$-a.e. $z\in Z_s(S)\cap \Sigma_s=B$ we have $Y_s(z)= \dot \gamma_s$ where $Y_s$ is defined as before,   and therefore $\mathcal R_{\dot\gamma_s} M= \mathcal R_{Y_s(z)} M$ is well defined. 
\end{itemize}
We emphasize that we do not require  the submanifolds $\Sigma_t$ to be spacelike.

 \subsection{Jacobian of the transport map revisited} 
\label{s63}

We start with the definition of the $k$-dimensional restspace Hausdorff measure.

 \begin{definition}[$k$-dimensional restspace Hausdorff measure]
 \label{def: restspace hausdorff measure}
 Given $t \in I$ and a Borel set $A\subset \Sigma_t$,  we  define the {\it $k$-dimensional restspace volume} of $A$ with respect to $(\mu_t)$ as follows. 
Without loss of generality we assume that there exists a single chart $\phi: U\subset \R^k\rightarrow \Sigma_t$ such that $A\subset \phi(U)$. Then, we define
 $$\mathcal H^{k, \boldsymbol{\pi}}(A)= \int_{\phi^{-1}(A\cap Z_t(S))} \sqrt{ \det (g_{Y_t(\phi(x))})_{ij}} \d\mathcal L^k(x).$$
Here \(Y_t(y):=\nabla^{q'}u_t(y)\) for \(y\in Z_t(S)\), as in Theorem \ref{thma}.
For \(y=\phi(x)\) and \(e_i=D\phi_x(\tfrac{\partial}{\partial x^i})\), the matrix entries are
\[
    (g_{Y_t(y)})_{ij}
    := -g_y\!\left(
        \operatorname{proj}_{\mathcal R_{Y_t(y)}M} (e_i),
        \operatorname{proj}_{\mathcal R_{Y_t(y)}M} (e_j)
    \right).
\]
\end{definition}

\begin{remark}
 One can  check that the following area formula holds. Let $s,t\in I$, let $E\subset Z_s(S)\cap\Sigma_s$ be Borel, and let
$T\colon E\to Z_t(S)\cap\Sigma_t$ be locally Lipschitz. Suppose that
$Y_s(x)\notin T_x\Sigma_s$ and $Y_t(T(x))\notin T_{T(x)}\Sigma_t$
for every $x\in E$. Then, for every Borel set $A\subset E$,
 $$\int_{T(A)} \mathcal H^0(A \cap T^{-1}(x)) d \mathcal H^{k,\boldsymbol\pi}(x)= \int_A |\det( \proj_{\mathcal R_{Y_t(T(x))}M} \circ DT_x \circ (\proj_{\mathcal R_{Y_s(x)}M}|_{T_x\Sigma_s})^{-1})| d \mathcal H^{k,\boldsymbol\pi}(x)$$
 where $\mathcal H^0$ is the counting measure. 
 \end{remark}
 
We fix $t\in [0,1]$ and $s\in (0,1)$. Arguing as in the proof of Theorem \ref{thmb} we have that for $\mu_s$-a.e. $z$ that the image $\tilde DF_s^t(z)[T_z\Sigma_s]\subseteq T_{\gamma_t}\Sigma_t$. Moreover, up to a $\mu_s$-negligible set the map $F_s^t$ coincides with a map $F$ between the  $C^1$-submanifolds $\Sigma_s$ and $\Sigma_t$, and $F$ is $\mu_s$-a.e. approximately differentiable. 

The proof of the following theorem is similar to the proof of Theorem \ref{thmb}.
\begin{theorem}[Monge-Amp\'ere equation]
Let $s,t\in I$. Write \(\mu_r=\rho_r\,\mathcal H^{k,\boldsymbol{\pi}} |_{\Sigma_r}\)
for $r=s$ and $r=t$. Then, for $\mu_s$-a.e. $z$ it holds that $\det( \proj_{\mathcal R_{Y_t(F_s^t(z))}M} \circ \tilde DF_s^t(z) \circ \proj_{\mathcal R_{Y_s(z)}M}^{-1})\neq 0$  and 
\begin{align}\label{ineq:ma}\rho_t(F_s^t(z)) |\det( \proj_{\mathcal R_{Y_t(F_s^t(z))}M} \circ \tilde DF_s^t(z) \circ \proj_{\mathcal R_{Y_s(z)}M}^{-1})| = \rho_s(z).\end{align}
\end{theorem}

We assume that for some $s\in I$ the $C^1$ submanifold $\Sigma_s$ is  non-degenerate, i.e. $g$  restricted to $\Sigma_s$ is a pseudo-Riemannian metric. Therefore, we have that the analogous of the statement in Corollary \ref{c32} still holds. In particular, there exists a $\mu_s$-null set $N^{(2)}_s$ such that for every $z\in B \backslash N_s^{(2)}$ the linear map $\tilde DF_s^t(z): T_z\Sigma_s\rightarrow T_{\gamma_t}M$ is injective for any $t\in I$.

Since $(\mu_t)$ is timelike transversal, after changing the $\mu_s$-null set $N_s^{(2)}$, we also have that $\proj_{\mathcal R_{\dot \gamma_t}M} \tilde DF_s^t(z)$ is injective for all $z\in B \backslash N_s^{(2)}$ and for all $t\in I$. Hence, for some fixed $t \in I$, we have that for $\mu_t$-a.e. $y\in \Sigma_t$ there exists $\gamma\in \supp \boldsymbol\pi$ such that $\gamma_t=y$. By the transversality assumption it follows that 
$g_{\dot\gamma_t}$
is well-defined for $\boldsymbol\pi$-a.e. $\gamma$. 

\subsection{Jacobi field computations revisited}\label{s64} 

We consider $\bar A_s^t(z)= \proj_{\mathcal R_{\dot \gamma_t}M} \circ  A_s^t(z): T_{\gamma_s}\Sigma_s \rightarrow \mathcal R_{\dot \gamma_t}M.$
\begin{lemma}
Let $v\in T_{z}\Sigma_s$. The vector field $[0,1]\ni t \mapsto \bar A_s^t(z)[v]$ along the geodesic $[0,1] \ni t \mapsto \gamma_t$ is a Jacobi field and 
\[
(\bar A_s^t(z))' : =\frac {D}{dt} \bar A_s^t(z)= \proj_{\mathcal R_{\dot\gamma_t}M} \circ \frac D {dt} A_s^t(z) \, .
\]
In particular,   $(\bar A^t_s(z))' \perp \dot \gamma_t$ for all $t\in [0,1]$.
\end{lemma}
\begin{proof}
Let $P_t= \proj_{\mathcal R_{\dot{\gamma}_t}M}$ and $E_n(t)=\tfrac{1}{| \dot \gamma_t|} \dot \gamma_t$. Consider now $E_1 (t), \dots, E_{n-1}(t)$ such that $\{ E_i (t) : i =1, \dots n\}$ is a parallel, orthonormal frame along $\gamma$. It is easy to check that $P_tE_n(t)= 0$ and $P_t E_i(t)= E_i(t)$ for $i=1, \dots, n-1$. Hence, \[
0= E'_i(t)= (P_t E_i(t))'= P'_t E_i(t)+ P_t E_i'(t) = P'_t E_i(t) \, .
\]
Consequently, $P_t'=0$. We know that $A_s^t(z)[v]=: J(t)$ is a Jacobi field along $\gamma$. Denoting $P_t J(t)= \bar J(t)$, we get that
$$\bar J''(t)= P_t J''(t)= -P_t \left[R(J(t), \dot{\gamma}_t)\dot{\gamma}_t\right].$$
Since $g(R(J(t), \dot{\gamma}_t)\dot{\gamma}_t, \dot{\gamma}_t)=0$ and $R(\bar J(t), \dot{\gamma}_t)\dot{\gamma}_t=R(P_t J(t), \dot{\gamma}_t)\dot{\gamma}_t= R(J(t), \dot{\gamma}_t)\dot{\gamma}_t$, $\bar J$ satisfies the Jacobi equation. In particular, the claim follows. 
\end{proof}

Let $(\mu_t)$ be a $k$-rectifiable, timelike transversal $q$-geodesic between $q$-separated probability measures $\mu_0, \mu_1\in \Prob_c(M)$. Let $s\in I$ and $t\in [0,1]$. Recall from the previous section that for $\mu_s$-a.e. $z$ and $v\in T_{z}\Sigma_s$, we have   
\[
A_s^t(z)[v]\in T_{\gamma_t}\Sigma_t
\]
where $\gamma_s=z$. 
However, as explained before, in general it is not true that for $\mu_s$-a.e. $z$ $A_s^t(z)[v]\in T_{\gamma_t}\Sigma_t$ for all $t\in [0,1]$. By timelike transversality we have that $\bar A_s^t: T_{\gamma_s}\Sigma_s \rightarrow \proj_{\mathcal R_{\dot \gamma_t}}(\im(A_s^t(\gamma_s)))= \im ( \bar A_s^t(\gamma_s))$ is an isomorphism for all $t\in (0,1)$, and we can consider the map
$$\bar B_s^t(z):= \frac{D}{dt} \bar A_s^t(z) \circ (\bar A_s^t(z))^{-1}: \im (\bar A_s^t(z)) \rightarrow \mathcal R_{\dot\gamma_t}M.$$
In particular, we can naturally decompose  the restspace $\mathcal R_{\dot\gamma_t}M$ into a direct sum
\[ 
\mathcal R_{\dot \gamma_t}M = \operatorname{Im}(\bar A_s^t(z))\oplus \operatorname{Im}(\bar A_s^t(z))^\perp,
\]
analogously to the decomposition for $T_{\gamma_t}M$ in Remark \ref{remb}. Let now
\[
{\proj}_{\im (\bar A_s^t(\gamma_s))}: \mathcal R_{\dot\gamma_t}M\rightarrow \im (\bar A_s^t(\gamma_s)) 
\]
be the orthogonal projection to $\im (\bar A_s^t(\gamma_s))$ inside the infinitesimal restspace $\mathcal R_{\dot \gamma_t} M$. We define 
\[
\bar B_s^{t, \parallel}(z):= \proj_{\im \bar A_s^t(z)}\circ \bar B_s^t(z) \qquad \text{and} \qquad \bar B_s^{t, \perp}(z):= \proj_{\im \bar A_s^t(z)^\perp} \circ\bar B_s^t(z) \, , 
\]
where $z=\gamma_s$. Notice that, if $n-1=k$, then $\im (\bar A_s^t(\gamma_s))= \mathcal R_{\dot{\gamma_t}}M$, $\bar B_s^{t}(z)= \bar B_s^{t, \parallel}(z)$ and $\bar B_s^{t, \perp}(z)=0$. Lastly, we define 
\[
\bar D_s^t(z):= (\bar B_s^{t, \perp}(z))^* \circ \bar B_s^{t, \perp}(z):\im (\bar A_s^t(\gamma_s)) \rightarrow \im (\bar A_s^t(\gamma_s)) \, .
\]

\begin{proposition} [Trace inequality] If the operator $\bar B_s^{s}$ is self-adjoint for $\mu_s$-a.e. $z$, then, for $\mu_s$-a.e. $z$, it holds for all $t\in (0,1)$ that $\bar B_s^{t, \parallel}$ is self-adjoint and the trace inequality holds: 
$$\tr (\bar B_s^{t, \parallel}(z)^2)\geq \frac{ \tr(\bar B_s^{t, \parallel}(z))^2}{k}.$$
\end{proposition}

\begin{proof}
Let us fix $z$ such that $\bar B_s^{s, \parallel}(z)$ is self-adjoint, we show that $\bar B^{t, \parallel}_s (z)$ is self-adjoint for every $t\in [0,1]$. To simply the notation we denote $P_t: =\proj_{\im (\bar A_s^t(z))}$. We apply  an argument that was also used in \cite{Mondino/Ketterer}. 
\begin{align*}
\bar B^{t, \parallel}_s (z)^*- \bar B^{t, \parallel}_s (z) & = \bar B_s^t(z)^* \circ P_t^* - P_t \circ \bar B_s^t(z)\\
&= (\bar A_s^t(z)^*)^{-1} \circ \left( \frac{D}{dt} \bar A_s^t(z)\right)^* \circ P_t^*- P_t \circ \frac{D}{dt} \bar A_s^t(z) \circ (\bar A_s^t(z))^{-1} \\
&= P_t \circ \left[(\bar A_s^t(z)^{-1})^* \circ \left( \frac{D}{dt} \bar A_s^t(z)\right)^*- \frac{D}{dt} \left (\bar A_s^t(z) \right )\circ (\bar A_s^t(z))^{-1}\right] \circ P_t^* \\
& =  P_t  (\bar A_s^t(z)^{-1})^* \circ \left[ \left( \frac{D}{dt} \bar A_s^t(z)\right)^*  \bar A_s^t(z)- (\bar A_s^t(z))^*  \frac{D}{dt} \left (\bar A_s^t(z) \right )\right] \circ (\bar A_s^t(z))^{-1} P_t^* .
\end{align*}
In complete analogy to \cite[Proposition 4.4]{Mondino/Ketterer} we claim that 
\begin{equation} \label{eq: ee}
    \left( \frac{D}{dt} \bar A_s^t(z)\right)^*\bar A_s^t(z)- (\bar A_s^t(z))^*\frac{D}{dt} \left (\bar A_s^t(z) \right )=0
\end{equation}
for all $t\in [0,1]$. This implies $\bar B^{t, \parallel}_s (z)^*- \bar B^{t, \parallel}_s (z)=0$ for all $t\in [0,1]$ and consequently yields the statement of the proposition. Moreover, the claimed trace inequality will follow from an easy application of the Cauchy-Schwarz inequality to the real eigenvalues of $\bar B_s^{t,\parallel}(z)$.

To prove the claim \eqref{eq: ee} we compute  
\[
 \frac{ D}{dt} \left[\left( \frac{D}{dt} \bar A_s^t(z)\right)^*\bar A_s^t(z)- (\bar A_s^t(z))^*\frac{D}{dt} \left (\bar A_s^t(z) \right )\right]=\left( \frac{D^2}{dt^2} \bar A_s^t(z)\right)^*\bar A_s^t(z)- (\bar A_s^t(z))^*\frac{D^2}{dt^2} \left (\bar A_s^t(z) \right ):=L \, .
\]
Since $[0,1] \ni t\to A_s^t(z)$ solves the Jacobi equation
\[
 \frac{D^2}{dt^2} \bar A_s^t(z)= - R(t) \circ \bar A_s^t(z) \, ,
\]
and because of the symmetries of the Riemann tensor $R(t)$, it follows that $L$ is the $0$-operator. Moreover, at $t=s$ we have that $\bar A^s_s(z)$ is self-adjoint and 
\[
\frac D {dt} \big{|}_{t=s}\bar A^t_s(z)= \bar B^s_s(z) \circ \proj_{\mathcal R_{\dot \gamma_s}M}|_{\im(A_s^s(z))} = \bar B_s^s|_{\im(\bar A_s^s(z))} \, .
\]
Since $\proj_{\mathcal R_{\dot \gamma_s}M}$ is an orthogonal projection, and since $\bar B_s^s(z)$ is self-adjoint, $\frac D {dt}\big |_{t=s}\bar A^t_s(z)$ is self-adjoint. It follows that \eqref{eq: ee} vanishes at $t=s$ and therefore vanishes for all $t\in [0,1]$.
\end{proof}

\begin{remark}
Fix \(s\in I\) and set \(\gamma_t:=F_s^t(z)\), so that \(\gamma_s=z\).
Let \(e_1,\ldots,e_k\) be an orthonormal basis of
\(\operatorname{Im}(\bar A_s^s(z))\) with respect to \(-g_{\gamma_s}\).
Choose the frame \(E_1,\ldots,E_k\) along \(\gamma\) satisfying
\[
    E_i(t)\in\operatorname{Im}(\bar A_s^t(z)), \qquad
    \operatorname{proj}_{\operatorname{Im}(\bar A_s^t(z))} (E_i'(t))=0,
    \qquad E_i(s)=e_i .
\]
We note that $\proj_{\im (\bar A_s^t(\gamma_s))}\neq \proj_{\mathcal R_{\dot\gamma_t}M}$ unless $k=n-1$, and derivative of $\proj_{\im (\bar A_s^t(\gamma_s))}$ with respect to $t$ will not vanish in general. As before one can compute that 
$$E_i'(t)= \bar B_s^{t, \perp}(z) \circ E_i(t)\, , \qquad  \ i=1, \dots, k.$$
Hence, $\bar B_s^{t, \perp}(z)$ captures a change of $E_i(t)$ within the geometry of the restspace.
\end{remark}

We conclude this subsection with the following theorem.

\begin{theorem}
    Setting $\bar y(t):=\log( |\det(\bar A_s^t(z))|)$, the following identity holds:
    \begin{align}
        \bar y''(t)+\tr((\bar B_s^{t,\parallel}(z))^2)+\Ric_k(\im (\bar A^t_s(z)),\dot \gamma_t)-\tr(\bar D_s^t(z)) = 0,
    \end{align}
    In particular, for $k=1$ it holds that 
    \begin{align}
        \bar y''(t)+ \bar y'(t)^2+\Ric_1(\im (\bar A^t_s(z)),\dot \gamma_t)-\tr(\bar D_s^t(z)) = 0. 
    \end{align}
 Moreover, if there exists $s\in (0,1)$ such that $\bar B_s^{s}$ is self-adjoint, then
    \begin{align}
        \bar y''(t)+\frac 1k \bar y'(t)^2+\Ric_k(\im (\bar A^t_s(z)),\dot \gamma_t)-\tr(\bar D_s^t(z)) \leq 0. 
    \end{align}
  If $k=n-1$, then $\tr(\bar D^t_s(z))= 0$.
\end{theorem}
\begin{remark}
The proof of the previous theorem is the same as the proof of Theorem \ref{summary}.  We stress again that for  $2 \leq k \leq n-1$ we have to make an assumption on self-adjointness of $\bar B_s^{s}$ such that we can apply the trace inequality. This is not necessary for the case $k=1$.
\end{remark}

\subsection{Convexity-type inequalities revisited}\label{s65}
From the previous analysis we can derive  concavity type estimates for $|\det(\bar A_s^t(z))|$. The estimates are identical to the previous ones for $|\det(A_s^t(z))|$  where the correction term $\tr( D_s^t(z))$ is replaced by $\tr(\bar D_s^t(z))$.  One obtains  some improvements. For instance, the initial orthogonality condition as well as the condition on uniform spacelikeness is not necessary. 

Here, we formulate a result just for the case $k=1$.

\begin{theorem}
\label{theorem: restspace TLRic1 below}
    Fix $0<q<1$. Let $K\in \R$. Then the following statements are equivalent:
    \begin{enumerate}[label= (\roman*)]
        \item $\TRic_1 \geq K$,
        \item Let $(\widehat{\mu}_s)_{s\in[0,1]}$ be a timelike transversal
$1$-rectifiable $q$-geodesic with $q$-separated endpoints and associated
dynamical optimal coupling $\widehat{\boldsymbol{\pi}}$. Fix
$0<t_0<t_1<1$, set $\tau(t):=(1-t)t_0+tt_1$, and let
\[
    \mu_t := \widehat{\mu}_{\tau(t)},
    \qquad
    \boldsymbol{\pi}
    := \bigl(\widehat{\gamma}\mapsto\widehat{\gamma}\circ\tau\bigr)_{\#}
       \widehat{\boldsymbol{\pi}}.
\]
Let $(\Sigma_t)_{t\in[0,1]}$ be a locally uniformly spacelike family of
one-dimensional $C^1$-submanifolds. For each $t\in[0,1]$, let
$\mathcal{H}^{1,\boldsymbol{\pi}}|_{\Sigma_t}$ denote the restspace
measure of Definition \ref{def: restspace hausdorff measure} formed using the velocity field of the original
interpolation at time $\tau(t)$. Suppose that
$\mu_t=\rho_t\,\mathcal{H}^{1,\boldsymbol{\pi}}|_{\Sigma_t}$ for every
$t\in[0,1]$. Then, for every $1\leq k'<\infty$ and every
$t\in[0,1]$, where $\bar{\kappa}_{\gamma}$ is defined along the
restricted ray $\gamma$ as in \eqref{eq: kappa gamma}, with $D$ replaced by $\bar{D}$, we have
        \begin{align*}
            S_{k'} (\mu_t| \mathcal H^{1,{\boldsymbol \pi}}|_{\Sigma_t}) \leq 
            -\int \sigma_{\frac{K-\bar \kappa_\gamma^-}{k'}}^{(1-t)}(\ell(\gamma_{0},\gamma_{1}))\, \rho_{0}(\gamma_0)^{-\frac{1}{k'}}+
            \sigma_{\frac{K-\bar\kappa_\gamma}{k'}}^{(t)}(\ell(\gamma_{0},\gamma_{1}))\, \rho_{1}(\gamma_1)^{-\frac{1}{k'}}\, d \bs{\pi}(\gamma) \label{eqau2e}
        \end{align*}
        \item The result in (ii) holds for $k'=1$.
    \end{enumerate}
\end{theorem}

\section*{Data availability statement}

There is no data associated with this manuscript.

\section*{Conflict of interest statement}

The authors confirm that no conflict of interest exists for this work.

\section*{Use of AI declaration}

Aside from proofreading and error correction, no AI was used in the preparation of this work.

\section*{Acknowledgments}

This research was funded in part by the Austrian Science Fund (FWF) [Grants DOI\\ \href{https://doi.org/10.55776/EFP6}{10.55776/EFP6}, \href{https://doi.org/10.55776/STA32}{10.55776/STA32} and \href{https://doi.org/10.55776/J4913}{10.55776/J4913}]. For open access purposes, the authors have applied a CC BY public copyright license to any author accepted manuscript version arising from this submission.

MZ is grateful for the support of the Fields Institute for Research in Mathematical Sciences of Toronto during the Thematic Program on Shocks and Singularities: Nonlinear evolution equations in physical and life sciences. 

AM is grateful to Robert J. McCann and the University of Toronto for their hospitality; a large part of this manuscript was written during a research stay there. 

The authors thank Robert J. McCann for many helpful discussions. In addition, the authors would like to thank the Faculty of Mathematics of the University of Vienna for the hospitality during August 2026 and during the conference ``Curvature, Optimal Transport and Gravity" in September 2026.

\addcontentsline{toc}{section}{References}
\bibliography{bibliography}
\bibliographystyle{abbrv}

\end{document}